\documentclass[11pt]{article}
\usepackage[T1]{fontenc}
\usepackage[utf8]{inputenc}
\usepackage{lmodern}
\usepackage{amsmath,amssymb,amsthm,mathrsfs}
\usepackage{mathtools}
\usepackage[margin=1in]{geometry}
\usepackage{microtype}
\usepackage{parskip}
\usepackage{needspace}
\usepackage{xcolor}
\usepackage{enumitem}
\usepackage[font=small,labelsep=period,hypcap=false]{caption}
\usepackage{tikz}
\usetikzlibrary{arrows.meta}
\usepackage[hidelinks,bookmarksnumbered=true]{hyperref}

\hypersetup{pdftitle={Hausdorff dimension of intersections under rigid motions},
            pdfauthor={Pertti Mattila, Thang Pham, Chun-Yen Shen Dung The Tran}}
\setlist[enumerate]{label=\textup{(\arabic*)},leftmargin=2em,topsep=.4em,itemsep=.2em}
\numberwithin{equation}{section}
\newtheorem{theorem}{Theorem}[section]
\newtheorem{proposition}[theorem]{Proposition}
\newtheorem{lemma}[theorem]{Lemma}
\newcommand{\R}{\mathbb R}
\newcommand{\HH}{\mathcal H}
\newcommand{\LL}{\mathcal L}
\newcommand{\Dim}{\dim_{\mathrm H}}

\title{\bfseries Hausdorff dimension of intersections\\[2pt]under rigid motions}
\author{Pertti Mattila \and Thang Pham \and Chun-Yen Shen \and Dung The Tran}
\date{}
\begin{document}
\maketitle
\vspace{-2.2em}

\begin{abstract}
Let $E,F$ be Borel sets in $\R^n$, $n\ge2$, with positive and finite
$s$- and $t$-dimensional Hausdorff measure, respectively, and let
$s+t>n$. We give a proof that for almost all $g\in O(n)$,
\[
 \dim_{\mathrm H}(E\cap(gF+z))\ge s+t-n
\]
for a set of translations $z$ of positive Lebesgue measure and at
$z=x-gy$ for almost all $(x,y)\in E\times F$ with respect to the
product of the two Hausdorff measures. The exceptional set of rotations
has codimension bounded below by a positive number depending only
on $n$ and $s+t$.
The main estimate is a power bound for the mean $L^1$ norm of the
annular Fourier projections of the image of a product measure
under $(x,y)\mapsto x-gy$.
\end{abstract}
\vspace{-1em}

\tableofcontents

\section{Introduction}\label{sec:intro}

Let $n\ge2$ and let $E$ and $F$ be nonempty Borel subsets of $\R^n$.
For an orthogonal transformation $g$ of $\R^n$, the set of
translations $z$ for which $E\cap(gF+z)$ is nonempty is the
difference set
\[
 E-gF=\{x-gy:x\in E,\ y\in F\}.
\]
A natural question is when $E-gF$ has positive Lebesgue measure
for almost all $g$. More generally, one would like to know
for how many translations $z$ the intersection $E\cap(gF+z)$
has large Hausdorff dimension.

We denote Hausdorff dimension by $\Dim$, Lebesgue measure on
$\R^n$ by $\LL^n$, and $\alpha$-dimensional Hausdorff measure
by $\HH^\alpha$. We equip the orthogonal group $O(n)$ with
the operator norm metric and denote its Haar probability
measure by $m_O$. We write $dg=dm_O(g)$ and call the elements
of both components of $O(n)$ rotations.

Let $s=\Dim E$ and $t=\Dim F$. Consider the linear map
\[
 T_g:\R^n\times\R^n\longrightarrow\R^n,\qquad
 T_g(x,y)=x-gy.
\]
Its image on $E\times F$ is $E-gF$. For each $z\in\R^n$,
the map
\[
 x\longmapsto (x,g^{-1}(x-z))
\]
is a similarity of ratio $\sqrt{2}$ from $E\cap(gF+z)$
onto the fibre $(E\times F)\cap T_g^{-1}(z)$.
By the usual slicing inequality, for every fixed $g$ and
$\LL^n$ almost all $z$,
\[
 \Dim(E\cap(gF+z))\le \Dim(E\times F)-n,
\]
provided $\Dim(E\times F)\ge n$; see
\cite[Theorem~13.12]{M95}.
In particular, if $\Dim(E\times F)=s+t>n$, the best lower
bound one could expect on a set of translations of positive
Lebesgue measure is $s+t-n$.

Suppose that $s+t>n$, $0<\HH^s(E)<\infty$, and
$0<\HH^t(F)<\infty$. When dilations are allowed, the first
author \cite{M84} and Kahane \cite{Kahane} independently
proved that
\[
 \LL^n\{z:\Dim(E\cap(agF+z))\ge s+t-n\}>0
\]
for almost all $g\in O(n)$ and Lebesgue almost all $a>0$;
see also \cite[Theorem~1]{MSurvey}.

Another way of choosing the translation is to take
$z=x-agy$, where $x\in E$ and $y\in F$, so that $x$
belongs to the intersection. For $s,t<n$, it was proved
in \cite[Corollary~6.12]{M84} that the same dimension bound
holds for almost all $(x,y)$ with respect to
$(\HH^s|_E)\otimes(\HH^t|_F)$ and almost all $(g,a)$.
Here $\HH^s|_E$ and $\HH^t|_F$ denote the restrictions
of the corresponding Hausdorff measures.

The problem becomes more difficult for rigid motions,
where one has to take $a=1$. In principle, the exceptional
set of dilation factors could contain $a=1$ for every rotation.
In \cite{M85}, the first author proved the intersection
theorem for rigid motions under the additional assumption
\[
 \max\{s,t\}>\frac{n+1}{2}.
\]
See also \cite[Theorems~13.11 and~13.14]{M95} for the
conclusions concerning translations and pairs of points,
respectively.

When $s$ and $t$ are close to each other, estimates for
spherical averages of Fourier transforms give a better
range. Under the condition
\[
 s+\frac{n-1}{n}t>n,
\]
the first author proved in \cite[Theorem~1.3]{M24} that,
for almost all $g$, the intersection $E\cap(gF+z)$ has
Hausdorff dimension at least $s+t-n$ for a set of translations
$z$ of positive Lebesgue measure. The same bound holds
at $z=x-gy$ for $(\HH^s|_E)\otimes(\HH^t|_F)$ almost all
$(x,y)$. By applying $g^{-1}$, one may interchange $s$
and $t$ in the sufficient condition.
In particular, when $s=t$, it suffices that
$s>n^2/(2n-1)$.

For difference sets, one can work directly with the Hausdorff
dimensions of $E$ and $F$. In \cite[Theorem~4.2]{M22},
the first author proved that
\[
 \Dim(E-gF)\ge
 \min\left\{n,s+\frac{n-1}{n}t\right\}
 \quad\text{for almost all }g\in O(n)
\]
for any nonempty Borel sets $E,F\subset\R^n$. It was also
shown there that $\LL^n(E-gF)>0$ for almost all $g$ whenever
$s+(n-1)t/n>n$.

Recently, the second, third, and fourth authors obtained
the sharp dimension bound in the plane
\cite[Theorem~1.1]{PST}:
\[
 \Dim(E-gF)\ge\min\{2,s+t\}
 \quad\text{for almost all }g\in O(2).
\]
The methods developed in \cite{PST} are also of importance
in the present paper. One of the main observations in
\cite{PST} is that, after a Cayley change of coordinates,
planar rotated differences can be expressed as sections
of lines in $\R^3$. The product structure of the measures
gives the required concentration bounds for these lines,
which makes it possible to apply the shaded-tube theorem
of Wang and Zahl. In this way, the authors of \cite{PST}
obtained a bound for the mass carried by small sets in
rotation--translation space.

This estimate is one of the starting points of our proof.
In Subsection~\ref{sec:planar-inputs}, we develop a version
of it for measures with different total masses and
concentration bounds. We then use this estimate in
Section~\ref{sec:positive} to obtain a critical bound
for projected mass in arbitrary dimensions.

In the plane, the condition in \cite[Theorem~1.3]{M24}
reduces to $s>4/3$ when $s=t$. Let
\[
 s_0=\frac{\sqrt{13}-1}{2}=1.302775\ldots.
\]
In \cite[Theorem~1.2]{PST}, the second, third, and fourth
authors improved this threshold by proving that
$\LL^2(E-gF)>0$ for almost all $g$ whenever
$\min\{s,t\}>s_0$. A more general sufficient condition
for unequal dimensions was given in
\cite[Corollary~6.2]{PST}. Moreover, they proved that if
$\min\{s,t\}>s_0$, then for almost all $g$ and every
$\epsilon>0$,
\[
 \LL^2\{z:\Dim(E\cap(gF+z))\ge s+t-2-\epsilon\}>0.
\]
When $\HH^s(E)>0$ and $\HH^t(F)>0$, the loss of $\epsilon$
can be removed; see \cite[Theorem~8.1 and Corollary~8.3]{PST}.

Another main ingredient in the proof of \cite{PST} is
an angular decomposition which allows one to apply
the two-ends Furstenberg estimate of Wang and Wu.
The idea is to remove directions concentrated in short
angular intervals so that the remaining directions
satisfy a suitable two-ends condition. We use this
decomposition in Subsection~\ref{subsec:angles} and
derive from it a concentration result in
Subsection~\ref{subsec:strip}: if many pairs of points
determine relatively few directions, a large part of
the measure must lie near a line.

Thus, two of the main ideas developed in \cite{PST},
namely the connection between rotated differences
and line incidences and the angular decomposition
described above, play a fundamental role in our proof.
The new ingredients of the present paper concern the
geometry of affine planes, the variation of their
directions under rotations, and the use of cone decoupling.

One can also ask for the Hausdorff dimension of the
exceptional set of rotations. Let $N=n(n-1)/2$ be the
dimension of $O(n)$. Suppose again that $s+t>n$ and
both Hausdorff measures are positive and finite.
For the conclusion concerning a set of translations
of positive Lebesgue measure, the first author obtained
in \cite[Theorem~1.1]{M17} the upper bound
$N-(s+t-n-1)$ for the exceptional dimension when
$s+t>n+1$. When $\min\{s,t\}\le(n-1)/2$, the bound
$N-d$ was obtained for each $0<d<s+t-n$ if one asks
for intersections of dimension at least $d$; see
\cite[Theorem~1.3]{M17}. In the range
$s+(n-1)t/n>n$, the upper bound
\[
 N-\left(s+\frac{n-1}{n}t-n\right)
\]
holds 
by \cite[Theorem~4.1]{M24}.

In the survey \cite[(7)--(8)]{MSurvey}, the first author
asked under what conditions the lower bound $s+t-n$
holds for a set of translations of positive Lebesgue
measure for almost all $g$. For arbitrary Borel sets
with $s+t>n$, it was conjectured that the same conclusion
holds with $s+t-n-\epsilon$ in place of $s+t-n$ for every
$\epsilon>0$. Despite the progress made in \cite{PST},
even in the plane the case $1<s=t\le s_0$ remained open.
In the present paper we prove the exact lower bound
under the Hausdorff measure assumptions in the full
range $s+t>n$.

\subsection{The intersection theorem}
\label{subsec:intersection-statement}

Our main result is the following theorem. In addition to
the two conclusions concerning the dimension of the
intersections, we obtain a nontrivial bound for the
Hausdorff dimension of the exceptional set of rotations.

\begin{theorem}\label{thm:main}
Let $n\ge2$, $0<s,t\le n$ and $S=s+t>n$. Suppose that
$E,F\subset\R^n$ are Borel sets with
\[
 0<\HH^s(E)<\infty,\qquad 0<\HH^t(F)<\infty.
\]
There are a number $\lambda=\lambda(n,S)>0$ and a Borel
set $\mathcal E\subset O(n)$ with $\Dim\mathcal E\le N-\lambda$
such that for every $g\notin\mathcal E$,
\begin{equation}\label{eq:main}
 \LL^n\{z:\Dim(E\cap(gF+z))\ge S-n\}>0.
\end{equation}
For each such $g$, the same dimension bound holds at
$z=x-gy$ for $(\HH^s|_E)\otimes(\HH^t|_F)$ almost all
$(x,y)$.
\end{theorem}

For example, suppose that $E$ and $F$ satisfy the hypotheses
of Theorem~\ref{thm:main} with $n=2$ and $s=t=6/5$.
By \cite[Theorem~1.1]{PST}, we have $\Dim(E-gF)=2$
for almost all $g$. Theorem~\ref{thm:main} shows that
the intersections have Hausdorff dimension at least $2/5$
for a set of translations of positive Lebesgue measure,
outside a set of rotations of dimension strictly less
than one. More generally, when $s=t$, our only dimensional
assumption is $s>n/2$. We do not address the question of
the optimal exceptional dimension.

We now deduce the assertion for arbitrary Borel sets. 
Suppose only that $s=\Dim E$,
$t=\Dim F$ and $s+t>n$. Choose positive numbers $s_j<s$
and $t_j<t$ increasing to $s$ and $t$, respectively,
with $s_j+t_j>n$. By \cite[Theorem~8.13]{M95}, there are
compact sets $E_j\subset E$ and $F_j\subset F$ such that
\[
 0<\HH^{s_j}(E_j)<\infty,\qquad
 0<\HH^{t_j}(F_j)<\infty.
\]
Applying Theorem~\ref{thm:main} to each pair, we see that
outside the union of the exceptional sets, which has
Haar measure zero, for every $\epsilon>0$,
\[
 \LL^n\{z:\Dim(E\cap(gF+z))\ge s+t-n-\epsilon\}>0.
\]
Indeed, it suffices to choose $j$ such that
$s_j+t_j>s+t-\epsilon$. Note that the set of translations
may depend on $\epsilon$.

\subsection{An averaged Fourier estimate}
\label{subsec:annular-statement}

Both conclusions of Theorem~\ref{thm:main} will be deduced
from an estimate for the distribution of the differences
$x-gy$. Let $\mu,\nu$ be compactly supported finite
Borel measures on $\R^n$. Write $\Pi=\mu\otimes\nu$ and
$\lambda_g=(T_g)_\#\Pi$ for the image measure under $T_g$.
Thus, for a Borel set $Z\subset\R^n$,
\[
 \lambda_g(Z)=\iint \mathbf 1_Z(x-gy)\,d\mu(x)\,d\nu(y).
\]
Suppose that $\mu$ and $\nu$ are probabilities carried by
$E$ and $F$, respectively. A lower bound for
$\Dim(E\cap(gF+z))$ at $z=x-gy$ for $\Pi$ almost all
$(x,y)$ is equivalent to the same bound for $\lambda_g$
almost all $z$. If $\lambda_g$ is absolutely continuous
with respect to $\LL^n$, every set of full
$\lambda_g$-measure has positive Lebesgue measure.

For $r>0$, let $M_\mu(r)=\sup_x\mu(B(x,r))$.
We call $\mu$ an $s$-Frostman measure if
$M_\mu(r)\le Cr^s$ for $0<r\le1$.
In what follows, $s$ and $t$ denote the Frostman exponents
of $\mu$ and $\nu$, respectively, and $C$ is a constant
which may change from one estimate to the next.

We first explain how the dimensional restriction in
the earlier results arises from an averaged $L^2$ estimate
for $\lambda_g$. We use the Fourier transform
\[
 \widehat\mu(\xi)=\int e^{-2\pi i x\cdot\xi}\,d\mu(x),
 \qquad \xi\in\R^n,
\]
and the same convention for functions. Then
\[
 \widehat{\lambda_g}(\xi)
 =\widehat\mu(\xi)\widehat\nu(-g^{-1}\xi).
\]

Let $\varphi_0$ be a smooth radial function equal to one
on $B(0,1)$ and zero outside $B(0,2)$. Set
$\varphi(\xi)=\varphi_0(\xi)-\varphi_0(2\xi)$. For a
dyadic number $R\ge2$, define the annular projection
$P_R$ by
\[
 \widehat{P_Rf}(\xi)=\varphi(\xi/R)\widehat f(\xi).
\]
We write $\|\cdot\|_p$ for the $L^p(\R^n)$ norm and
denote the normalized surface measure on $S^{n-1}$
by $\sigma^{n-1}$.

By Plancherel's theorem and the invariance of Haar measure,
\[
 \int_{O(n)}\|P_R\lambda_g\|_2^2\,dg
 =
 \int_{\R^n}|\varphi(\xi/R)|^2|\widehat\mu(\xi)|^2
 \left(
 \int_{S^{n-1}}|\widehat\nu(|\xi|\theta)|^2
 \,d\sigma^{n-1}(\theta)
 \right)d\xi.
\]
On the support of $\varphi(\xi/R)$, the spherical average
is bounded by $C_\epsilon R^{-(n-1)t/n+\epsilon}$
for every $\epsilon>0$. For $t>n/2$, this follows from
the work of Wolff \cite{Wolff} in the plane and Du and
Zhang \cite{DZ} in higher dimensions; see
\cite[(4.1)]{M24}. For $t\le n/2$, the decay of
$\widehat{\sigma^{n-1}}$ and the ball bound on $\nu$
give the estimate
\[
 C_\epsilon R^{-\min\{t,(n-1)/2\}+\epsilon},
\]
which suffices for our purpose; see
\cite[Lemma~3.15]{Mattila}. The ball bound on $\mu$
also gives
\[
 \int_{B(0,2R)}|\widehat\mu(\xi)|^2\,d\xi
 \le CR^{n-s},
\]
as can be seen by majorizing the indicator of the ball
by a Gaussian, or see \cite[Section~3.8]{Mattila}. Consequently,
\[
 \int_{O(n)}\|P_R\lambda_g\|_2^2\,dg
 \le C_\epsilon R^{n-s-(n-1)t/n+\epsilon}.
\]
When $s+(n-1)t/n>n$, summing over dyadic $R$ gives
that $\lambda_g$ has an $L^2$ density for almost all $g$.
In particular, in the plane with $s=t$, this holds
when $s>4/3$. The second, third, and fourth authors
went beyond this dimensional threshold in
\cite[Theorem~1.2]{PST}, obtaining absolute continuity
for two planar Frostman probabilities whenever
$\min\{s,t\}>s_0$.

One difficulty with the $L^2$ approach is that a small
part of the measure may make a large contribution to
the second moment. In $L^1$, however, we can discard
such a part at a cost proportional to its mass.
Indeed, since the kernel of $P_R$ has uniformly bounded
$L^1$ norm,
\[
 \|P_R\tau\|_1\le C\tau(\R^n)
\]
for every finite positive measure $\tau$.

This motivates our approach based on the mean $L^1$
norm of the annular projections. The main analytic
result of this paper is the following proposition,
which gives power decay throughout the range $s+t>n$.

\begin{proposition}\label{prop:shell}
Let $\mu,\nu$ be Frostman probability measures of
exponents $s,t\in(0,n)$, respectively, supported in
a fixed ball in $\R^n$. If $s+t>n$, there is a
$\kappa=\kappa(n,s,t)>0$ such that
\begin{equation}\label{eq:decay}
 \int_{O(n)}\|P_R\lambda_g\|_1\,dg\le CR^{-\kappa}.
\end{equation}
The constant $C$ may depend also on the support ball,
the cutoff and the Frostman constants.
\end{proposition}

The power decay in \eqref{eq:decay} yields more than
absolute continuity. Since $\mu$ and $\nu$ are probabilities,
we have $\|P_R\lambda_g\|_\infty\le CR^n$. Hence, for $p>1$,
\[
 \int_{O(n)}\|P_R\lambda_g\|_p^p\,dg
 \le (CR^n)^{p-1}
 \int_{O(n)}\|P_R\lambda_g\|_1\,dg
 \le C_pR^{n(p-1)-\kappa}.
\]
Taking $1<p<1+\kappa/n$, the $p$th roots of these bounds
are summable over dyadic $R$. Adding the low frequency
term gives an averaged $L^p$ estimate for the densities
of $\lambda_g$.

To obtain the dimension bound for the intersections,
we also need to understand how the estimates depend on
the masses of the measures when they are restricted
to small cubes. Following the arguments in \cite{M24}
and \cite{PST}, we use this dependence in
Section~\ref{sec:transfer} to estimate the conditional
measures of $\Pi$ on the fibres of $T_g$. This allows
us to deduce Theorem~\ref{thm:main} from
Proposition~\ref{prop:shell}.

The proof of Proposition~\ref{prop:shell} occupies
Sections~\ref{sec:prelim}--\ref{sec:iteration}.
We now describe the main ideas of the proof.

\subsection{Outline of the proof}

Suppose that \eqref{eq:decay} fails. Along a sequence of dyadic
scales $R$ tending to infinity we can then find pairs of
probabilities for which the mean norm is at least $R^{-\epsilon}$
for each fixed $\epsilon>0$ and all sufficiently large $R$.
We call a mass or a norm satisfying this lower bound \emph{large}.
We shall see that
a large norm forces the measures to concentrate near a pair of
affine planes. It also restricts the directions of the frequencies
that can contribute to the norm.

\emph{An estimate for the projected mass.}
Let $\delta=R^{-1}$. We first estimate the mass of those pairs
$(x,y)$ for which the image measure is large near $x-gy$.
For every $\epsilon>0$ there is a $c>0$ such that
\[
 \int_{O(n)}\Pi\{(x,y):
  \lambda_g(B(x-gy,\delta))\ge\delta^{n-\epsilon}\}\,dg
       \le\delta^c .
\]
Proposition~\ref{prop:positive} requires only a bound on the
product $M_\mu(r)M_\nu(r)$ at scales $\delta\le r\le1$.
In particular, the estimate holds if this product is at most
$Cr^n$. This is useful since the individual ball bounds may
change substantially when we restrict the measures to small
cubes and rescale them. In Section~\ref{sec:prelim} we choose
scales at which a bound on the product persists for most pairs
of cubes.

To prove the estimate we vary the rotation in a random
two-dimensional subspace. The planar change of variables introduced by
the second, third, and fourth authors in
\cite[Lemma~2.2]{PST} turns the rotated differences
into sections of lines in three dimensions. The tube estimate of Wang and Zahl
\cite[Theorem~1.2]{WZ} bounds the mass that these lines can
contribute to a small set of rotation and translation parameters.
In Section~\ref{sec:positive} we show that failure of the projected
mass estimate would force concentration near a hyperplane and
an affine relation there which contradicts the product bound.
By averaging translated copies we obtain an estimate also for
restrictions of small mass. This allows us to truncate the
smoothed projected densities with a small error in $L^1$.

\emph{Lines in the fibres.}
For fixed $g$ and $z$ the equation $x-gy=z$ leaves $n$ free
coordinates. We use one real coordinate $u$ and a vector
$A\in\R^{n-1}$. For a frequency in the annulus, linearization
in $g$ determines a slope $\beta\in\R^{n-1}$. The first
variation of the phase, with $z$ fixed, depends on the free
coordinates through $A-\beta u$. Applying Plancherel's theorem to the
truncated densities in Section~\ref{sec:hd-analytic}, we find
that a large mean norm forces concentration near lines. More
precisely, for each rotation and each small image cube we can
choose a slope $\beta$ and an intercept $b\in\R^{n-1}$ so that
the points near the resulting lines $A=\beta u+b$ have large
total mass after averaging over the rotations. The line may depend on both
the rotation and the cube.

\emph{Variation of the line directions.}
Comparing the lines for nearby rotations in Section~\ref{sec:angular},
we obtain an affine approximation to the slope. Its linear part
also gives a relation between the coordinates of $x$ and $y$.
At successive scales this relation restricts the projections
of both sets. It yields two linear maps whose ranks add up to
$n-1$ after small singular values are discarded. Their kernels,
with one additional direction on each side, give the directions
of two affine planes of dimensions $k,l$ with $k+l=n+1$. These
planes may depend on $g$.

\emph{A common pair of planes.}
In Section~\ref{sec:local-planes} we recover the lines from
coarser image cubes up to a short list of choices. By estimating
the intersections of plane neighbourhoods we can assign a plane
to each cube of the first measure independently of the rotation
and of the cube of the second measure. The same holds for the
second measure. In Section~\ref{sec:match} we compare these
assignments at two scales for pairs of points with nearby images.
This gives a single pair of affine planes on a large part of the
incidence set.

\emph{Restriction of the measures and the frequencies.}
A pair of plane neighbourhoods of large mass need not retain a
large Fourier contribution. In Section~\ref{sec:iteration} we
fix a width and group points according to the largest mass
of a plane neighbourhood of this width containing the point. An overlap estimate
allows us to select a pair on which the mean norm stays large.
Let $V$ and $W$ be the direction spaces of the chosen planes.
If frequencies far in direction from either $V$ or $gW$ still
made a large contribution, the same argument would give another
pair of planes. The overlap estimate forces the two pairs to be
close, contradicting the separation of the directions.

\emph{Iteration and cone decoupling.}
We repeat this argument, reducing the spatial and angular
widths by a fixed power of $R$ at each step. For the final estimate, observe that a
frequency $\xi$ in $x-gy$ gives frequencies $\xi$ and $-g^{-1}\xi$
of equal length in the two variables. Let $w$ be the angular
width of the restrictions to $V$ and $W$. Localizing the second
direction to a cap of radius $w$ places the relevant partial
Fourier transform near a cone of relative thickness of order
$w^2$. In Lemma~\ref{lem:hd-cone} we use the cone decoupling
theorem of Bourgain and Demeter \cite[Theorem~1.2]{BD} to
exploit this restriction. Set $D=S-n$ and $D_*=\min\{D,1\}$.
For every fixed $\epsilon>0$ the final angular width satisfies
$w\le R^{-1/2+D_*/8+\epsilon/4}$ for large $R$. By duality
the sixth power of the retained mean norm is then bounded by
\[
 C_\epsilon R^{1-D+\epsilon/2}w^2
 \le C_\epsilon R^{-D+D_*/4+\epsilon}.
\]
Taking $0<\epsilon<D/2$ gives the desired contradiction and
proves Proposition~\ref{prop:shell}.

\emph{From the image measure to intersections.}
In Section~\ref{sec:transfer} we first choose a common decay
exponent for all pairs with sum $S$. A slightly smaller pair
of Frostman exponents works in a neighbourhood of each pair
$(s,t)$, and the segment $s+t=S$ in $[0,n]^2$ is compact. We
retain part of the decay in \eqref{eq:decay} when we replace
Haar measure by a Frostman probability on $O(n)$ of exponent
sufficiently close to $N$. This gives the uniform estimate for
the exceptional dimension.

To pass from the resulting $L^p$ bound to the fibres,
we follow the methods developed by the first author
in \cite[Theorem~3.1]{M24} and by the second, third,
and fourth authors in \cite[Proposition~8.2]{PST}. By averaging translated copies of
the restricted measures, we obtain a bound for the integral of
the $p$th power of the density which is linear in the product of
their masses. After rescaling and summing over pairs of cubes
of side $r$, this gives the factor $r^{(s+t-n)(p-1)}$.
It follows that outside the exceptional set of rotations, for
$\lambda_g$ almost all $z$, the \emph{conditional measure} of
$\Pi$ on $T_g^{-1}(z)$ gives zero mass to sets of dimension less
than $s+t-n$. Finally, up to null sets the two Hausdorff measures
in Theorem~\ref{thm:main} are exhausted by bounded restrictions
satisfying the corresponding Frostman bounds. Applying the result
to these restrictions and using the similarity at the beginning
of this section gives the desired lower bound for the intersections.

Figure~\ref{fig:proof} shows how the main results enter the proof.
In Sections~\ref{sec:angular} and~\ref{sec:local-planes} we use
Lemma~\ref{lem:conditional} (\S\ref{subsec:conditional}) to make choices
in conditional probability spaces. In Sections~\ref{sec:local-planes}--\ref{sec:iteration}
we use Lemma~\ref{lem:plane-overlap} (\S\ref{subsec:overlap}) to estimate
the overlap of plane neighbourhoods.

\medskip
\noindent\begin{minipage}{\linewidth}
\centering
\begin{tikzpicture}[
  x=1pt,y=-.984pt,
  result/.style={draw=black!70,line width=.45pt,fill=white,
    text width=138pt,align=center,inner xsep=2pt,inner ysep=4pt,
    minimum height=34pt,outer sep=.3pt,
    font=\fontsize{9.5}{11.5}\selectfont},
  group/.style={result,minimum height=43pt},
  outcome/.style={result,text width=262pt,line width=.65pt},
  link/.style={-{Stealth[length=4.4pt,width=4.1pt]},
    draw=black!82,line width=.55pt,shorten >=1pt,shorten <=1pt}
]
\node[result] (planar) at (0,0)
  {\textbf{Planar estimate}\\
   Lemma~\ref{lem:test} in \S\ref{sec:planar-inputs}};
\node[result] (scales) at (160,0)
  {\textbf{Choice of scales}\\
   Lemmas~\ref{lem:regularize}--\ref{lem:contacts} in \S\S\ref{sec:scales}--\ref{subsec:contacts}};
\node[result] (strip) at (320,0)
  {\textbf{Concentration in a strip}\\
   Lemmas~\ref{lem:angle}--\ref{lem:pinned} in \S\S\ref{subsec:angles}--\ref{subsec:strip}};

\node[group] (mass) at (0,56)
  {\textbf{Projected mass}\\
   Proposition~\ref{prop:positive} in \S\ref{subsec:critical}\\
   Lemma~\ref{lem:hd-copies} in \S\ref{subsec:copies}};
\node[group] (bounds) at (160,56)
  {\textbf{Product labels and}\\
   \textbf{conditional mass bounds}\\
   \S\ref{subsec:label}};
\node[group] (affine) at (320,56)
  {\textbf{Affine approximations}\\
   Lemma~\ref{lem:multi-affine} in \S\ref{subsec:multi-affine}\\
   Lemma~\ref{lem:coherence} in \S\ref{subsec:coherence}};

\node[group] (lines) at (0,116)
  {\textbf{Line incidences}\\
   Lemma~\ref{lem:hd-analytic} in \S\ref{subsec:line-estimate}};
\node[group] (cubes) at (160,116)
  {\textbf{Planes for individual cubes}\\
   Lemma~\ref{lem:assign} in \S\ref{subsec:incidence}\\
   Proof in \S\ref{subsec:assignment-proof}};
\node[group] (planes) at (320,116)
  {\textbf{Planes for a fixed rotation}\\
   Lemma~\ref{lem:normal-planes} in \S\ref{subsec:scaled-graph}};

\node[group] (outside) at (0,176)
  {\textbf{Directions outside a sector}\\
   Lemma~\ref{lem:hd-exclusion} in \S\ref{subsec:hd-exclusion}};
\node[group] (common) at (160,176)
  {\textbf{A common pair of planes}\\
   Proposition~\ref{prop:rigidity} in \S\ref{sec:match}\\
   Proof in \S\ref{subsec:common-proof}};
\node[group] (compare) at (320,176)
  {\textbf{Comparison of planes}\\
   Lemma~\ref{lem:global-rigid} in \S\ref{subsec:global-rigid}};

\node[result,text width=179pt] (narrow) at (51,232)
  {\textbf{Reduction to a narrow sector}\\
   Lemma~\ref{lem:narrow} in \S\ref{subsec:narrow}};
\node[result,text width=179pt] (cone) at (269,232)
  {\textbf{Cone estimate}\\
   Lemma~\ref{lem:hd-cone} in \S\ref{sec:hd-cone}};

\node[outcome,fill=black!5] (decay) at (160,284)
  {\textbf{Decay of the mean annular norm}\\
   Proposition~\ref{prop:shell} in \S\ref{subsec:annular-statement}\quad
   Proof in \S\ref{subsec:annular-proof}};
\node[outcome] (fibres) at (160,335)
  {\textbf{Dimension of the conditional measures}\\
   Proposition~\ref{prop:transfer} in \S\ref{subsec:transfer}};
\node[outcome,fill=black!5] (main) at (160,386)
  {\textbf{The intersection theorem}\\
   Theorem~\ref{thm:main} in \S\ref{subsec:intersection-statement}\quad
   Proof in \S\ref{subsec:intersection-proof}};

\draw[link] (planar) -- (mass);
\draw[link] ([xshift=-60pt]scales.south) -- ([xshift=60pt]mass.north);
\draw[link] (mass) -- (bounds);
\draw[link] (mass) -- (lines);
\draw[link] (lines) -- (outside);
\draw[link] (strip) -- (affine);
\draw[link] (affine) -- (planes);
\draw[link] (planes) -- (cubes);
\draw[link] (bounds) -- (cubes);
\draw[link,rounded corners=2pt] ([xshift=-55pt]bounds.south)
  -- (105,86) -- (80,86) |- (common.west);
\draw[link] (cubes) -- (common);
\draw[link] (compare) -- (common);
\draw[link] (outside.south) -- ([xshift=-51pt]narrow.north);
\draw[link] ([xshift=-37pt]common.south) -- ([xshift=72pt]narrow.north);
\draw[link] (narrow.south) -- ([xshift=-109pt]decay.north);
\draw[link] (cone.south) -- ([xshift=109pt]decay.north);
\draw[link] (decay) -- (fibres);
\draw[link] (fibres) -- (main);
\end{tikzpicture}

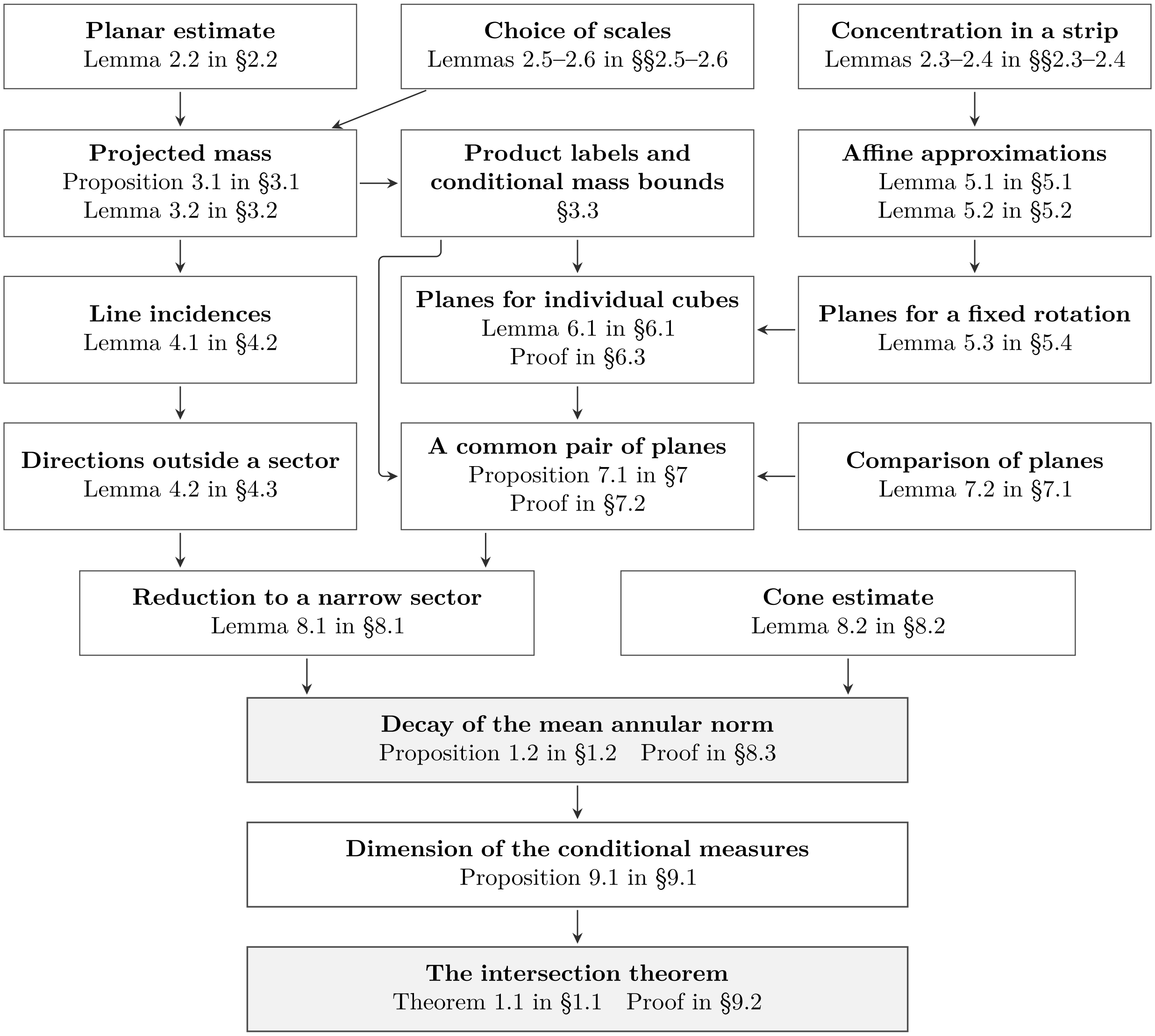
\captionof{figure}{Main steps in the proof of Theorem~\ref{thm:main}.
The arrows point from the results to their applications.}
\label{fig:proof}
\end{minipage}

\subsection*{AI disclosure}\label{subsec:ai-disclosure}

Guangzeng Yi obtained the first proof of Theorem 1.1 with the assistance of GPT 6.3 and communicated it to the first author. With Yi's permission, the proof was subsequently shared with the other three authors.

The problem addressed in Theorem 1.1 had already been part of our research, and in an earlier paper [12], the second, third, and fourth authors had established the sharp dimension bound in the planar case. Motivated by Yi's result, we decided to revisit the problem and investigate whether a different proof could be developed along the lines of our earlier planar work. With the assistance of GPT 6.3, we obtained an alternative proof, several ingredients of which differ from those in Yi's argument.

The present paper constitutes a separate research project and will not subsume our earlier work [12].  Moreover, a more general theory based on these ideas will be developed in the next version of this paper.

\section{Preliminaries}\label{sec:prelim}

We shall need two estimates for measures in the plane. The first
bounds the integral of the projected mass over a set of
angles and translations. The second gives concentration in a strip when relatively
few directions occur at many points. We use them in
Sections~\ref{sec:positive} and~\ref{sec:angular}, respectively.
We also give the selection arguments used to pass to suitable
scales and restrictions of the measures.

We write $P_V$ for orthogonal projection onto a linear subspace
$V$ and $\|\mu\|$ for the total mass of a finite measure $\mu$.
For a finite set $A$ we write $|A|$ for its cardinality.
The notation $X\lesssim Y$ means that $X\le CY$ for a constant
$C$ independent of the scale under consideration. We write
$X\sim Y$ if $X\lesssim Y\lesssim X$.

\subsection{Measurability and conditional selection}\label{subsec:conditional}

For fixed $g$, the set in \eqref{eq:main} is Lebesgue measurable.
To see this, write $K_z=E\cap(gF+z)$. For a positive rational
$b<S-n$, consider the pairs $(z,\sigma)$ with $\sigma$ a Borel
probability on $\R^n$, $\sigma(K_z)=1$ and
$\sigma(B(x,r))\le C r^b$ for some integer $C\ge1$ and all balls.
These pairs form a Borel set when the space of probabilities carries
the weak topology. The map $(z,\sigma)\mapsto\sigma(K_z)$ is Borel
by integration of the jointly Borel function
$\mathbf 1_E(x)\mathbf 1_F(g^{-1}(x-z))$ against $\sigma$.
For the ball condition, use rational centres and positive rational radii,
since any ball is contained in such balls with radii tending to
its own. Radii greater than one impose no restriction.
Projecting onto $z$ gives an analytic set. By Frostman's lemma for
Borel sets \cite[Theorem~2.7]{Mattila}, the intersection of these
sets over $b$ is exactly $\{z:\Dim K_z\ge S-n\}$. This set is
analytic and hence Lebesgue measurable. In Section~\ref{sec:transfer}
we obtain a Borel subset of positive volume for each
$g\notin\mathcal E$.

In the sequel $R$ tends to infinity along a sequence. We write
$X\le R^{o(1)}$ if $X\le R^\epsilon$ eventually for each fixed
$\epsilon>0$, and similarly for $X\ge R^{-o(1)}$. We call a list
\emph{small} if it has at most $R^{o(1)}$ members and an event
\emph{large} if it has probability at least $R^{-o(1)}$.
A \emph{power saving} is a bound $O(R^{-c})$ for some fixed $c>0$.
To prove that an event is large it suffices to exclude a power
saving along every subsequence.

If we have a power saving for the exceptional mass at each fixed error exponent,
we can let the error exponent tend to zero sufficiently slowly to
lose a negligible fraction of any given large event. The same
argument works for finitely many tests. For an increasing sequence
of finite lists we first prove the assertion for each list and
then choose a diagonal sequence.

We use the following observation to make choices separately in
conditional probability spaces without dividing by the number of cells.

\Needspace{5\baselineskip}
\begin{lemma}\label{lem:conditional}
Let $(X_R,\mu_R)$ be probability spaces, let $X_R^*\subset X_R$
be measurable and let $0\le G_R\le F_R\le1$ be measurable functions.
Suppose that $\int_{X_R^*} F_R\,d\mu_R\ge R^{-o(1)}$.
Assume that along every subsequence and for every choice
$x_R\in X_R^*$ on that subsequence,
\[
 F_R(x_R)\ge R^{-o(1)}\quad\Longrightarrow\quad
 G_R(x_R)\ge R^{-o(1)} .
\]
Then $\int_{X_R^*}G_R\,d\mu_R\ge R^{-o(1)}$.
\end{lemma}
\begin{proof}
Suppose that the last integral is at most $R^{-c}$ on a subsequence
for some $c>0$. Let $Y_R=\{x\in X_R^*:G_R(x)\le R^{-c/2}\}$. By
Markov's inequality,
\[
 \mu_R(X_R^*\setminus Y_R)\le R^{-c/2},\qquad
 \int_{Y_R}F_R\,d\mu_R\ge\int_{X_R^*}F_R\,d\mu_R-R^{-c/2}
 \ge R^{-o(1)}.
\]
Choose $x_R\in Y_R$ with $F_R(x_R)$ at least half the integral
over $Y_R$. Then $G_R(x_R)\le R^{-c/2}$, contrary to the hypothesis.
This proves the lemma.
\end{proof}

In applications $F_R$ is the mass of a conditional section and
$G_R$ is the largest mass retained by an allowed choice on that
section. We first restrict to outer variables $X_R^*$ on which the
auxiliary estimates hold uniformly. An estimate in the mean is
converted to such a bound by discarding exceptional variables
before choosing a section.
All selections of geometric parameters below can be made from finite
meshes with an enlargement of the tolerances. We use measurable
choices, working in the completions of the finite measures if needed.

\subsection{A planar estimate for rotated differences}\label{sec:planar-inputs}

Let $R_\vartheta$ denote rotation through the angle
$\vartheta$ in the plane. We follow the approach
developed by the second, third, and fourth authors
in \cite{PST}. A change of variables takes the
graph of $\vartheta\mapsto x-R_\vartheta y$ to part
of a line in $\R^3$. We shall apply the tube estimate of Wang and
Zahl \cite[Theorem~1.2]{WZ} to a finite family of these lines.

Let $J$ be the counterclockwise quarter turn in $\R^2$ and let
$I=[-2\arctan(1/4),2\arctan(1/4)]$. Since
$R_\vartheta=(I_2-\tau J)^{-1}(I_2+\tau J)$ for
$\tau=\tan(\vartheta/2)$, we have
\begin{equation}\label{eq:cayley}
 (I_2-\tau J)(x-R_\vartheta y)=p+\tau v,\qquad
 p=x-y,\qquad v=-J(x+y).
\end{equation}
Here $I_2$ is the identity matrix. Let $\eta$ be a finite
positive measure on pairs $x,y\in B(0,10^{-3})$. In geometric
tests we view it in the linear coordinates $(p,v)$. Let
$\ell_{p,v}$ be the unit line segment in $\R^3$ on
$(\tau,p+\tau v)$ centred at $(0,p)$. Write
$\mathcal A(W)=\{(p,v):\ell_{p,v}\subset W\}$.

\Needspace{5\baselineskip}
\begin{lemma}\label{lem:test}
Fix $C_1\ge1$ and $0<r<1$. Suppose that
\begin{equation}\label{eq:prisms}
 \eta(\mathcal A(W))\le C_{\rm t} d_1d_2,\qquad
 \eta(B(z_0,d))\le C_{\rm t} d^2
\end{equation}
for all rectangular prisms $W$ of dimensions $d_1,d_2,d_3$
in arbitrary orientations with $r\le d_1\le d_2\le 8$,
$0<d_3\le8$, and all parameter balls with $r\le d\le 8$.
Let $\Lambda_\vartheta=(T_{R_\vartheta})_\#\eta$
and $U_r(\vartheta,z)=r^{-2}\Lambda_\vartheta(B(z,C_1r))$.
For each $\epsilon>0$ there exist $Q>1$ and $C_\epsilon$
independent of $r$ such that, for every measurable
$\Omega\subset I\times\R^2$,
\begin{equation}\label{eq:test}
 \int_\Omega U_r(\vartheta,z)\,d\vartheta\,dz
 \le C_\epsilon\left(C_{\rm t}r+
 \|\eta\|^{1-1/Q}\big(r^{-\epsilon}C_{\rm t}|\Omega|\big)^{1/Q}\right).
\end{equation}
The constants may depend on $C_1$.
\end{lemma}

\begin{proof}
Fix $\epsilon>0$. We may take $r$ sufficiently small in terms of
$C_1,\epsilon$, in particular so that the tube theorem below applies
at radius $C_2r$, where $C_2$ is a sufficiently large constant
depending on $C_1$. For $r\ge r_0(C_1,\epsilon)>0$ Fubini's theorem
and \eqref{eq:prisms} give
\[
 \int_\Omega U_r\lesssim_{C_1}\|\eta\|\le C_{\rm t}\lesssim_{C_1,\epsilon} C_{\rm t}r.
\]
By homogeneity we may assume $C_{\rm t}=1$, so that $\|\eta\|\le1$.
Transform $\Omega$
to $\Omega'$ by $(\vartheta,z)\mapsto(\tau,(I_2-\tau J)z)$.
The Jacobian and its reciprocal are bounded. Let
$\mathcal T_{p,v}$ be the $\rho$-neighbourhood of $\ell_{p,v}$ with
$\rho=C_2r$ for a sufficiently large fixed $C_2$.
These tubes lie in the unit ball and the segments extend
beyond the entire time interval $[-1/4,1/4]$.
By \eqref{eq:cayley} and Fubini the integral on the left,
denoted by $\mathcal I$, satisfies
\[
 \mathcal I\le C_3\int \frac{|\mathcal T_{p,v}\cap\Omega'|}{|\mathcal T_{p,v}|}\,d\eta(p,v).
\]
We may suppose $\mathcal I>2C_3r$. The set
\[
 X=\{(p,v): |\mathcal T_{p,v}\cap\Omega'|\ge\lambda_0|\mathcal T_{p,v}|\},
 \qquad \lambda_0=\frac{\mathcal I}{2C_3\|\eta\|},
\]
then satisfies $\eta(X)\ge \mathcal I/(2C_3)>r$.

We shall select tubes satisfying the counting hypothesis of
\cite[Theorem~1.2]{WZ}. Let $D_{\rm t}=\log(1/\rho)$ and choose
$N_{\rm t}=\lfloor\eta(X)/(\rho^2D_{\rm t}^4)\rfloor$ independent parameters with
distribution $\eta|_X/\eta(X)$. Then $N_{\rm t}$ tends
to infinity uniformly as $r$ tends to zero. For a prism of
dimensions $d_1,d_2,d_3$ as in \eqref{eq:prisms}, the expected
number of sampled axes it contains is at most
$d_1d_2/(\rho^2D_{\rm t}^4)$.

Consider any prism of dimensions $a,b,2$ containing a sampled
tube, with $a\le b$. Necessarily $a,b\ge2\rho$. For containment
of tubes in the unit ball one can first intersect each transverse
coordinate interval with $[-1,1]$ in the frame of the prism
and enlarge to length $\min(a,2)$ or $\min(b,2)$, respectively.
The centres are then bounded and all three lengths are at most
two. There is a list of at most $C\rho^{-C}$ test prisms such
that every resulting prism lies in one of them with transverse
lengths $d_1\le 2a$, $d_2\le 2b$, both between $\rho$ and four,
and third length at most three. To obtain the list, round the centre and an
orthonormal frame on nets of mesh $c\rho$ and round each length
up on the same mesh after adding $C'c\rho$. A sufficiently large
fixed $C'$ absorbs the rounding errors on this bounded region,
and $c$ can then be taken sufficiently small. Reorder the first
two lengths if needed.

For a test prism write $\chi=d_1d_2/\rho^2$. The binomial upper
tail bound gives probability at most $(e/(2D_{\rm t}^4))^{2\chi}$ of
more than $2\chi$ sampled axes, for $\chi\ge D_{\rm t}$ and $r$ small. Since
\[
 C\rho^{-C}\left(\frac{e}{2D_{\rm t}^4}\right)^{2D_{\rm t}}=o(1),
\]
all these bounds hold simultaneously with probability tending to
one. If $\chi<D_{\rm t}$, the larger transverse length is at most $\rho D_{\rm t}$.
Any two axes in such a prism have parameter distance $O(\rho D_{\rm t})$.
In fact, the two transverse unit normals have scalar products $O(\rho D_{\rm t})$
with the direction of each unit segment. The long axis is
therefore within $O(\rho D_{\rm t})$ up to sign of that direction, so
its time component has modulus at least $1/2$. On each common
time slice the spatial diameter of this prism is $O(\rho D_{\rm t})$,
by projection along the long axis. Comparing at times $0$ and
$1/3$ gives the asserted parameter bound.

For a sufficiently large fixed $C_4$, the expected number of
sampled pairs at parameter distance at most $C_4\rho D_{\rm t}$ is
\[
 \lesssim_{C_4} N_{\rm t}^2(\rho D_{\rm t})^2/\eta(X)\lesssim_{C_4} N_{\rm t}/D_{\rm t}^2
\]
by the ball hypothesis. Hence, one can choose a realization and
remove one member of each close pair, retaining at least $N_{\rm t}/2$
axes without increasing any of the preceding counts.
Every test prism with $\chi<D_{\rm t}$ now contains at most one retained axis.
The tubes are also \emph{essentially distinct}, that is, no two
overlap in more than half their volume. Otherwise the projection
of the overlap onto the time axis has length
bounded below since every time section has area $O(\rho^2)$.
At two times a fixed distance apart the corresponding lines are
then within $O(\rho)$ of each other. This forces parameter
distance $O(\rho)$, excluded by the separation.

It follows that each original $a\times b\times2$ prism contains
at most $100ab/\rho^2$ retained tubes, since $2\chi\le8ab/\rho^2$
for its enlarged test and $ab\ge4\rho^2$.
Wang and Zahl \cite[Theorem~1.2]{WZ}, applied with loss
$\epsilon/2$ and measurable sets $\mathcal T_{p,v}\cap\Omega'$, now give
some $K>1$ such that
\[
 |\Omega|\gtrsim |\Omega'|\gtrsim_\epsilon
 \rho^{\epsilon/2}\lambda_0^K N_{\rm t}\rho^2
 \gtrsim_\epsilon r^\epsilon \mathcal I^{K+1}\|\eta\|^{-K}.
\]
Here $\rho^{\epsilon/2}/D_{\rm t}^4\gtrsim_\epsilon r^\epsilon$.
Solving for $\mathcal I$ and restoring $C_{\rm t}$ proves \eqref{eq:test}
with $Q=K+1$.
\end{proof}

\subsection{Removing directions concentrated in short intervals}\label{subsec:angles}

We shall apply the two-ends estimate of Wang and Wu
\cite[Theorem~1.5]{WW} to a family of lines in the dual plane.
For this purpose we first remove a set of directions depending on
each point. We estimate the number of the remaining directions
for which a strip through the point has large mass.

For an angular mesh of step comparable to $r$ on $S^1$, write
$e_j$ for the cell centres and set
\[
 Q_{ji}=\{x:ir\le x\cdot Je_j<(i+1)r\},\qquad
 i_j(x)=i\quad\text{on }Q_{ji}.
\]
We may shift the grids in the normal directions and replace the
strip width $r$ by any fixed positive multiple of $r$.

\Needspace{5\baselineskip}
\begin{lemma}\label{lem:angle}
Let $\sigma$ be a probability on a fixed ball in $\R^2$
with $\sigma(B(x,u))\le C_0u^a$, $1<a<2$, $C_0\ge1$.
Fix $0<2\beta<\alpha<1$ and $r\le \upsilon<1$.
There are measurable $c_j(x)\in\{0,1\}$ such that for every $x$
the selected cells $c_j(x)=1$ can be covered by at most
$C r^{-\beta}\log^2(e/r)$ intervals of length $Cr^\alpha$.
Set
\[
 b_{ji}=\int_{Q_{ji}}(1-c_j)\,d\sigma,\qquad
 \mathcal D(x)=\{j:c_j(x)=0,\ b_{j,i_j(x)}>\upsilon\}.
\]
For every $\epsilon>0$,
\begin{equation}\label{eq:angular}
 r\int|\mathcal D(x)|\,d\sigma(x)
 \lesssim_{\epsilon,a,\alpha,\beta}
 C_0^{(4-a)/(2-a)}\log^{(4-a)/(2-a)}(e/r)
 r^{-(2\epsilon+a\alpha)/(2-a)}(r/\upsilon)^{2/(2-a)} .
\end{equation}
\end{lemma}

\begin{proof}
Partition the directions into a fixed number of charts and
rotate coordinates in each so that their slopes $\tau_j$ are
bounded and separated by at least a fixed multiple of $r$.
Call a strip \emph{eligible} if the integral of $1-c_j$ over it
exceeds $\upsilon$. Initially $c_j=0$. At each $x$ count the
directions for which $x$ belongs to an eligible strip and $c_j(x)=0$. Whenever
a slope interval of length $C_5 r^\alpha$ contains more than
$r^\beta/2$ times this count, set $c_j(x)=1$ on the entire
interval. For a measurable rule one uses an ordered finite grid
of intervals twice as long containing every interval of the
specified length, testing the grid intervals themselves.
Repeat until no interval meets this criterion. Recompute the
eligible strips and repeat if any strip has ceased to be eligible.
There are only finitely many strips on the support, and eligibility
can only be lost. At a fixed point every angular deletion reduces
its current count by a factor at most $1-r^\beta/2$, even across
successive rounds. Thus, there are at most
$O(r^{-\beta}\log(e/r))$ deletions at that point. The finite
rules are measurable and give the required covering. At the end
every interval of length $C_5 r^\alpha$ contains at most
$(r^\beta/2)|\mathcal D(x)|$ surviving directions at $x$.
The fixed $C_5$ will be taken large enough for the geometric
comparison below.

This selection rule is independent of $\epsilon$. For each fixed
$\epsilon>0$ we need only prove the estimate for sufficiently small
$r$. For $r\ge r_0>0$ the left side of \eqref{eq:angular} is
$O(1)$ by the mesh size, while $r/\upsilon\ge r_0$ and all other factors
on the right are at least one. This range is absorbed in the
constant, with $r_0$ chosen in terms of the fixed parameters.

For the present chart let $M_{\rm a}=r\int|\mathcal D(x)|\,d\sigma(x)$. The number of
final eligible strips is at most $M_{\rm a}/(r\upsilon)$ since $M_{\rm a}$ equals $r$
times the sum of their residual masses. In the dual plane
associate to $x$ the line
\[
 \ell_x=\{(\tau,x_2-\tau x_1):\tau\in\R\}.
\]
Apply a fixed dilation to the dual plane so that all
marked points at the chart slopes are in the half unit ball.
The map taking $x$ to the slope and intercept of the dilated line
is bi-Lipschitz on our bounded set. Let $\delta_0=c_0r$, with
$c_0>0$ sufficiently small. For $j\in \mathcal D(x)$ mark the image of
$(\tau_j,x_2-\tau_jx_1)$ under the dilation. The \emph{shading} $Y_x$ is
the union of the $\delta_0$-balls centred at these points.
These balls are disjoint. The shadings are contained in a set $U$
of area
\begin{equation}\label{eq:dual-area}
 |U|\lesssim rM_{\rm a}/\upsilon .
\end{equation}
Each eligible strip gives a single rectangle of area
$O(r^2)$ containing all the associated balls, since
$x_2-\tau_jx_1$ is determined within $O(r)$ by the strip.
Any $\delta_0\times\delta_0^\alpha$ rectangle intersects marks
whose slopes lie in an interval of length at most $C_5r^\alpha$,
including the ball radii. Hence, for each such rectangle $B$,
\[
 |B\cap Y_x|\le(r^\beta/2)|Y_x|\le\delta_0^{\beta/2}|Y_x|,
\]
since $r\le c_0$. This is the $(\alpha,\beta/2)$ \emph{two-ends
condition} needed below.

We give the passage to a separated set of lines explicitly.
For any measurable subset $X$ of positive $\sigma$-mass there
is a finite subset of $X$ whose dual lines are $\delta_0$-separated,
have cardinality at least $c\,\sigma(X)/(C_0r^a)$, and satisfy
the \emph{Katz--Tao bound} $O((u/\delta_0)^a)$ in every ball of radius
$\delta_0\le u\le1$ in the space of lines. To see this, use a
dyadic tree inside a fixed enclosing square down to a last side
length between $r$ and $2r$. Give each square $Q$ capacity
\[
 \left\lceil\frac{\sigma(X\cap Q)}{C_6C_0r^a}\right\rceil .
\]
For $C_6$ sufficiently large each leaf has capacity zero or one.
The sum of the child capacities is at least the parent capacity.
Distribute the capacity of the root in integers among its
children, and continue down the tree without exceeding any capacity.
Take one point of $X$ in each leaf assigned the integer one. In a square of side $u\ge r$
the count is $O((u/r)^a)$ by the capacity bound and a covering
by boundedly many dyadic squares. Keeping the largest of the
nine residue classes of the leaf indices modulo three in both
coordinates ensures separation comparable to $r$. The asserted
line properties follow by the bi-Lipschitz parametrization.
In particular, by decreasing $c_0$ one can even take the count
bound $(u/\delta_0)^a$ without a constant, using separation
for radii much smaller than $r$.

Group the points with $|\mathcal D(x)|>0$ into dyadic classes
$X$ where $b\le|\mathcal D(x)|<2b$, and write $\lambda_{\rm a}=c_7br$ with
a fixed small constant $c_7$ such that
$|Y_x|\ge\lambda_{\rm a}\delta_0$. On such a class
$|Y_x|\sim\lambda_{\rm a}\delta_0$. Take the separated line family
$\mathcal L$ just constructed in $X$. The concentration factor
from \cite[Definition~1.4]{WW} satisfies
\begin{align*}
 \gamma_{Y,2-a}
 &=\sup_{\ell_x\in\mathcal L,\ z\in\ell_x,\ \delta_0\le u\le1}
 (\delta_0/u)^{2-a}\delta_0^{-2}|B(z,u)\cap Y_x|\\
 &\lesssim\sup_{u\ge\delta_0}
 (\delta_0/u)^{2-a}\min(u/\delta_0,\lambda_{\rm a}/\delta_0)
 \lesssim (\lambda_{\rm a}/\delta_0)^{a-1}.
\end{align*}
Here the local area is bounded by the area of a piece of the
$\delta_0$-neighbourhood of a line and by the total shading area.
Wang and Wu \cite[Theorem~1.5]{WW} with the exponents $a$ and $2-a$ now give
\begin{align*}
 |U|&\gtrsim_\epsilon
 \delta_0^{\epsilon+a\alpha/2}
 \lambda_{\rm a}^{1/2}\delta_0^{(a-1)/2}\gamma_{Y,2-a}^{-1/2}
             \sum_{\ell_x\in\mathcal L}|Y_x|\\
 &\gtrsim_\epsilon r^{\epsilon+a\alpha/2}
              \lambda_{\rm a}^{(4-a)/2}\,\sigma(X)/C_0 .
\end{align*}
Since $\sigma(X)\le1$ and $2/(4-a)<1$, we have
\[
 r\int_X|\mathcal D(x)|\,d\sigma(x)
 \lesssim\lambda_{\rm a}\sigma(X)
 \lesssim_\epsilon C_0\,r^{-(2\epsilon+a\alpha)/(4-a)}
                   |U|^{2/(4-a)}.
\]
Summing over $O(\log(e/r))$ classes and using \eqref{eq:dual-area}
we obtain, if $M_{\rm a}>0$,
\[
 M_{\rm a}^{(2-a)/(4-a)}
 \lesssim_\epsilon C_0\log(e/r)\,r^{-(2\epsilon+a\alpha)/(4-a)}
 (r/\upsilon)^{2/(4-a)}.
\]
This proves \eqref{eq:angular} on this chart. Summing the finitely
many chart estimates completes the proof.
\end{proof}

\subsection{Concentration in a strip}\label{subsec:strip}

We use Lemma~\ref{lem:angle} to show that many pairs determining
few directions force concentration near one line. Here $r\to0$,
and we use the conventions of Subsection~\ref{subsec:conditional}. All
measures in this subsection have uniformly bounded supports.
\Needspace{5\baselineskip}
\begin{lemma}\label{lem:pinned}
For each $0<d<1$ there is an $a=a(d)\in(0,1)$ with the following
property. Suppose $\Gamma$ is a probability on the parameter plane
with $\Gamma(B(p,u))\le r^{-o(1)}u$ for $r\le u\le1$. Suppose
a set of pairs $(p,p_1)$ of $\Gamma\otimes\Gamma$-measure at least
$r^{o(1)}$ has the property that for each $p$ the directions of $p_1-p$
for the corresponding $p_1\ne p$ lie in at most $r^{-1+d}$ angular cells of step $r$.
Then some strip of width $r^a$ has $\Gamma$-mass at least $r^{o(1)}$.
\end{lemma}
\begin{proof}
Convolve $\Gamma$ with normalized area on the $r$-ball, writing
$\sigma$ for the result. For fixed $0<b<1$, the measure $\sigma$
is $(1+b)$-Frostman with constant $r^{-b-o(1)}$. Its density is at most
$(\pi r^2)^{-1}\sup_x\Gamma(B(x,r))\lesssim r^{-1-o(1)}$.
For $0<u\le r$ this gives
\[
 \sigma(B(x,u))\lesssim r^{-1-o(1)}u^2
              \le r^{-b-o(1)}u^{1+b}.
\]
For $r\le u\le1$ we instead have
\[
 \sigma(B(x,u))\le\Gamma(B(x,u+r))
         \lesssim r^{-o(1)}u\le r^{-b-o(1)}u^{1+b},
\]
using the probability bound if $u+r>1$.
The original pairs with $p=p_1$ have total mass at most
$\sup_p\Gamma(B(p,r))\le r^{1-o(1)}$. Discard these pairs.
For each remaining pair $(p,p_1)$ take independent perturbations
uniformly distributed in $B(0,r)$, giving points $p',p_1'$.
If $j$ indexes the cell containing the direction of $p_1-p$, then
the two perturbed points have transverse coordinates
for $j$ differing by $O(r)$. Writing $\widehat v=(p_1-p)/|p_1-p|$, we have
$|(p_1-p)\cdot Je_j|\le |p_1-p|\,|e_j-\widehat v|\lesssim r$
even when $0<|p_1-p|\le r$. The perturbations change this bound by
at most $2r$.
Thus, they share a strip in one of a
bounded number of shifted grids of width $Cr$. Lemma~\ref{lem:angle}
holds for these grids with the same exponents, by fixed dilation and
shifting the strip boundaries in its proof.

Choose $a,b,\epsilon$ small enough in terms of $d$ as specified below.
In each grid apply Lemma~\ref{lem:angle} with Frostman exponent
$1+b$, $\alpha=2a$, and thresholds $\upsilon=2^{-j'}$ from
$\sim r^{1-d/2}$ up to $1/2$. For each grid delete
the union of the directions deleted at any threshold, and write
$B_{ji}$ for the resulting surviving strip masses. The number of
remaining directions with $B_{j,i_j(p')}>\upsilon$ is bounded by the
corresponding count at threshold $\upsilon$ alone. By
\eqref{eq:angular} its $\sigma$-integral is at most
\[
 r^{-1-d/4}(r/\upsilon)^2 .
\]
The loss in \eqref{eq:angular} after taking out
$(r/\upsilon)^2$ is at most $r^{-\kappa_{\rm a}-o(1)}$, where
\[
 \kappa_{\rm a}=\frac{b(3-b)+2\epsilon+2a(1+b)}{1-b}.
\]
Taking $a,b,\epsilon>0$ sufficiently small in terms of $d$
ensures $\kappa_{\rm a}<d/4$. This works for every fixed $0<\beta<a$.

Suppose on a subsequence that all $r^a$-strips have $\Gamma$-mass
at most $r^c$ for some $c>0$. Choose $\beta<\min(a,c/2)$.
The measure of pairs for which $j$ is deleted at either endpoint is
$O(r^{c-\beta}\log^3(e/r))$, since for fixed $p,p'$ each deleted
angular interval confines the original $p_1$ to an $O(r^{2a})$-strip
through $p$, and likewise with the endpoints interchanged.
For pairs surviving at both ends, strips of mass $\lesssim r^{1-d/2}$
give a contribution at most
\[
 Cr^{-1+d}r^{1-d/2}=Cr^{d/2}
\]
by the hypothesis on the number of directions at $p$.
For strips of mass in $(\upsilon,2\upsilon]$, integrating first
in $p_1,p_1'$ and then in $p,p'$ gives a bound
\[
 2\upsilon r^{-1-d/4}(r/\upsilon)^2
 =2r^{1-d/4}/\upsilon\lesssim r^{d/4}.
\]
Summing over the thresholds and the grids gives a bound by a
positive power of $r$ for the measure of the original pairs.
This contradiction proves the lemma.
\end{proof}

\subsection{Uniform bounds for cube counts and masses}\label{sec:scales}

We return to Proposition~\ref{prop:shell}. If the estimate fails,
we can control the number and the masses of the occupied cubes
at every scale while keeping the mean $L^1$ norm large.

Let $R=2^M$ be dyadic, $\delta=R^{-1}$ and $0\le v\le1$.
Write $[x]_v$ for the half-open dyadic cube containing $x$ at level
$\lfloor vM\rfloor$. Throughout, we allow scale changes by bounded
factors.

\Needspace{5\baselineskip}
\begin{lemma}\label{lem:regularize}
If Proposition~\ref{prop:shell} fails for $s,t$, then along a
sequence $R\to\infty$ there are probabilities $\mu_1=\mu,\mu_2=\nu$
in the unit cube, with Frostman exponents $s_1=s,s_2=t$ and
constants $R^{o(1)}$, such that
\begin{equation}\label{eq:large-norm}
 \int_{O(n)}\|P_R\lambda_g\|_1\,dg\ge R^{-o(1)} .
\end{equation}
There are nondecreasing $n$-Lipschitz functions $A_j$ on $[0,1]$
with $A_j(0)=0$, $A_j(v)\ge s_jv$ and, uniformly in $v$ for each
fixed $C\ge1$,
\begin{equation}\label{eq:mass-count}
 \big|\{[x]_v:\mu_j([x]_v)>0\}\big|\le R^{A_j(v)+o(1)},\qquad
 M_{\mu_j}(CR^{-v})\le R^{-A_j(v)+o(1)}.
\end{equation}
The Frostman and cube bounds persist for every normalized
restriction of mass at least $R^{-o(1)}$, with the same $A_j$.
\end{lemma}

\begin{proof}
Fix one reference radial cutoff. A bound for that cutoff gives the
same exponent for any cutoff as in the introduction. Let $\varphi$
denote the reference symbol and $\widetilde\varphi$ any other such
symbol. Telescoping gives
\[
 \widetilde\varphi(\xi/R)=\widetilde\varphi(\xi/R)
             \sum_{i=-2}^2\varphi(\xi/(2^iR)).
\]
The multiplier with symbol $\widetilde\varphi(\xi/R)$ has bounded
kernel norm in $L^1$ uniformly in $R$. The finitely many low
frequencies are bounded by the same argument.

If no exponent depending only on $n,s,t$ works, we can take a sequence
$R=2^M\to\infty$ along which the left side of \eqref{eq:decay}
is at least $R^{-o(1)}$ and both Frostman constants are $R^{o(1)}$.
If the exponent $1/j$ fails for some fixed bound on the
constants, take $R$ arbitrarily large for that bound before increasing
$j$. It suffices to work with supports in a fixed unit cube, using
translations and a common dyadic dilation.

We pass to restrictions of each measure as follows.
At levels $u=0,\lceil\sqrt M\rceil,2\lceil\sqrt M\rceil,\ldots$
up to $M$, including $M$, discard points whose containing half-open
dyadic cube has mass below $R^{-n-2}$. The total discarded mass
is $O(MR^{-2})$. Classify the remaining points by the integer parts
of the negative base-two logarithms of all these cube masses.
There are at most $((n+2)M+1)^{O(\sqrt M)}=R^{o(1)}$ classes.
By the triangle inequality and the uniform $L^1$ kernel norm we
can choose a class on each side for which the contribution of the
two unnormalized restrictions is at least $R^{-o(1)}$.
Both class masses are therefore at least $R^{-o(1)}$.
Normalize them and keep the notation $\mu,\nu$. The lower bound
persists and the Frostman constants are still $R^{o(1)}$.

Write $f_1(u),f_2(u)$ for the two chosen integer values at the
recorded levels. For input $j$ the number of occupied cubes is
at most $2^{f_j(u)+1}$, by their original masses. The maximum mass
in a ball of radius $C2^{-u}$ is at most $R^{o(1)}2^{-f_j(u)}$,
by bounded overlap.

After passage to a subsequence, the recorded functions
$f_j(u)/M$ converge, with linear interpolation in $u/M$, to
nondecreasing $n$-Lipschitz functions $A_j$. Between
recorded levels $u<u'$ the masses of nested cubes can only decrease.
Each occupied cube at level $u$ has at most $2^{n(u'-u)}$ descendants at level
$u'$. Multiplying the resulting count by the maximum mass of a
descendant gives
\[
 0\le f_j(u')-f_j(u)\le n(u'-u)+o(M).
\]
The error is uniform, and the mesh of recorded depths tends to zero.
Compactness and monotonicity give \eqref{eq:mass-count} at every
depth. The same counting bound holds for translated and rotated
grids by bounded overlap. The Frostman bound and total mass one
imply $A_j(v)\ge s_jv$. Restricting decreases the count, and
normalization costs at most a factor $R^{o(1)}$ in each mass bound.

Taking $v=0$ in \eqref{eq:mass-count}, the cube count gives
$A_j(0)\ge0$. For $C\ge\sqrt n$ one ball covers the unit cube,
so the mass bound gives $A_j(0)\le0$. This completes the proof.
\end{proof}

The last assertion of Lemma~\ref{lem:regularize} concerns the
ball masses and cube counts. Each time we restrict a measure in
Section~\ref{sec:iteration}, we will also have to prove that the
averaged norm stays large.

\subsection{Contact scales and conditional mass bounds}\label{subsec:contacts}

Recall that $D=S-n>0$ and $D_*=\min(D,1)$. Set
\[
 \Phi(v)=A_1(v)+A_2(v)-nv,\qquad 0\le v\le1.
\]
By Lemma~\ref{lem:regularize}, $\Phi(0)=0$ and $\Phi(v)\ge Dv$.
Fix $0<\gamma<D_*/8$. We call $v$ a \emph{contact} if
\begin{equation}\label{eq:contact}
 \Phi(v+b)-\Phi(v)\ge\gamma b\qquad (0\le b\le1-v).
\end{equation}

The inequality \eqref{eq:contact} keeps a gain of $\gamma$ over
dimension $n$ at every finer scale. In the geometric argument we
will also need separate lower bounds on the two increments.

\Needspace{5\baselineskip}
\begin{lemma}\label{lem:contacts}
Fix $0<\epsilon_0<\gamma/8$. The contacts have positive measure
in every $(0,c)$, $0<c\le1$. There are integers $k,l\ge1$,
$k+l=n+1$, such that for every such $c$ one can find a set
$\mathcal C\subset(0,c)$ of contacts of positive measure and
$b_0>0$ such that for all $v\in\mathcal C$ and $0\le b\le b_0$
we have $v+b\le1$ and
\begin{equation}\label{eq:growth}
 A_1(v+b)-A_1(v)\ge(k-1+\epsilon_0)b,\qquad
 A_2(v+b)-A_2(v)\ge(l-1+\epsilon_0)b.
\end{equation}
\end{lemma}

\begin{proof}
The function $v\mapsto\min_{u\in[v,1]}(\Phi(u)-\gamma u)$
is Lipschitz, vanishes at zero and is at least $(D-\gamma)c$
at $c$. It is locally constant off the contact set. By absolute
continuity its increase on $[0,c]$ equals the integral of its
derivative over the contacts. Thus, the contacts have positive
measure in $(0,c)$.

At almost all contacts $v$ both derivatives exist and
$A'_1(v)+A'_2(v)\ge n+\gamma$ by \eqref{eq:contact}.
We claim that there are integers $k,l\ge1$ with
$k+l=n+1$ such that in every $(0,c)$ a positive measure set of
contacts satisfies
\[
        A'_1>k-1+2\epsilon_0,\qquad A'_2>l-1+2\epsilon_0 .
\]
Each derivative is at least $\gamma$ there and the sum
after subtracting $2\epsilon_0$ from each still exceeds $n$.
One can choose nonnegative integers strictly below these reduced
derivatives with sum $n-1$ and then use the finiteness of the
choices along a sequence $c\downarrow0$. This proves the claim.
At each such contact the strict derivative inequalities give
\eqref{eq:growth} for all sufficiently small $b\ge0$. Taking
the union over admissible lengths $b_0=1/i$, $i=1,2,\ldots$,
we find a single length for which the set $\mathcal C$ of such
contacts has positive measure. This proves the lemma.
\end{proof}

From now on take $k,l,\epsilon_0$ as in Lemma~\ref{lem:contacts}. Fix a contact $0<H<D_*/32$ and let
$h=2^{-\lfloor H\log_2 R\rfloor}\sim R^{-H}$ be the side
length of the cubes at this depth.

For a fixed $\zeta>0$ and depth $v$, omit individual cells of mass below
$R^{-A_j(v)-\zeta}$ for input $j$. The cost is at most
$R^{-\zeta+o(1)}$ by the counting bound. In any remaining
cell, in unit coordinates after translation and dilation by $R^v$,
let $M_j$ denote the maximal ball mass of the conditional probability.
Dividing the bound in \eqref{eq:mass-count} by the mass of the cell gives
\begin{equation}\label{eq:local}
 M_j(R^{-b})\le R^{-[A_j(v+b)-A_j(v)]+\zeta+o(1)},
                   \qquad 0\le b\le1-v .
\end{equation}
For qualitative arguments we take $\zeta\downarrow0$ sufficiently
slowly to lose a negligible part of the event under study.
Such cells are called \emph{typical}. At a contact, adding
the two exponent increments in \eqref{eq:local} gives
\[
 M_1(r)M_2(r)\le R^{o(1)}r^{n+\gamma},\qquad R^{v-1}\le r\le1 .
\]
Each factor is at most $R^{o(1)}r^\gamma$ since the other exponent
increment is at most $nb$. At points of $\mathcal C$ the separate
exponents in \eqref{eq:growth} are also available down to
$R^{-b_0}$. These facts apply simultaneously to any fixed finite
list of depths. In the quantitative use at $H$ below, omitting
cells of individual loss exponent $\zeta$ gives joint loss
$2\zeta$ and omitted mass at most $R^{-\zeta+o(1)}$.

\subsection{Intersections of neighbourhoods of affine planes}\label{subsec:overlap}

For an affine plane $p+V$ with $p\in V^\perp$, we call $(P_V,p)$
its \emph{affine data}. We measure their distance by the sum of
the operator norm distance of the projections and the Euclidean
distance of the offsets. The next lemma will allow us to bound
the number of separated planes whose neighbourhoods have large mass.

\Needspace{5\baselineskip}
\begin{lemma}\label{lem:plane-overlap}
Let $\mathcal V_i=p_i+V_i$ for $i=1,2$ be affine $k$-planes
in $\R^n$, where $1\le k<n$ and $p_i\in V_i^\perp$. Write
$P_i=P_{V_i}$. Suppose that
\[
 \|P_1-P_2\|+|p_1-p_2|\ge\Delta,\qquad 0<4w\le\Delta.
\]
For $M_0>0$, the points of $B(0,M_0)$ at distance at most $w$
from both planes either form the empty set or lie within
$C_{M_0} w/\Delta$ of one affine $(k-1)$-plane.
\end{lemma}
\begin{proof}
For every common point $x$ we have $|(I-P_i)x-p_i|\le w$.
Thus, with $\delta_V=\|P_1-P_2\|$,
\[
 |p_1-p_2|\le 2w+M_0\delta_V,\qquad
 \Delta\le 2w+(M_0+1)\delta_V.
\]
If there is such a point, $\delta_V\ge\Delta/(2(M_0+1))$.
By the principal angles formula for spaces of the same dimension,
the map $D_V=(I-P_2)|_{V_1}$ has norm $\delta_V$. Choose unit
singular vectors $e\in V_1$, $f\in V_2^\perp$ with
$D_V^{\mathsf T}f=\delta_V e$. For each common point $x$, write
its nearest point on $\mathcal V_1$ as $p_1+v$. This point is
within $2w$ of $\mathcal V_2$. Taking the component along $f$ gives
\[
 \big|\delta_V\, e\cdot v-f\cdot(p_2-p_1)\big|\le 2w .
\]
Equality of the two terms inside the absolute value defines
one affine $(k-1)$-plane in $\mathcal V_1$. Its distance from $x$
is at most $w+2w/\delta_V\le 6(M_0+1)w/\Delta$, since
$\delta_V\le1$. This proves the claim.
\end{proof}

For later use we give a consequence of \eqref{eq:growth}.
Fix $b>0$ and an affine $(k-1)$-plane $\mathcal V$. Let
$\mathcal V(r)$ denote its $r$-neighbourhood. Choose $v<b/3$
satisfying \eqref{eq:growth} and fix $0<u<\min(b/3,b_0)$.
In each cube at depth $v$ we can cover the part of $\mathcal V(R^{-b})$ in that cube
by $O(R^{u(k-1)})$ balls of relative radius $O(R^{-u})$.
By \eqref{eq:local}, with $0<\zeta<u\epsilon_0/2$,
\[
 \mu(\mathcal V(R^{-b}))
 \lesssim R^{-\zeta+o(1)}+
 R^{u(k-1)-u(k-1+\epsilon_0)+\zeta+o(1)}
 \le R^{-\zeta+o(1)}.
\]
The first term accounts for the omitted cubes. This estimate is
uniform in $\mathcal V$, and the same holds for $\nu$ and
$(l-1)$-planes. Both conclusions persist for normalized restrictions
of large mass, even when $s\le k-1$ or $t\le l-1$.

Consequently, if $0<b_2<b_1$ are fixed and $0<q\le1$, then the
intersection of the $CqR^{-b_1}$-neighbourhoods of two affine
$k$-planes has $\mu$-measure $O(R^{-c})$ for some $c>0$, provided
their affine data are separated by at least $qR^{-b_2}$.
The ratio of width to separation is at
most $CR^{-(b_1-b_2)}$. By Lemma~\ref{lem:plane-overlap}, any
common points in the support ball are within $O(R^{-(b_1-b_2)})$
of one affine $(k-1)$-plane. The preceding bound applies, for
example with $b=(b_1-b_2)/2$.
The same assertion holds for the second input and $l$.
For dimension $n$ the only plane is the whole space, so a
separated pair cannot occur.

\section{A critical estimate for projected mass}\label{sec:positive}

We estimate the mass of small balls centred at projected points.
The estimate holds when the product of the two ball masses is
bounded by a constant times the volume of the ball, up to a small
power of the scale. We shall use it first to estimate a convolution
in \eqref{eq:hd-trunc} and then to control the conditional masses
in \eqref{eq:fullcell} and \eqref{eq:restrictedcell}.

\subsection{The critical product bound}\label{subsec:critical}

For $P=(x,y)$ recall that $T_g(P)=x-gy$ and
$\lambda_g=(T_g)_\#\Pi$, where $\Pi=\mu\otimes\nu$.
We shall also use $V_g(P)=x+gy$. The following proposition
requires a bound only on the product of the two maximal ball masses.
The rates of growth of the individual factors may vary with the scale.

\Needspace{5\baselineskip}
\begin{proposition}\label{prop:positive}
For $n\ge2$ and every $\epsilon>0$ there is $c>0$ such that the following
holds for sufficiently small $\delta=R^{-1}$. Let $\mu,\nu$ be
probabilities in a fixed ball in $\R^n$ with
\[
 M_\mu(r)M_\nu(r)\le \delta^{-c}r^n
 \quad(\delta\le r\le1).
\]
Then
\[
 \int \Pi\{P:\lambda_g(B(T_g(P),\delta))\ge
                    \delta^{n-\epsilon}\}\,dg\le\delta^c .
\]
The conclusion also holds for any fixed multiple of the radius.
\end{proposition}

\begin{proof}
Call a sequence of products at scales $\delta\to0$ \emph{admissible} if the
supports are uniformly bounded and
$M_\mu(r)M_\nu(r)\le\delta^{-o(1)}r^n$ for $\delta\le r\le1$.
A fixed enlargement of the resolution preserves admissibility,
since the ball bounds are required at fewer scales. A fixed
reduction is allowed by monotonicity of the ball masses.
Common fixed dilations of the two measures are allowed as well.

\subsubsection*{The extremal exponent and the spread of the fibres}
Let $d$ be the infimum of the exponents $a$ for which there is an
admissible sequence such that, on a large event under $m_O\otimes\Pi$,
\[
 \lambda_g(B(T_g(P),\delta))\ge\delta^{a+o(1)} .
\]
Covering the bounded image by $O(\delta^{-n})$ sets of
diameter $\delta$ shows that $d\le n$. To prove the lower bound
$d\ge n-1$, fix $P$ and let $r$ run over dyadic distances
$2\delta\le r\lesssim1$. If $\max(|x-x'|,|y-y'|)\in[r,2r)$,
the spherical cap estimate gives
\[
 m_O\{g:|T_g(P)-T_g(P')|\le\delta\}\lesssim(\delta/r)^{n-1}.
\]
The product bound gives mass at most $\delta^{-o(1)}r^n$ for
such $P'$. Thus,
\[
 \int\lambda_g(B(T_g(P),\delta))\,dg
 \lesssim \delta^{-o(1)}
 \left(\delta^n+\sum_r r^n(\delta/r)^{n-1}\right)
 \lesssim\delta^{n-1-o(1)}.
\]
This proves the lower bound for $d$.

If the proposition fails, a sequence with $c\downarrow0$ gives
$d=n-\sigma$ for some $0<\sigma\le1$. By diagonal selection we
may attain $d$ with $o(1)$ errors. Here one may first dilate each
sequence to set both supports in $B(0,10^{-3})$ and then go far enough
along it to absorb all fixed constants. Fix this extremal sequence.
At every scale $\rho\in[\delta,1]$, after discarding a negligible
fraction of our large event, we may impose
\begin{equation}\label{eq:pos-upper}
 \lambda_g(B(T_g(P),C\rho))\le\delta^{-o(1)}\rho^d
\end{equation}
for any fixed $C$. In fact, violation with $\delta^{-e}$ in place
of $\delta^{-o(1)}$, for fixed $e>0$, must have probability bounded
by a positive power of $\delta$, uniformly in $\rho$. Otherwise
a subsequence with a large violation would have
$\delta\le\rho\le\delta^{e/d}$, and would be admissible and large
at scale $\rho$ with exponent at most $d-e$. It suffices to use
dyadic radii and then let $e$ tend to zero sufficiently slowly.
We use this convention for all such deletions.

We claim that for every fixed $0<a<1$, with $r_0=\delta^a$, we
can also impose
\begin{equation}\label{eq:pos-spread}
 \Pi\{P': |T_g(P')-T_g(P)|\le C\delta,\ |x'-x|\le r_0\}
 \le \delta^{d+a\sigma/2}.
\end{equation}
Suppose a large violation occurs. Partition each input into $r_0$-cubes.
For $P$ in a product cube the relevant $P'$ are inside a fixed
enlargement of it, since $|y-y'|\le r_0+C\delta$. The enlarged product
cubes have bounded overlap, so we can select an enlarged cube of mass $p$ for
which the violating centres in the original cube have
$m_O\otimes\Pi$-mass at least $p\delta^{o(1)}$. All corresponding
points $P'$ lie in the enlarged cube. Normalize its product and dilate by $1/r_0$,
translating the factors into a fixed ball. The resulting
probabilities $\alpha,\beta$ satisfy, for $\delta/r_0\le r\le1$,
\[
 M_\alpha(r)M_\beta(r)\le\delta^{-o(1)}(r_0^n/p)r^n,
 \qquad p\le\delta^{-o(1)} r_0^n .
\]

Let $N_0=\lceil r_0^n/p\rceil$. We can replace $\alpha$ by the
average $\widetilde\alpha$ of $N_0$ translates in a fixed ball so that
simultaneously in this range
\[
 M_{\widetilde\alpha}(r)\lesssim
 r^n+\log(2/\delta)M_\alpha(4r)/N_0 .
\]
Choose the translating vectors independently and uniformly in
the unit ball. On a fixed test ball of radius $2r$, the translated
masses $X_j$ have means $O(r^n)$ and satisfy $0\le X_j\le M_\alpha(2r)$.
For each fixed $A_0>0$, Bernstein's inequality gives
\[
 \mathbb P\left\{\sum_{j=1}^{N_0} X_j>
 C_{A_0}\left(N_0r^n+M_\alpha(2r)\log(2/\delta)\right)\right\}
 \le \delta^{A_0}.
\]
At each dyadic scale take a net of centres of mesh $r/2$.
There are polynomially many tests in $1/\delta$, so a single
choice works for all of them. Rounding the radii up to the next
dyadic scale gives the asserted bound for arbitrary balls. The
product of the first term with $M_\beta(r)$ is bounded by $r^n$.
For $\delta/r_0\le r\le 1/4$ the second term is controlled using
$M_\beta(r)\le M_\beta(4r)$, the product bound at $4r$ and
$N_0\ge r_0^n/p$. For $1/4<r\le1$ we use
$M_{\widetilde\alpha}(r)M_\beta(r)\le1\le4^n r^n$.
Thus, $\widetilde\alpha\otimes\beta$ is admissible
at $\delta/r_0$. At every translated copy of a violating centre the
output ball of radius $C\delta/r_0$ has mass at least
\[
 \frac{\delta^{d+a\sigma/2}}{pN_0}
 \ge (\delta/r_0)^d\delta^{-a\sigma/2+o(1)}.
\]
Sampling a copy uniformly preserves the large probability of the
event. This contradicts the definition of $d$ and proves
\eqref{eq:pos-spread}. The translations account for the possible
loss in normalizing a product cube of very small mass.

Denote the resulting large event by $\mathcal B$, its section by $\mathcal B_g$ and
$\Pi|_{\mathcal B_g}$ by $\Pi_g$. We use \eqref{eq:pos-spread} for a
countable sequence $a\downarrow0$, imposing any fixed finite
initial list eventually by diagonal selection. Every point of $\mathcal B_g$
has ball mass at least $\delta^{d+o(1)}$ at radius $\delta$ for
the original measure. By \eqref{eq:pos-upper}, the image of
$\Pi_g$ has mass at most $\delta^{-o(1)}\rho^d$ on \emph{every}
$\rho$-ball for $\delta\le\rho\le1$, by recentring on a surviving
point.

\subsubsection*{Applying the planar estimate in a random two-plane}
To apply Lemma~\ref{lem:test}, choose $g_1,g_2$ independently with
Haar probability on $O(n)$ and choose $\vartheta$ independently
with normalized Lebesgue measure on the interval $I$ in that lemma. Set
\[
 g=g_1(R_\vartheta\oplus I_{n-2})g_2,\qquad \Sigma=g_1(\R^2\times\{0\}).
\]
Conditionally on $(g_1,\vartheta)$, $g$ has Haar distribution by
left invariance. Thus, $g$ is independent of the uniformly distributed
two-plane $\Sigma$. In the coordinates $g_1^{-1}x=(X,X_*)$ and
$g_2y=(Y,Y_*)$, the last $n-2$ components of $g_1^{-1}T_g(P)$ are
$w=X_*-Y_*$. For each fixed $g_1,g_2$ partition the range of $w$ into $\delta$-cubes
$\mathcal Q$. For $n=2$ take a single cube. In each cube apply the planar
coordinates
\[
p=X-Y,\qquad v=-J(X+Y),\qquad \tau=\tan(\vartheta/2).
\]
By \eqref{eq:cayley} and the same identity with $-Y$ in place of $Y$,
\[
 p+\tau v=(I_2-\tau J)(X-R_\vartheta Y),\qquad
 v-\tau p=-J(I_2-\tau J)(X+R_\vartheta Y).
\]

We first remove the sets on which the mass bounds in
Lemma~\ref{lem:test} fail. Applying the lemma to the remaining
measure will show that the removed sets account for most of
$\mathcal B$.

Fix a small constant $\eta>0$ and set $L_{\rm p}=\delta^{d-2+\eta}$.
For each $\mathcal Q$ successively remove disjoint source subsets $A$
for which the segments $\ell_{p,v}$ lie in a common prism of widths
$\delta\le d_1\le d_2\lesssim1$ as in Lemma~\ref{lem:test} and whose
remaining mass satisfies
\begin{equation}\label{eq:pos-prism}
 \Pi(A)\ge L_{\rm p} d_1 d_2 .
\end{equation}
For a parameter ball of radius $d_1$ use the same rule with $d_2=d_1$.
All tests here are independent of $\vartheta$. The sets $A$ can be
chosen measurably in the frames by using an ordered countable list
of slightly enlarged rational tests, taking the first eligible
one at each step. Every test is contained in such a test of
comparable widths, so the remaining planar measure satisfies
both bounds of the lemma with constant $C L_{\rm p}$. A bounded
enlargement of the maximal test size is allowed in the removal
list. Each removal costs at least $L_{\rm p}\delta^2$ in mass and the
procedure terminates.

To see how much of $\mathcal B$ the remaining measures can carry, let $w_{\mathcal Q}$
be the centre of $\mathcal Q$ and set
\[
 \Omega_{\mathcal Q}=\{(\vartheta,u):\lambda_g(B(g_1(u,w_{\mathcal Q}),C\delta))
                          \ge\delta^{d+o(1)}\},\qquad u\in\R^2,
\]
with the common lower threshold on $\mathcal B$ and $C$ sufficiently
large. If $P\in\mathcal B_g$ has $w\in\mathcal Q$, the planar
$\delta$-ball centred at its first two output coordinates lies in
the $\vartheta$-section of $\Omega_{\mathcal Q}$. Integrating first in $u$ and
using bounded overlap in $w_{\mathcal Q}$ gives
\[
 \delta^{d+o(1)}\sum_{\mathcal Q}|\Omega_{\mathcal Q}|
 \le\sum_{\mathcal Q}\iint\lambda_g(B(g_1(u,w_{\mathcal Q}),C\delta))\,du\,d\vartheta
 \lesssim\delta^2 .
\]
For each cube let $\eta_{\mathcal Q}$ be the remaining measure in the
$(p,v)$-coordinates. We apply Lemma~\ref{lem:test} with
$\epsilon=\eta/2$ and use H\"older's inequality in $\mathcal Q$.
Since $\sum_{\mathcal Q}\|\eta_{\mathcal Q}\|\le1$, their contribution to the event is at most
\begin{align*}
 &C_\eta\left(\delta^{-(n-2)}L_{\rm p}\delta+
       (\delta^{-\eta/2}L_{\rm p}\textstyle\sum_{\mathcal Q}|\Omega_{\mathcal Q}|)^{1/Q}\right)\\
 &\hspace{12mm}\lesssim_\eta
 \delta^{1-\sigma+\eta}+\delta^{\eta/(2Q)-o(1)}.
\end{align*}
Both exponents are positive for fixed $\eta$ and small $\delta$,
even when $\sigma=1$. The bound is uniform in $g_1,g_2$.
Letting $\eta\downarrow0$ sufficiently slowly, the
disjoint sets $A$ therefore capture a large event and have the
bound \eqref{eq:pos-prism} with $L_{\rm p}=\delta^{d-2+o(1)}$.

Fix $g_1,g_2,\vartheta$. Denote differences between two points
of $A$ by $\Delta$. There is a unit vector $e\in \Sigma$ such that
\begin{equation}\label{eq:pos-geom}
 \begin{split}
 |\Delta T_g|+|P_{\Sigma}\Delta V_g|&\lesssim d_2,\\
 |P_{\Sigma^\perp}\Delta T_g|&\lesssim\delta,\\
 |P_{e^\perp}\Delta T_g|+|e\cdot\Delta V_g|&\lesssim d_1 .
 \end{split}
\end{equation}
To see this, first note that the diameter of the parameter set
$(p,v)$ is $O(d_2)$. A segment of unit
length in the prism forces the prism's long axis within $O(d_2)$
of its direction if $d_2$ is small. All the directions have time
component bounded below, so taking the intercept at time zero
then confines the intercepts and slopes to diameter $O(d_2)$.
For the narrow slab normal $(c,u_*)$ the small slopes give
$|u_*|\gtrsim1$ when $d_1$ is small. Evaluating at two fixed times
gives $|u_*\cdot\Delta p|+|u_*\cdot\Delta v|\lesssim d_1$.
The two displayed Cayley identities give the last line of
\eqref{eq:pos-geom} by taking $e$ perpendicular in $\Sigma$ to
$g_1((I_2-\tau J)^T u_*,0)$. Large widths and ball tests follow from
the diameter bounds.

\subsubsection*{Estimates for the two widths}
We show that the smaller width is close to the resolution $\delta$,
whereas the larger one cannot be bounded by any positive power
of $\delta$. For each fixed choice of $g_1,g_2,\vartheta$, $T_g(A)$ lies in a
box of dimensions $O(d_2),O(d_1),O(\delta),\ldots,O(\delta)$.
It can be partitioned into $O(d_2/d_1)$ portions of diameter $O(d_1)$
and meets $O(d_2 d_1/\delta^2)$ ordinary output grid cubes of side
$\delta$. We may keep a large event of points $P\in \mathcal B_g\cap A$
on which simultaneously
\begin{align}
 \Pi_g(A)&\ge\delta^{d-2+o(1)}d_1 d_2,\\
 \Pi_g\{P'\in A:|T_g(P')-T_g(P)|\le C d_1\}
       &\ge\delta^{d-2+o(1)}d_1^2,\\
 \Pi_g\{P'\in A:T_g(P')\in Q_\delta(P)\}
       &\ge\delta^{d+o(1)},\label{eq:pos-grid}
\end{align}
where $Q_\delta(P)$ is the ordinary grid cube of $T_g(P)$ in the
original coordinates, independent of $g_1,g_2,\vartheta$ once $g$ is fixed.
Discard sets $A$, portions and grid cubes of $\Pi_g$-mass below
$\tau_0 L_{\rm p} d_1 d_2$, $\tau_0 L_{\rm p} d_1^2$ and $\tau_0 L_{\rm p}\delta^2$,
respectively. The total loss for fixed $g_1,g_2,\vartheta$ is at most
\[
 C\tau_0 L_{\rm p}\sum_A\left(d_1 d_2+\frac{d_2}{d_1}d_1^2+
                   \frac{d_2 d_1}{\delta^2}\delta^2\right)
 \lesssim \tau_0\sum_A\Pi(A)\le\tau_0
\]
up to a fixed factor, by \eqref{eq:pos-prism}. Choose
$\tau_0=\delta^{o(1)}$ sufficiently small compared with the mass
of the event. All three estimates concern $\Pi_g$ before deletion.
There are $O(\log^2(2/\delta))$ pairs of dyadic ranges for
$d_1,d_2$. We fix one pair carrying a large event and keep the
notation $d_1,d_2$ for the corresponding widths.

The middle bound and \eqref{eq:pos-geom} imply that the
$\Pi_g$-mass of the points $P'$ with
$|\Delta T_g|\le C d_1$ and $|P_{\Sigma^\perp}\Delta T_g|\le C\delta$
is at least $\delta^{d-2+o(1)}d_1^2$. For fixed $g,P$ its mean
over $\Sigma$ is at most
\[
 \delta^{-o(1)}\delta^{n-2}d_1^{d-n+2}.
\]
A vector of length $r\ge\delta$ is within $C\delta$
of a random two-plane with probability $O((\delta/r)^{n-2})$,
and the ball bound for $\Pi_g$ sums geometrically since
$d-n+2=2-\sigma>0$. Comparison on the large event forces
$(d_1/\delta)^\sigma\le\delta^{-o(1)}$, so that $d_1=\delta^{1-o(1)}$.

For fixed $g,P$, independently of $g_1,g_2,\vartheta$ given $g$, sample
$\widetilde P=(\widetilde x,\widetilde y)$ from $\Pi$ conditioned on
$T_g(\widetilde P)\in Q_\delta(P)$. Ignore null cubes. The last bound
\eqref{eq:pos-grid} and \eqref{eq:pos-upper} give a large event
on which $\widetilde P\in \mathcal B_g\cap A$ as well. By
\eqref{eq:pos-spread} we may require
\[
 |V_g(P)-V_g(\widetilde P)|\ge\delta^{o(1)}.
\]
In fact, for any fixed $a$ in our sequence,
\eqref{eq:pos-spread} bounds the conditional probability of
$|x-\widetilde x|\le\delta^a$ by
$\delta^{d+a\sigma/2}/\Pi(T_g^{-1}Q_\delta(P))\le
\delta^{a\sigma/2-o(1)}$. Now use $2x=T_g(P)+V_g(P)$
and let $a$ tend to zero sufficiently slowly. For a fixed nonzero vector $v_0$ the probability
that $|P_{\Sigma} v_0|\le Cd_2$ is at most
$C'\min(1,(d_2/|v_0|)^2)$, also for $n=2$. Since $\Sigma$ is
independent of $(g,P,\widetilde P)$ under the sampling prior to
restriction, \eqref{eq:pos-geom} forces $d_2=\delta^{o(1)}$.

\subsubsection*{Concentration near a common hyperplane}
We now average over the two-plane while keeping the rotation fixed.
We can choose $g$ and a measure $\varpi$ on pairs
$\mathfrak p=(P,\widetilde P)$, called \emph{centres}, of total mass
at least $\delta^{o(1)}$ and first marginal bounded by $\Pi_g$,
such that at every centre the preceding properties hold on a set
of conditional probability at least $\delta^{o(1)}$ in the variables
$g_1,g_2,\vartheta$. To see this, first choose $g$ for which the conditional
probability of the event is at least half the original probability.
Restrict the distribution of the centres at this $g$ to those where
the conditional probability is at least half its mean.
For each such centre define the hyperplane
\[
 u_{\mathfrak p}=\frac{V_g(P)-V_g(\widetilde P)}{|V_g(P)-V_g(\widetilde P)|},
 \qquad \mathcal P_{\mathfrak p}=\{z:u_{\mathfrak p}\cdot(z-T_g(P))=0\}.
\]
For any such choice of $g_1,g_2,\vartheta$, $|u_{\mathfrak p}\cdot e|\le\delta^{1-o(1)}$ by
\eqref{eq:pos-geom}. There is $\Pi_g$-mass at least
$\delta^{d-1+o(1)}$ of points $P'\in A$. For all of them
\begin{equation}\label{eq:pos-link}
 \operatorname{dist}(T_g(P'),\mathcal P_{\mathfrak p})\le\delta^{1-o(1)},\qquad
 |(V_g(P')-V_g(P))\cdot(T_g(P')-T_g(P))|\le\delta^{1-o(1)}.
\end{equation}
In fact, the output difference is within $O(d_1)$ of the line
$\R e$, and the difference of the values of $V_g$ has component $O(d_1)$
along $e$. We can keep this lower mass while requiring
$|T_g(P')-T_g(P)|\ge\delta^{o(1)}$. For each small fixed $a>0$
the part of the line neighbourhood inside the ball of radius
$\delta^a$ is covered by $O(\delta^{a-1-o(1)})$ balls of
radius $\delta$, which have total mass at most
$\delta^{d-1+a-o(1)}$. Use a diagonal choice of $a\downarrow0$.

Fix such a point $P'$, which we call a \emph{target}. Before imposing the conditions on $g_1,g_2,\vartheta$,
the plane $\Sigma$ is uniform even after fixing $g$ and the centre. Thus,
\[
 \mathbb P\{|P_{\Sigma^\perp}(T_g(P')-T_g(P))|\le C\delta\}
 \lesssim(\delta/|T_g(P')-T_g(P)|)^{n-2}\le\delta^{n-2-o(1)} .
\]
Integrating in the two orders shows
that for every centre the set of targets satisfying
\eqref{eq:pos-link} has $\Pi_g$-mass at least
\begin{equation}\label{eq:pos-many}
 \delta^{d-1-(n-2)+o(1)}=m_0\delta^{o(1)},\qquad
 m_0=\delta^{1-\sigma}.
\end{equation}
Use a common tolerance $\Delta_*=\delta^{1-o(1)}\ge\delta$ in
\eqref{eq:pos-link} large enough for all retained centres.
We call the centre and the target \emph{linked} when both inequalities hold.

We next pass to many centres with almost the same plane. In a
bounded region, use the distance on unit-normal and offset pairs
$(u,c)$ for planes $u\cdot z=c$, minimized over simultaneous
sign change. For $\Delta_*\le r\le1$ a plane neighbourhood of
width $r$ has mass $\le\delta^{-o(1)}r^{1-\sigma}$ for the
output of $\Pi_g$, by covering with $O(r^{1-n})$ balls. In
particular, for any fixed plane the $\varpi$-mass of centres
whose plane is within $r$ of it satisfies the same bound, since
the first output of a centre belongs to its own plane.
For two planes at distance comparable to $r$ the intersection
of their $\Delta_*$-neighbourhoods has mass
\[
 \lesssim\delta^{-o(1)}\frac{\delta^{2-\sigma}}r .
\]
For $r\gg\Delta_*$ an intersection in the bounded region
forces the angle to be $\gtrsim r$. Cover the resulting box of
two small widths $O(\Delta_*)$ and $O(\Delta_*/r)$ by
$O(\Delta_*^{2-n}/r)$ balls of radius $O(\Delta_*)$. For smaller
$r$ in the indicated range use just one plane. The constants
also allow bounded $r\ge1$.

Let $f(P')$ be the $\varpi$-mass of centres linked to $P'$.
By \eqref{eq:pos-many} and Cauchy--Schwarz,
$\int f^2\,d\Pi_g\ge m_0^2\delta^{o(1)}$. Expanding the square, we integrate the common
target mass over pairs of centres. The part with plane distance
comparable to $r$ is at most
\[
 \delta^{-o(1)} r^{1-\sigma}\delta^{2-\sigma}/r
   =\delta^{-o(1)}m_0^2(\delta/r)^\sigma.
\]
Since $\sigma>0$, the sum for $r\ge\delta^{1-a}$ is
negligible for every fixed $a>0$. Thus, a contribution
$\ge m_0^2\delta^{o(1)}$ comes from pairs of planes within
$\delta^{1-o(1)}$. Since the common targets have mass at most
$m_0\delta^{-o(1)}$, fixing one plane $\mathcal P_*$ gives a set of centres
of $\varpi$-mass at least $m_0\delta^{o(1)}$ with planes
$\delta^{1-o(1)}$-close to $\mathcal P_*$. Their outputs and all their linked
target outputs lie in the same slab about $\mathcal P_*$ of width
$\delta^{1-o(1)}$, with total target mass at most
$m_0\delta^{-o(1)}$.

\subsubsection*{The affine relation on this hyperplane}
Choose orthogonal coordinates with $\mathcal P_*=\{z_n=c\}$. Write $u,v$ for
the first $n-1$ coordinates of $T_g,V_g$ at a centre and $u',v'$
for the corresponding coordinates at a target. For every linked pair, \eqref{eq:pos-link} gives
\begin{equation}\label{eq:pos-affine}
 |(v'-v)\cdot(u'-u)|\le\delta^{1-o(1)} .
\end{equation}
In the common slab the mass of centres or targets with $u$ or
$u'$ within $r$ of a given affine hyperplane in $\R^{n-1}$ is
at most $m_0\delta^{-o(1)}r$ for $\delta\le r\le1$.
This follows by covering the part of the slab by
$O(\delta^{1-n-o(1)}r)$ balls of radius $O(\delta)$.

There exist $n$ centres $(u_i,v_i)$ with the matrix of rows
$u_i-u_1$, $2\le i\le n$, invertible with inverse norm
$\le\delta^{-o(1)}$, and with common linked targets of mass
$\ge m_0\delta^{o(1)}$. Sample $n$ independent centres
from the normalized restriction of $\varpi$ to the chosen centres. By Jensen's inequality applied on
the target slab, \eqref{eq:pos-many} gives expected common mass
$\ge m_0\delta^{o(1)}$. The preceding hyperplane bound shows that
for any small fixed $a>0$, the chance that one of the successive
$u_i$ is within $\delta^a$ of the affine span of its predecessors
is at most $\delta^{a-o(1)}$. These tuples have negligible
contribution. Diagonal selection and the determinant bound give
the assertion.

For each common target, expand the scalar products in
\eqref{eq:pos-affine} and subtract the one at the first centre
from the others. For $2\le i\le n$,
\[
 (u_i-u_1)\cdot v'=-(v_i-v_1)\cdot u'+v_i\cdot u_i-v_1\cdot u_1
                    +O(\delta^{1-o(1)}).
\]
Inverting the matrix of rows $u_i-u_1$ gives
\[
 v'=\mathsf B u'+b_*+O(\delta^{1-o(1)}),\qquad
 \|\mathsf B\|+|b_*|\le\delta^{-o(1)} .
\]
The symmetric part of $\mathsf B$ has norm $\le\delta^{1-o(1)}$.
To verify this, substitute in the first relation. The projected
targets satisfy
\[
 |(\mathsf B u'+b_*-v_1)\cdot(u'-u_1)|\le\delta^{1-o(1)}.
\]
If the symmetric part had an eigenvalue of magnitude at least
$\delta^{1-a}$ for some fixed $a>0$, on each line in its
eigendirection the quadratic sublevel set would have length
$O(\delta^{a/2-o(1)})$, by completing the square. The same
estimate holds with an enlarged $\delta^{1-o(1)}$ tolerance
containing the $O(\delta)$-neighbourhood of the projected
targets, since the coefficients are $\delta^{-o(1)}$.
By Fubini and covering the slab by $\delta$-cubes, the target
mass would be $\le m_0\delta^{a/2-o(1)}$, a contradiction.

Replace $\mathsf B$ by its skew-symmetric part. For the common targets,
writing $X=x'$, $Y=gy'$ in these coordinates and using a subscript
$T$ for the first $n-1$ coordinates, we have
\[
 (I-\mathsf B)X_T+(I+\mathsf B)Y_T=b_*+O(\delta^{1-o(1)}),\qquad
 X_n-Y_n=c+O(\delta^{1-o(1)}).
\]
Since $|(I\pm \mathsf B)u|^2=|u|^2+|\mathsf B u|^2$, both inverse norms are
at most one. Fixing either input confines the other to a ball of
radius $\rho_*=\delta^{1-o(1)}\ge\delta$. By Fubini's theorem
the common target mass is bounded by
\[
 \min\{M_\mu(\rho_*),M_\nu(\rho_*)\}
 \le \big(M_\mu(\rho_*)M_\nu(\rho_*)\big)^{1/2}
 \le\delta^{n/2-o(1)}.
\]
This contradicts the lower bound $\delta^{1-\sigma+o(1)}$, since
$n/2>1-\sigma$ for $n\ge2$. This proves the proposition.
\end{proof}

\subsection{Projected mass of a restricted product measure}\label{subsec:copies}

We now apply Proposition~\ref{prop:positive} inside pairs of cubes
at a contact scale. We need the estimate also after restricting
each factor to a set of arbitrarily small mass. We obtain the
dependence on this mass by averaging translated copies of the
restricted measures.

Let $\delta=R^{-1}$ and $h\sim R^{-H}$, where $0<H<1/4$
is a contact. Index the pairs of $h$-cubes by $i$, let $m_i$ be
their $\Pi$-masses and let $\Pi_i$ be the conditional probabilities
for $m_i>0$. Translate each factor to the unit cube after dilation
by $1/h$ and denote the maximal ball masses by $M_{i,1},M_{i,2}$.
Applying \eqref{eq:local} with loss exponent $\zeta/2$ to each
factor, we may omit pairs of total mass $O(R^{-\zeta/2+o(1)})$.
For all remaining pairs,
\begin{equation}\label{eq:hd-contact}
 M_{i,1}(r)M_{i,2}(r)\le R^{\zeta+o(1)}r^{n+\gamma},
 \qquad \delta/h\le r\le 1,
\end{equation}
where $\gamma>0$ is as in \eqref{eq:contact}. In the original
coordinates let $\eta\le\Pi_i$ be a product restriction of mass $p$.
Let $\psi$ be a nonnegative smooth function of integral one
supported in a sufficiently small ball about zero. Set
\[
 \psi_\delta(z)=\delta^{-n}\psi(z/\delta),\qquad
 f_{\eta,g}=\psi_\delta*(T_g)_\#\eta.
\]
For some $0<\theta<1$ and every
$\ell_1>0$ we need
\begin{equation}\label{eq:hd-trunc}
 \int\!\!\int (f_{\eta,g}-h^{-n}R^{\ell_1}p^\theta)_+\,dz\,dg
 \lesssim p R^{-c(\ell_1)}
\end{equation}
for sufficiently small $\zeta$, with $c(\ell_1)>0$ independent
of the cell and of the restriction.

\Needspace{5\baselineskip}
\begin{lemma}\label{lem:hd-copies}
Proposition~\ref{prop:positive} and \eqref{eq:hd-contact} imply
\eqref{eq:hd-trunc}. More generally, for the same $\theta$,
\begin{equation}\label{eq:hd-copy-ball}
 \int\eta\{P:(T_g)_\#\eta(B(T_g(P),C\delta))\ge
          R^{\ell_1}p^\theta(\delta/h)^n\}\,dg
 \lesssim p R^{-c(\ell_1)}.
\end{equation}
\end{lemma}

\begin{proof}
Work in rescaled coordinates with resolution $r_*=\delta/h$.
Translate the lower corner of each cube to zero
before rescaling. This translates the output at each fixed $g$ and
preserves all ball tests. Thus, each factor lies in $[0,1]^n$ and
its translates by vectors in $[0,1]^n$ lie in $[0,2]^n$.
The conclusion is immediate for $p=0$.
Write $\eta=\eta^{(1)}\otimes\eta^{(2)}$ with each factor dominated by the
corresponding marginal of $\Pi_i$. Let $p^{(j)}=\|\eta^{(j)}\|>0$, so
$p^{(1)}p^{(2)}=p$. Fix $0<\theta<\gamma/(n+\gamma)$, let
$N_j=\lceil (p^{(j)})^{\theta-1}\rceil$, and let
$\sigma_j=(N_jp^{(j)})^{-1}\sum_{\alpha=1}^{N_j}
(\tau_{v_{j,\alpha}})_\#\eta^{(j)}$, where $\tau_v$ is translation
by $v$. The translations can be chosen in the unit cube so that
for $r_*\le r\le1$,
\[
 M_{\sigma_j}(r)\lesssim\log R\left(r^n+
         \min\{(p^{(j)})^{1-\theta},(p^{(j)})^{-\theta}M_{i,j}(Cr)\}\right).
\]
Choose the translations independently and uniformly.
On each dyadic cube of side $r$ the independent normalized
summands are bounded by the displayed minimum $b_j$, and their
expectations sum to at most $r^n$. For nonnegative independent
variables $X_\alpha\le b_j$ with this expectation bound,
$\mathbb E\exp(\sum_\alpha X_\alpha/b_j)
 \le \exp((e-1)r^n/b_j)$ by convexity on $[0,1]$.
This gives the assertion by a union bound over polynomially many
cubes down to side comparable to $r_*$, followed by covering
balls. When $b_j=0$ the assertion is immediate.

For $Cr>1$, the probability bound gives
$M_{\sigma_1}(r)M_{\sigma_2}(r)\le 1\le C^n r^n$.
For $Cr\le 1$ take $C\ge 1$ and apply \eqref{eq:hd-contact} at
$Cr$, absorbing fixed factors into $R^{o(1)}$.
The product of the two minima is at most
\[
 \min\{p^{1-\theta},p^{-\theta}R^{\zeta+o(1)}r^{n+\gamma}\}
 \le R^{\zeta+o(1)}r^{(n+\gamma)(1-\theta)}.
\]
The last inequality follows by taking the weighted geometric
mean of the two terms with weights $\theta$ and $1-\theta$.
The cross terms are $O(r^n)$ before multiplication by the logarithms.
Thus, since $(n+\gamma)(1-\theta)>n$, we have $M_{\sigma_1}(r)M_{\sigma_2}(r)\le
R^{\zeta+o(1)}r^n$. Apply Proposition~\ref{prop:positive} at
$r_*$ to $\sigma_1\otimes\sigma_2$, choosing its loss exponent
$\epsilon$ so that $r_*^{-\epsilon}\le R^{\ell_1/2}$ and then
$\zeta$ sufficiently small. For a point of any translated copy
of $\eta$, its own copy contributes to the output ball mass at
least the original contribution divided by
$N_1p^{(1)}N_2p^{(2)}\le 4p^\theta$. Hence, every point of the event on
the left of \eqref{eq:hd-copy-ball} belongs, after translation,
to the exceptional event of the proposition for every copy.
Averaging over the copies proves \eqref{eq:hd-copy-ball}
with the factor $p$. Fixed constants in the radius are harmless.
Finally, whenever $\psi_\delta(z-T_g(P))>0$, we have
\[
 f_{\eta,g}(z)\le\|\psi\|_\infty\delta^{-n}
               (T_g)_\#\eta(B(T_g(P),C\delta)).
\]
If $f_{\eta,g}(z)>h^{-n}R^{\ell_1}p^\theta$, every such $P$ therefore
satisfies the test in \eqref{eq:hd-copy-ball} with $\ell_1/2$
in place of $\ell_1$. Integrating the convolution first in $z$ over
this set and applying \eqref{eq:hd-copy-ball} proves \eqref{eq:hd-trunc}.
\end{proof}

\subsection{Product labels and conditional ball estimates}\label{subsec:label}

The bound for the exceptional mass in Lemma~\ref{lem:hd-copies}
is linear in the mass of the restriction. Thus, we can sum it
over a family of product restrictions. If each image cube
determines a short list of members of the family, we shall show
that those of small mass contribute little to the total.

Fix a typical pair of cells at a contact and use unit coordinates,
writing $\Pi$ for the conditional product probability. This includes
depth zero. Let $d=R^{-b}$, where $b>0$ is fixed and $d$ lies in
the range of the conditional estimates. For a fixed product restriction
$\eta_j\le\Pi$ of mass $p_j$ apply the proof of
Lemma~\ref{lem:hd-copies} at resolution $d$. Outside
a set of $dg\,d\eta_j(x,y)$-mass $O(p_jR^{-c(e)})$, we have
\begin{equation}\label{eq:label-ball}
 \eta_j\{|T_g(x',y')-T_g(x,y)|\le Cd\}\le R^e p_j^\theta d^n
\end{equation}
for any fixed $e>0$. Here $(x',y')$ is the variable of integration
and $0<\theta<\gamma/(n+\gamma)$ is fixed. The constants are
uniform over the typical pairs of cells. We can replace $C$ by
$R^{o(1)}$ by first testing at $R^\xi d$ with $0<\xi<\min(b,e/(2n))$
and exponent $e/2$.

Suppose now that $\sum_jp_j\le R^{o(1)}$.
For each $g$ and each image cube of side $d$ let a measurable
list of at most $R^{o(1)}$ indices $j$ be given. We call these
indices \emph{labels}. Fix $a>0$. We estimate the mass, summed
with respect to $dg\,d\eta_j$, of pairs whose image cube lists
$j$ and for which $p_j\le R^{-a}$. Each cube containing a point
where \eqref{eq:label-ball} holds has $\eta_j$-mass in its inverse
image at most $R^{e-a\theta}d^n$, taking $C>\sqrt n$. The number
of cubes meeting the image is $O(d^{-n})$. Including the exceptional
points, the mass in question is at most
\[
 C R^{-c(e)}\sum_j p_j+C d^{-n}R^{o(1)}R^{e-a\theta}d^n
 \lesssim R^{-c(e)+o(1)}+R^{e-a\theta+o(1)}.
\]
Taking $0<e<a\theta$ gives a power saving. We refer to this
consequence of \eqref{eq:label-ball} as the \emph{label estimate}.

On any large event we can also impose
\begin{align}
 \Pi\{|T_g(x',y')-T_g(x,y)|\le Cd\}&\le R^{o(1)}d^n,\label{eq:fullcell}\\
 \Pi\{|T_g(x',y')-T_g(x,y)|\le Cd,\ |x'-x|\le Cb'\}
        &\le R^{o(1)}d^n(b')^{d_0},\quad d\le b'\le1 ,
        \label{eq:restrictedcell}
\end{align}
where $0<d_0<\gamma\theta$ is fixed. Apply \eqref{eq:label-ball}
to the full product and to enlarged dyadic $b'$-cubes of the first
factor. They have bounded overlap at each scale and mass
$\le R^{o(1)}(b')^\gamma$. Sum over levels, then use diagonal
selection. These bounds concern the original probability at surviving
centres. Recentring with a larger fixed constant gives the same
bounds for any balls meeting the retained set at a common point.

In particular, for any fixed finite collection of these tests
and any given event of mass $M_R\ge R^{-o(1)}$, we can impose
all tests on a common subevent of mass $(1-o(1))M_R$.
For each fixed error exponent the sum of the exceptional masses
is bounded by a negative power of $R$, even after summing over the dyadic values of $b'$.
Choose the exponent tending to zero so slowly that this sum is
$o(M_R)$. The measure inside each test remains the full measure
specified there.

\section{From annular multipliers to line incidences}\label{sec:hd-analytic}

We shall show that a large contribution from a sector of the
annulus determines a family of lines. For each rotation we divide
the range of $T_g$ into cubes. Above each cube we may choose one
line, and the points near the chosen lines account for a large
part of the product measure. We shall also relate the directions
of these lines to the frequencies in the sector.

Keep the notation of Subsection~\ref{subsec:copies}. Thus,
$\delta=R^{-1}$, $h\sim R^{-H}$, $0<H<1/4$, $\Pi=\mu\otimes\nu$,
and $\Pi_i,m_i$ denote the conditional products and masses for
pairs of $h$-cubes. Assume the omission bound preceding
\eqref{eq:hd-contact} and the truncation estimate \eqref{eq:hd-trunc}
in the remaining cells. Write $m=n-1$ for the number of transverse
coordinates.

\subsection{Coordinates independent of the rotation}

To compare the lines obtained for different rotations, we shall
describe them in the same coordinates on the product space.

Let $V,W$ be linear subspaces of dimensions $k,l$ with
$k+l=n+1$. We allow bounded translations of both measures.
Fix a unit covector $L$ and a measurable set $G\subset O(n)$
such that, for $g\in G$, the map
\[
 C_g x=(P_{V^\perp} x,P_{W^\perp}g^{-1}x,Lx)
\]
is invertible and $\|C_g^{-1}\|\le R^{o(1)}$. We call
$(V,W,L,G)$ a \emph{transverse chart}. In fact, the kernel of
the first two components of $C_g$ is $V\cap gW$. This is a line
for almost all $g$, and we need $L$ to be nonzero on it.
We give the quantitative choice of the charts in
Section~\ref{sec:iteration}. For each fixed $\sigma>0$ and
$\|g-g_0\|\le R^{-\sigma}$, $g\in G$, we have
$\|(C_{g_0}-C_g)C_g^{-1}\|\le R^{-\sigma+o(1)}$. Thus,
$\|C_{g_0}^{-1}\|\le 2\|C_g^{-1}\|$ for large $R$.

Choose a width $0<q\le 1$ with $qh\ge\sqrt{\delta}$, and assume
$|P_{V^\perp}x|,|P_{W^\perp}y|\le R^{o(1)}q$ on the supports. For $q=1$ no
concentration is required. Set
\[
 A(x,y)=(P_{V^\perp}x/q,P_{W^\perp}y/q),\qquad u=Lx,\qquad z=T_g(x,y)=x-gy.
\]
These $m$ \emph{transverse coordinates} and the \emph{longitudinal coordinate} $u$ are independent of $g$. For $A=(A_x,A_y)$ one has
\begin{equation}\label{eq:hd-source-inversion}
 x=C_g^{-1}(qA_x,qA_y+P_{W^\perp}g^{-1}z,u),\qquad gy=x-z .
\end{equation}
For $\beta=(\beta_x,\beta_y)\in V^\perp\times W^\perp$ and $L\xi\ne0$, define
\[
 v_g(\beta)=C_g^{-1}(q\beta_x,q\beta_y,1),\qquad
 \beta_g(\xi)=\frac{(P_{V^\perp}\xi,P_{W^\perp}g^{-1}\xi)}{qL\xi}.
\]
Then $\xi=(L\xi)v_g(\beta_g(\xi))$. In particular, at fixed
$z$ the increment $(\Delta A,\Delta u)=(\beta,1)$ moves both
$x$ and $gy$ by $v_g(\beta)$.

We call $\beta_g(\xi)$ the \emph{slope} of $\xi$ in this chart.
Since $Lv_g(\beta)=1$, the unit vector in the direction of
$v_g(\beta)$ varies by at most $R^{o(1)}qh$ when $\beta$ varies
by at most $h$. This factor $q$ will be needed when the sector
is narrowed.

Let $U$ be a ball of radius $r_0\in[h,1]$ in the slope space,
with centre of size $R^{o(1)}$. For a sufficiently large
enlargement factor $K=R^{o(1)}$ set
\begin{equation}\label{eq:hd-incidence}
 \mathcal J(U)=
 \int_G\sum_{B\in\mathcal D_h}
 \sup_{\beta\in U,\ b\in V^\perp\times W^\perp}
 \Pi\{T_g(x,y)\in K B,\ |A(x,y)-\beta u-b|\le K h\}\,dg .
\end{equation}
Here $\mathcal D_h$ is the grid of cubes of side $h$ and $KB$
is the concentric enlargement of $B$. The line of slope $\beta$
and intercept $b$ in the $(u,A)$ coordinates has equation
$A=\beta u+b$. Thus, $\mathcal J(U)$ measures the incidences
with lines whose slopes belong to $U$. We can take the supremum
over a finite mesh by slightly increasing $K$. The choice of $K$
depends only on the factors $R^{o(1)}$ in the hypotheses.

\subsection{The incidence estimate}\label{subsec:line-estimate}

We prove the assertion at the beginning of this section in its
contrapositive form. We use the truncation estimate
\eqref{eq:hd-trunc} to show that a power saving for
$\mathcal J(2U)$ implies a power saving for the mean $L^1$ norm.

\Needspace{5\baselineskip}
\begin{lemma}\label{lem:hd-analytic}
Assume \eqref{eq:hd-trunc}. Let $P_g$ be measurable Fourier
multipliers of kernel $L^1$ norm at most $R^{o(1)}$, supported
where $|\xi|\sim R$, $|L\xi|\ge R^{1-o(1)}$ and
$\beta_g(\xi)\in U$. If $\mathcal J(2U)\le R^{-c}$ for some
fixed $c>0$, then for some $c'>0$,
\[
 \int_G\|P_g\lambda_g\|_1\,dg\lesssim R^{-c'} .
\]
The same conclusion holds for any fixed product restriction
$\eta\le\Pi$ if we use $\eta$ in \eqref{eq:hd-incidence} and
$(T_g)_\#\eta$ in place of $\lambda_g$, without normalizing
$\eta$.
\end{lemma}

\begin{proof}
We first describe the linearization at a rotation $g_0$.
Let $e$ be the unit vector along $v_{g_0}(0)$. Since
$e^\perp=V^\perp\oplus g_0W^\perp$ as a direct sum, for each skew-symmetric
matrix $\Omega$ we may write
\[
 \Omega=B_1(\Omega)+B_2(\Omega),\qquad
 B_1(\Omega)e\in V^\perp,\quad B_2(\Omega)e\in g_0W^\perp .
\]
Both $B_1$ and $B_2$ are linear with norms $R^{o(1)}$. To see this, decompose
$\Omega e$ in the indicated direct sum, take $B_1$ to be the
skew map $v e^{\mathsf T}-e v^{\mathsf T}$ for the first component $v$, and set
$B_2=\Omega-B_1$. The bound for the splitting follows from the
inverse bound for $C_{g_0}$, by taking the transpose.
Write $Y=g_0y$. At $g=\exp(\Omega)g_0$, rotation of the output
by $\exp(-B_1)$ gives
\begin{equation}\label{eq:hd-linearize}
 \exp(-B_1)T_g(x,y)=x-Y-B_1x-B_2Y+O(R^{o(1)}|\Omega|^2).
\end{equation}

For a unit frequency $\xi'$ with $\beta=\beta_{g_0}(\xi')$
of size $R^{o(1)}$ and $|L\xi'|\ge R^{-o(1)}$, the linear
functional
\[
 \Omega\longmapsto \xi'\cdot(B_1 x+B_2Y)
\]
can be written, with $z_0=x-Y$, in the form
\begin{equation}\label{eq:hd-velocity}
 \xi'\cdot(B_1 x+B_2Y)
 = q\langle\Omega,\ \mathsf D_{\xi'}(A-\beta u)+\mathsf J_{\xi'}z_0\rangle .
\end{equation}
We identify the space of skew matrices with $\R^N$ by
orthonormal coordinates. The two maps $\mathsf D_{\xi'},\mathsf J_{\xi'}$ have
norms at most $R^{o(1)}$ and $\mathsf D_{\xi'}$ has a left inverse of
norm at most $R^{o(1)}$. To see this, first take $\xi'=e$.
Then
\[
 e\cdot(B_1x+B_2Y)
 =-(B_1e)\cdot P_{V^\perp} x-(g_0^{-1}B_2e)\cdot P_{W^\perp} y .
\]
This has no $z_0$ term. For general $\xi'$,
$\min_{\pm}|\xi'\pm e|\le qR^{o(1)}$ by the formula for $v_{g_0}$.
By \eqref{eq:hd-source-inversion} the coefficient of $z_0$ is
therefore bounded by $qR^{o(1)}$. At fixed $u,z_0$, an increment
$a'$ of $A$ gives the same increment $qv'$ of $x,Y$, where
$v'=C_{g_0}^{-1}(a',0)$. Since $Lv'=0$,
\[
 |\mathsf D_{\xi'}a'|
 =\sup_{|\Omega|=1}|\xi'\cdot\Omega v'|
 \sim\operatorname{dist}(v',\R\xi')
 \ge |L\xi'|\,|v'|\gtrsim R^{-o(1)}|a'|.
\]
Finally, the increment $(\beta,1)$ of $(A,u)$ gives the same
increment $v_{g_0}(\beta)$ of $x,Y$. This vector is parallel to
$\xi'$, so $\xi'\cdot\Omega v_{g_0}(\beta)=0$. This proves
\eqref{eq:hd-velocity} and the bounds for its coefficients.

Choose $\sigma>0$ small and partition the rotation group into
sets $I$ of diameter $O(T)$ and Haar volume comparable to $T^N$,
where
\[
 T=R^{-\sigma}\frac{\delta}{qh}.
\]
This choice gives
\[
 R T qh=R^{-\sigma},\qquad RT^2\le R^{-2\sigma},
\]
since $qh\ge\sqrt{\delta}$. These inequalities control the errors
from replacing the linear term by a constant on each piece and
from omitting the quadratic remainder, respectively. We take the
Voronoi cells of a maximal $T$-separated set in $O(n)$ and retain
those meeting $G$. All their points satisfy the inverse
bound above. Within each retained $h$-cell pair split $\Pi_i$
according to the $h$-cube containing $A$. The restrictions are products since
the grid in $V^\perp\times W^\perp$ is a product grid. Include any fixed
source restrictions here. Write $\eta_{ij}$ for these measures,
$p_{ij}$ for their masses and choose a point $(x_{ij},y_{ij})$
in the support of each nonzero $\eta_{ij}$.
There are at most $R^{o(1)}h^{-m}$ indices $j$
per cell. Write
\[
 f_{ij,g}=\psi_\delta*(T_g)_\#\eta_{ij},\qquad
 b_{ij,g}=\min(f_{ij,g},h^{-n}R^{\ell_1}p_{ij}^{\theta}).
\]
By \eqref{eq:hd-trunc}, the weighted integrated truncation error
summed over $i,j$ is bounded by a negative power of $R$. In each $I$
choose $g_0$ with total weighted error at most twice its mean
over $I$. Taking the mean over all of $I$ accommodates arbitrary
measurable $G$.

After the rotation in \eqref{eq:hd-linearize} every transformed
symbol for $g\in I\cap G$ is covered by a single smooth cutoff
$P_I$ supported in the fixed annulus enlarged by a constant, with
$\beta_{g_0}(\xi)\in 2U$. A change of size $O(R^{o(1)}T)$
in direction and rotation changes the slope by at most
$R^{o(1)}T/q\le R^{-\sigma+o(1)}h$. One can take a smooth cutoff
supported in $2U$ and equal to one on $(3/2)U$,
times the radial cutoff. This has kernel norm $R^{o(1)}$ in $L^1$.
To verify this, use the linear frequency coordinates
\[
 L\xi/R,\qquad
 \frac{(P_{V^\perp}\xi,P_{W^\perp}g_0^{-1}\xi)-q\beta_{\rm centre} L\xi}{Rqr_0}.
\]

Denote these coordinates by $(a,\zeta)$ and the inverse map by $F_I$.
Then
\[
 F_I(a,\zeta)=R C_{g_0}^{-1}\bigl(q(a\beta_{\rm centre}+r_0\zeta),a\bigr).
\]
Let $M_I=2+\|C_{g_0}^{-1}\|+|\beta_{\rm centre}|=R^{o(1)}$.
We have
\[
 \|F_I\|\lesssim RM_I^2,\qquad
 \|F_I^{-1}\|\lesssim \frac{M_I}{Rqr_0}.
\]
For $a\ne0$ the slope cutoff is a fixed smooth function of $\zeta/a$.
On the support of the product we have $|\zeta|\le 2|a|$ and
$|a|\lesssim1$. Since $|F_I(a,\zeta)|\sim R$, we also have
$|a|\gtrsim M_I^{-2}$. Thus, the rescaled symbol extends smoothly by zero
across $a=0$ and is supported in a fixed ball. By the chain rule its derivatives of order $j$
are bounded by $C_jM_I^{C_j}$, uniformly in the chart, $q$ and $r_0$.
Fix $C_{\varphi}>0$ so that the enlarged annulus lies in
$|\xi|\le C_{\varphi}R$, and choose $\psi$ supported in the ball of radius
$(4\pi C_{\varphi})^{-1}$ about zero. Then on this annulus
\[
 |1-\widehat\psi(\delta\xi)|
 \le 2\pi\delta|\xi|\int |z|\psi(z)\,dz\le 1/2.
\]

Since $\|\delta F_I\|\lesssim M_I^2$, the same bounds, with possibly larger powers of $M_I$,
hold after division by $\widehat\psi(\delta\xi)$. Let $K_I$
denote the resulting kernel and $k_I$ the inverse Fourier
transform of the divided symbol in the $(a,\zeta)$ coordinates.
For every integer $J\ge0$, integration by parts gives
\[
 \int (1+|z|)^J\bigl(|k_I(z)|+|\nabla k_I(z)|\bigr)\,dz
 \le C_J M_I^{C_J}.
\]
Using $K_I(z)=|\det F_I|\,k_I(F_I^{\mathsf T}z)$ and the
bound for $F_I^{-1}$, we obtain
\[
 \int (1+Rqr_0|z|)^J|K_I(z)|\,dz\le C_J M_I^{C_J}.
\]
The fundamental theorem of calculus applied to $k_I$ gives
\[
 \|K_I(\cdot-d)-K_I\|_1\le C M_I^C |F_I^{\mathsf T}d|.
\]
Both estimates also hold before division.
Since the symbol of $P_I$ equals one on the transformed
support, we can apply the transformed multiplier after $P_I$
with a factor at most $R^{o(1)}$ in the $L^1$ estimate.

On the support of $\eta_{ij}$ replace the displacement in \eqref{eq:hd-linearize}
by $V_{ij}(\Omega)=-B_1x_{ij}-B_2g_0y_{ij}$.

Let $d$ be the error in this replacement, including the quadratic
remainder. Take $\zeta=0$ and then let $\zeta$ run through an orthonormal
basis of $V^\perp\times W^\perp$. The vector $F_I(1,\zeta)$ has slope
$\beta_{\rm centre}+r_0\zeta$ and length at most $R^{1+o(1)}$.
Since $LF_I(1,\zeta)=R$, its unit direction satisfies the hypotheses
of \eqref{eq:hd-velocity}. On each label $A,u,z_0$ vary by $O(h)$.
Thus, \eqref{eq:hd-linearize} and \eqref{eq:hd-velocity} give
\[
 |d\cdot F_I(1,\zeta)|\le R^{1+o(1)}(Tqh+T^2).
\]
Subtracting the value at $\zeta=0$ bounds the remaining components
of $F_I^{\mathsf T}d$ by the same quantity up to a constant.
The translation estimate therefore bounds the $L^1$ error by
$R^{1+o(1)}(Tqh+T^2)\le R^{-\sigma+o(1)}$ even after summation,
since $\sum_{i,j}m_i p_{ij}\le1$.

Set $H_{ij}=K_I*b_{ij,g_0}$. Assign $i$ to the $h$-cube $B$
containing the image at $g_0$ of its centre, and set
\[
 G_{I,B}(\Omega,z)=\sum_{i\in B,j}m_i H_{ij}(z-V_{ij}(\Omega)),
 \qquad M_{I,B}=\sum_{i\in B}m_i .
\]
The preceding replacements and truncation reduce the assertion
to estimating the $L^1$ norms of these sums on $I\cap G$.
Write $A_{ij}=A(x_{ij},y_{ij})$, $u_{ij}=Lx_{ij}$ and
\[
 L_{I,B}=\sup_{\beta\in 2U,\ b\in V^\perp\times W^\perp}
 \sum_{\substack{i\in B,j\\
 |A_{ij}-\beta u_{ij}-b|\le R^{\sigma+o(1)}h}}m_i p_{ij}.
\]
Since $T\le h$, the source points assigned to $B$ map into a
fixed enlargement of $B$ throughout $I$.

Fix $\beta,b$ in the supremum defining $L_{I,B}$. On each
label counted in the sum, $A$ and $u$ differ from $A_{ij}$
and $u_{ij}$ by $O(h)$. Since $|\beta|\le R^{o(1)}$, every
point of the label satisfies
\[
 |A-\beta u-b|
 \le |A_{ij}-\beta u_{ij}-b|+|A-A_{ij}|+|\beta|\,|u-u_{ij}|
 \le R^{\sigma+o(1)}h .
\]
With half-open grids the label sets are disjoint. The weighted
restrictions $m_i\eta_{ij}$ have masses $m_i p_{ij}$.
Hence, the sum of these masses is bounded by the mass of the enlarged tube
over the enlarged image cube. Covering the ball of possible
values of $A-\beta u$ by $R^{m\sigma+o(1)}$ balls of radius $h$
gives, for each $g\in I\cap G$,
\[
 L_{I,B}\le R^{m\sigma+o(1)}
 \sup_{\beta\in 2U,\,b}
 \Pi\{T_g(x,y)\in KB,\ |A-\beta u-b|\le Kh\}.
\]
For a restricted product the same argument uses $\eta$ in place
of $\Pi$. Integrating over $I\cap G$ and summing over $I,B$ gives
\begin{equation}\label{eq:hd-inc-sum}
 \sum_{I,B}m_O(I\cap G)L_{I,B}\le
 R^{m\sigma+o(1)}\mathcal J(2U).
\end{equation}

To estimate the overlap in frequency space, let $\chi$ be a
Schwartz function with compact Fourier support such that
$|\chi(\Omega/T)|\ge1$ for $\exp(\Omega)g_0\in I$ in our chart.
The Fourier transform of $\chi(\Omega/T)G_{I,B}(\Omega,z)$ equals
\[
  T^N\sum_{i\in B,j} m_i\,\widehat\chi\big(T(\tau+V_{ij}^{\mathsf T}\xi)\big)
             \widehat H_{ij}(\xi).
\]
Thus, only indices with $|\tau+V_{ij}^{\mathsf T}\xi|\lesssim T^{-1}$
contribute. In \eqref{eq:hd-velocity} take $\xi'=\xi/|\xi|$ and replace $z_0$
by the centre of $B$ at cost $O(R^{o(1)}h)$ after division by
$q|\xi|$. The left inverse for $\mathsf D_{\xi'}$ confines
$A_{ij}-\beta u_{ij}$ to a ball of radius
$R^{o(1)}/(TqR)=R^{\sigma+o(1)}h$, with centre independent of
$i,j$. For each fixed $i$ this allows at most $R^{m\sigma+o(1)}$ indices $j$. Hence, by H\"older the sum of the
weights $m_i p_{ij}^\theta$ at that frequency is bounded by
\[
 (R^{m\sigma+o(1)}M_{I,B})^{1-\theta} L_{I,B}^{\theta}.
\]
By Cauchy--Schwarz with these weights the squared modulus of
the transform is at most this bound times
\[
 T^{2N}\sum_{i\in B,j}m_i p_{ij}^{-\theta}
 \left|\widehat\chi\big(T(\tau+V_{ij}^{\mathsf T}\xi)\big)
       \widehat H_{ij}(\xi)\right|^2 .
\]
By Plancherel the integral of the latter sum is at most
\[
 C T^N\sum_{i\in B,j}m_i p_{ij}^{-\theta}\|H_{ij}\|_2^2
 \le T^N h^{-n}R^{\ell_1+o(1)} M_{I,B}.
\]
Here $\|H_{ij}\|_2^2\le R^{o(1)}\|b_{ij,g_0}\|_2^2
\le h^{-n}R^{\ell_1+o(1)}p_{ij}^{1+\theta}$.
These estimates use the full parameter ball for the $L^2$ integral.

The translated functions $b_{ij,g_0}(\cdot-V_{ij}(\Omega))$
are supported in a fixed enlargement of $B$.

By the weighted kernel estimate,
\[
 \int_{|z|>h}|K_I(z)|\,dz\le C_J M_I^{C_J}(Rqr_0h)^{-J},
 \qquad Rqr_0h\ge Rqh^2\ge R^{1/2}h\sim R^{1/2-H}.
\]
Since $\|b_{ij,g_0}\|_1\le p_{ij}$ and $\sum_{i,j}m_i p_{ij}\le1$,
the contribution outside a further fixed enlargement is
$O_{A_0}(R^{-A_0})$ after summation and integration in $g$,
by taking $J$ sufficiently large for each fixed $A_0>0$.
By Cauchy--Schwarz on
$(I\cap G)\times C B$ and comparability of Haar and exponential
coordinates, the sum of the main $L^1$ integrals is at most
\[
 R^{(\ell_1+m\sigma(1-\theta))/2+o(1)}
 \sum_{I,B} m_O(I)^{1/2}m_O(I\cap G)^{1/2}
       M_{I,B}^{1-\theta/2}L_{I,B}^{\theta/2}.
\]
Apply H\"older with the three sums of $m_O(I)M_{I,B}$,
$m_O(I\cap G)M_{I,B}$, and $m_O(I\cap G)L_{I,B}$, with exponents
on those sums $1/2,(1-\theta)/2,\theta/2$ respectively.
The first two sums are at most one. By \eqref{eq:hd-inc-sum}
the result is bounded by
\[
 R^{(\ell_1+m\sigma)/2+o(1)}\mathcal J(2U)^{\theta/2}.
\]
Choose $\ell_1,\sigma>0$ so that $\ell_1+m\sigma<c\theta$
and then choose $\zeta$ as in \eqref{eq:hd-trunc}. The last bound
is at most $R^{-(c\theta-\ell_1-m\sigma)/2+o(1)}$. Together
with the error estimates this proves the lemma.
\end{proof}

\subsection{Cutoffs for the next pair of planes}
\label{subsec:hd-exclusion}

In Section~\ref{sec:iteration} we shall restrict the frequencies
to a narrower sector determined by a new pair of planes.
The following variant of Lemma~\ref{lem:hd-analytic} shows that
to bound the contribution from outside this sector it suffices
to consider lines whose directions lie outside a smaller sector.

Let $V',W'$ be fixed subspaces, let $qh\le q'\le q$, and set
\[
 d_g(\xi)=\max\{|P_{(V')^\perp}\xi|,\
                   |P_{(W')^\perp}g^{-1}\xi|\}/|\xi|,\qquad
 \xi\ne 0 .
\]
Write $\mathcal J_{\rm far}(2U)$
for \eqref{eq:hd-incidence} with the slope restricted to
$\beta\in2U$ satisfying
$d_g(v_g(\beta))\ge q'/4$, interpreting an empty supremum as zero.

\Needspace{5\baselineskip}
\begin{lemma}\label{lem:hd-exclusion}
The conclusion of Lemma~\ref{lem:hd-analytic} holds with
$\mathcal J_{\rm far}(2U)$ in its hypothesis if the symbol
of $P_g$ also vanishes where $d_g(\xi)<q'$.
\end{lemma}
\begin{proof}
For fixed $\beta\in2U$ the variation of the normalized
$v_g(\beta)$ across any of the cells $I$ in that proof is
$O(R^{o(1)}T)$, by the formula involving $C_g^{-1}$. The
same bound holds for the change in $d_g$ on rotating the
output by $\exp(-B_1)$. Since
$T\le R^{-\sigma}qh\le R^{-\sigma}q'$, the transformed symbols
are supported where $d_{g_0}(\xi)\ge 3q'/4$. Multiply the
frozen cutoff $P_I$ by a smooth multiplier equal to one there
and supported where $d_{g_0}(\xi)\ge q'/2$. One may use one
minus the product of two smooth low cutoffs in the indicated
normal projections divided by $q'|\xi|$, each equal to one
up to $1/2$ and zero beyond $3/4$, with an auxiliary radial
cutoff equal to one on the annulus.

Each low cutoff on the annulus has bounded kernel norm in
$L^1$, by using frequency scales $R$ tangent to its subspace
and $Rq'$ normal to it. Its kernel has rapid tails at spatial
scale $\delta/q'$. This proves the same $L^1$ and tail bounds
for the product, irrespective of the relative positions of
the subspaces. The translation error estimate is unchanged,
since the extra cutoffs can be applied after taking the
translation difference for the original frozen symbol.
For the tail estimate, $\delta/(q'h)\le\sqrt{\delta}/h$.
In the definition of $L_{I,B}$ keep only slopes with
$d_{g_0}(v_{g_0}(\beta))\ge q'/2$. These slopes satisfy
$d_g(v_g(\beta))\ge q'/4$ throughout $I\cap G$, so
\eqref{eq:hd-inc-sum} holds with $\mathcal J_{\rm far}(2U)$.
The same summation as in Lemma~\ref{lem:hd-analytic} gives the
asserted bound for these multipliers.
\end{proof}

In particular, take a smooth cutoff equal to one for
$d_g\le q'$ and zero for $d_g\ge2q'$, of the same product
form. If $\mathcal J_{\rm far}(2U)\le R^{-c}$ for some fixed $c>0$, inserting this
cutoff preserves a large averaged norm. The new symbol then
has $d_g\le 2q'$ and kernel norm $R^{o(1)}$.
To repeat the argument, use both normal cutoffs
and assume $\dim V'+\dim W'=n+1$. Take a transverse chart
for $V',W'$ with unit covector $L'$ satisfying
$|L'\xi|\ge R^{-o(1)}|\xi|$ on the selected angular piece.
This inequality is inherited if $L'=L$. When changing the covector,
use the finite angular partition in Section~\ref{sec:iteration}.
The new slope satisfies
\[
 \frac{|(P_{(V')^\perp}\xi,P_{(W')^\perp}g^{-1}\xi)|}
      {q'|L'\xi|}
 \le 2\sqrt{2}\frac{|\xi|}{|L'\xi|}\le R^{o(1)}.
\]
One may split into $R^{o(1)}$ unit slope balls by smooth
partitions having kernel norms $R^{o(1)}$, by the rescaling
in the proof of Lemma~\ref{lem:hd-analytic}. All previously
inserted multipliers can be retained through any fixed finite
number of steps. Their kernel bounds multiply and their tails
remain rapidly decreasing outside a fixed ball. If the source
restrictions are supported within $R^{o(1)}q'$ of translates
of $V',W'$, translating the inputs restores the support
hypothesis at width $q'$. The analytic step can then be
repeated provided $q'h\ge\sqrt{\delta}$. The final sector
estimate itself only requires $q'\ge\sqrt{\delta}$.

In particular, if the averaged norm in Lemma~\ref{lem:hd-analytic}
is at least $R^{-o(1)}$, then $\mathcal J(2U)\ge R^{-o(1)}$.
Otherwise a subsequence with a fixed power saving would contradict
the lemma. Choosing a near maximizer in each output cube gives a
large event, since the enlarged cubes have overlap $R^{o(1)}$.
For the complementary frequency cutoff the same argument keeps
the constraint $d_g(v_g(\beta))\ge q'/4$.

\section{Variation of the line directions and the dimensions of the planes}\label{sec:angular}

We now examine how the lines of Section~\ref{sec:hd-analytic}
vary with the rotation. We first show that the same matrix
describes an affine approximation to the directions of the
lines and an affine relation between the two source points.
Comparing the approximations at different scales then gives a
bound for projections onto the lines. Finally, we use the affine
relation and the projection bound to find two planes whose
dimensions add up to $n+1$. These planes may depend on the
rotation. We remove this dependence in Section~\ref{sec:local-planes}.

\subsection{An affine relation for several rotation parameters}
\label{subsec:multi-affine}

For nearby rotations we compare the images of the same pair of
points and the intercepts of the corresponding lines.
After rescaling, these comparisons lead to the following lemma.
We explain the change of coordinates in
Subsection~\ref{subsec:coherence}.

Recall that $m=n-1$. Fix $i>0$, $0<D_0<1$ and let
\[
 T=R^{-i},\qquad r=T^{1/4},\qquad \rho=r^a,
\]
where $0<a<1$ is sufficiently small depending only on $D_0$.
We use the convention on large sets of Subsection~\ref{subsec:conditional}.
The measures in the next lemma may also depend on auxiliary
variables.

\Needspace{5\baselineskip}
\begin{lemma}\label{lem:multi-affine}
Let $\Gamma$ and $\Lambda$ be probability measures with bounded
coordinates
\[
 p=(\tau,\alpha)\in\R^m\times\R^m,\qquad
 (\ell,u_0,v,w)\in\R\times\R\times\R^m\times\R^m,
\]
respectively. The $\tau$-marginal has Lebesgue density at most
$R^{o(1)}$. Let $\mathcal A$ be a measurable event of large
$\Gamma\otimes\Lambda$-mass, with source sections $\mathcal A_p$. Write
$V_p=v-\tau u_0$ and $W_p=w-\alpha u_0$. Assume that at both
scales $s'=r,\rho$ the following conditions hold.
\begin{enumerate}
\item For each grid interval $I$ of length $s'$ and ball $B_{b'}$
of radius $s'\le b'\le1$,
\[
 \Lambda\{\ell\in I,\ (u_0,v)\in B_{b'}\}
      \le R^{o(1)} s' (b')^{m+D_0}.
\]
\item For each $p$, the image $(\ell,V_p,W_p)(\mathcal A_p)$ meets at most
$R^{o(1)} (s')^{-n}$ grid cells of side $s'$. Each $(\ell,V_p)$-cell
has $\Lambda|_{\mathcal A_p}$-mass at most $R^{o(1)} (s')^n$.
\end{enumerate}
Then there are a vector $a_0$ and an $m\times m$ matrix $B$, both
of norm at most $R^{o(1)}$, and vectors $c_I$ for the
$\rho$-intervals such that on a large part of $\mathcal A$,
\begin{equation}\label{eq:multi-affine}
 |\alpha-a_0-B\tau|\le R^{o(1)}\rho,
 \qquad |w-a_0 u_0-Bv-c_{I(\ell)}|\le C_m\rho.
\end{equation}
Here $I(\ell)$ is the grid interval of length $\rho$ containing $\ell$.
\end{lemma}

\begin{proof}
For each $s'$ set $\lambda_I=(s')^{-1}\Lambda|_{\{\ell\in I\}}$
and $X=(u_0,v)$. If $\lambda'\le\lambda_I$ has mass $b$, then
\begin{equation}\label{eq:multi-energy}
 \int\sum_J\lambda'\{V_p\in J\}^2\,d\Gamma(p)
 \lesssim R^{o(1)} (s')^m b^{1+D_0/(m+D_0)} ,
\end{equation}
where $J$ ranges over the grid cubes of side $s'$. Indeed, two
points whose images belong to the same cube satisfy
$|v-v'-\tau(u_0-u_0')|\lesssim s'$. If $|X-X'|\gg s'$, then
$|u_0-u_0'|\gtrsim |X-X'|$. Thus, the possible values of $\tau$ lie
in a ball of radius $O(s'/|X-X'|)$. The density bound and the first
hypothesis give an upper bound for the left hand side of
\eqref{eq:multi-energy} of the form
\[
 R^{o(1)} (s')^m b\sum_{s'\le b'\lesssim 1}
 (b')^{-m}\min\{b,(b')^{m+D_0}\}.
\]
Here and below such sums are over dyadic radii. Splitting the
sum at $b'=b^{1/(m+D_0)}$ proves \eqref{eq:multi-energy}.

For each $p$ we shall need a bound on the number of possible
$W_p$-cubes above each $(\ell,V_p)$-cube. Discard those
$(\ell,V_p)$-cubes for which this number exceeds $R^c$, where
$c>0$ is fixed. By the second hypothesis their total mass is
at most
\[
 (R^{-c+o(1)} (s')^{-n})(R^{o(1)} (s')^n)=R^{-c+o(1)}.
\]
Choosing $c$ tending to zero sufficiently slowly, we thus have
at most $R^{o(1)}$ choices at both scales. This remains true
after an orthogonal change of coordinates in either factor or
an enlargement of the cubes by a fixed factor.

\smallskip\noindent
\emph{One-dimensional parameter slices.}
Fix a unit direction $e$ in $\R^m$ and a coordinate $j$
of $\alpha$. We prove that on a large subset
\begin{equation}\label{eq:slice-affine}
 |\alpha_j-a_e(\tau_\perp)-b_e(\tau_\perp)t|
       \le R^{o(1)}\rho,\qquad t=e\cdot\tau,\quad \tau_\perp=\tau-te .
\end{equation}
The coefficients may be taken of size $R^{o(1)}$.
This assertion applies to any large subset.

We shall apply Lemma~\ref{lem:pinned} in the $(t,\alpha_j)$-plane
to obtain \eqref{eq:slice-affine}. We select pairs of parameters
whose source sections have a large intersection. With the first
parameter fixed, we bound the number of angular intervals of
length $r$ met by the directions of the selected pairs.

Write $v_e=e\cdot v$, $v_\perp=v-v_e e$ and set
$\chi_e=(\ell,v_\perp-\tau_\perp u_0)$. For each $\tau_\perp$, the bounded
range of $\chi_e$ meets $O(r^{-m})$ cubes $Q$ of side $r$.
We first show that we can arrange
\begin{equation}\label{eq:slice-source}
 \Lambda_{\tau_\perp}\{\chi_e\in Q,\ (u_0,v_e)\in B_{b'}\}
 \le R^{o(1)}r^m(b')^{1+D_0},\qquad r\le b'\le1,
\end{equation}
where $\Lambda_{\tau_\perp}$ is a restriction independent of
$t$ and $\alpha$, losing a negligible fraction of the event.
Indeed, for a fixed source point with $\ell\in I$, integrate the
$\lambda_I$-mass of partners with
$|(u_0,v_e)-(u_0',v'_e)|\le C b'$ and
$|v_\perp-v'_\perp-\tau_\perp(u_0-u_0')|\le C r$
over bounded $\tau_\perp$ with Lebesgue measure.
Set $X_*=(u_0,v_\perp)$. Necessarily $|X_*-X_*'|\lesssim b'$.
For each partner the set of possible $\tau_\perp$ has measure at most
$C(r/(r+|X_*-X_*'|))^{m-1}$, since for $|X_*-X_*'|\gg r$
the second condition forces
$|u_0-u_0'|\gtrsim |X_*-X_*'|$. The denominator is independent of $v_e$. For $r\le b\lesssim b'$ the set
$|X_*-X_*'|\le b$, $|v_e-v'_e|\le C b'$ is covered in $X$-space
by $O(b'/b)$ balls of radius $O(b)$. Its $\lambda_I$-mass is
therefore at most $R^{o(1)} b' b^{m-1+D_0}$. Summing on dyadic
scales $b$ from $r$ to $O(b')$, including the innermost ball,
bounds the integral by
\[
  R^{o(1)} b' r^{m-1}\sum_{r\le b\lesssim b'}b^{D_0}
       \lesssim R^{o(1)} r^{m-1} (b')^{1+D_0}.
\]
Multiplying by $r$ gives the corresponding estimate for $\Lambda$.
Apply Markov's inequality with respect to $\tau_\perp$ and
the source point at all dyadic radii $b'$. The density bound
allows us to discard a negligible fraction of $\mathcal A$ so that the
required estimate holds for balls centred at the remaining
points. Doubling the radii gives \eqref{eq:slice-source} for
arbitrary centres.

Disintegrate $\Gamma$ with respect to $\tau_\perp$. The support is
bounded, so the set on which the density of this marginal is
below $\chi_1$ has marginal measure $O(\chi_1)$. Taking
$\chi_1=R^{-o(1)}$ sufficiently small, we obtain a large set
of sections with large incidence mass and conditional $t$-density
at most $R^{o(1)}$. On such a section write
$\Gamma_{\tau_\perp}$ for the conditional probability and let
\[
 b_{\tau_\perp}=\int\Lambda_{\tau_\perp}(\mathcal A_p)\,d\Gamma_{\tau_\perp}(p).
\]
Retain the parameters for which
$\Lambda_{\tau_\perp}(\mathcal A_p)\ge b_{\tau_\perp}/2$ and normalize
the restriction of $\Gamma_{\tau_\perp}$ to a probability. The
retained parameters have conditional mass at least
$b_{\tau_\perp}/2\ge R^{-o(1)}$, so the new $t$-density is
still at most $R^{o(1)}$. In the rest of the argument on this
section we use the normalized probability. By averaging we may
choose one $Q$ so that, with
$\Lambda_Q=r^{-m}\Lambda_{\tau_\perp}|_{\{\chi_e\in Q\}}$, the mean
of $\Lambda_Q(\mathcal A_p)$ is large. Its total mass is at most $R^{o(1)}$.
For each parameter the map
\[
             \mathsf P_p=(v_e-t u_0,\ w_j-\alpha_j u_0)
\]
takes $\mathcal A_p\cap\{\chi_e\in Q\}$ into at most $R^{o(1)}r^{-1}$
squares of side $r$. 
This count holds for every $Q$. Averaging was used
only to obtain the lower bound for the mean mass.
Indeed, on $\{\chi_e\in Q\}$ the coordinates $\ell$ and
$v_\perp-\tau_\perp u_0$ are fixed to accuracy $O(r)$. Since
\[
 V_p=(v_e-tu_0)e+v_\perp-\tau_\perp u_0,
\]
each interval of length $r$ for $v_e-tu_0$ allows only $O_n(1)$
grid cubes for $(\ell,V_p)$. The bounded range of $v_e-tu_0$
meets $O(r^{-1})$ such intervals. After the deletions above,
each of these cubes allows at most $R^{o(1)}$ cubes for $W_p$,
and hence at most $R^{o(1)}$ intervals for $w_j-\alpha_j u_0$.
This proves the count. A ball $B_{b'}$ of radius $b'\ge r$
meets only $O(1+b'/r)$ intervals in the first coordinate.
By the mass bound for $(\ell,V_p)$-cells and $n=m+1$,
\[
 ((\mathsf P_p)_\#(\Lambda_Q|_{\mathcal A_p}))(B_{b'})
 \lesssim r^{-m}(1+b'/r) R^{o(1)}r^n
 \lesssim R^{o(1)} b'.
\]

Let $\Gamma'$ denote the normalized probability. By
Cauchy--Schwarz,
\[
 \iint\Lambda_Q(\mathcal A_p\cap \mathcal A_{p'})\,d\Gamma'(p)d\Gamma'(p')
 \ge \|\Lambda_Q\|^{-1}\left(\int\Lambda_Q(\mathcal A_p)\,d\Gamma'(p)\right)^2
 \ge R^{-o(1)}.
\]
Thus, there is a large set of pairs for which the common mass
is large. The density bound allows us to require
$|t-t'|\ge R^{-o(1)}$. For each pair discard $\mathsf P_{p'}$-squares
of common mass below $r^{1+D_0/8}$, losing at most
$r^{D_0/8}R^{o(1)}$. The common preimage of one square of each
map confines $(u_0,v_e)$ to a ball of radius $R^{o(1)}r$ and
has mass at most $r^{1+D_0}R^{o(1)}$ by
\eqref{eq:slice-source}. Consequently, through every remaining
$\mathsf P_p$-image point, the $Cr$-strip in direction
$(t'-t,\alpha'_j-\alpha_j)$ contains at least
$r^{1+D_0/8}/(r^{1+D_0}R^{o(1)})=r^{-7D_0/8}R^{-o(1)}$
occupied $\mathsf P_p$-square centres. Indeed, the two maps differ by
$(t'-t,\alpha'_j-\alpha_j)u_0$.

For fixed $p$, let $\mathcal U_p$ be the set of angular grid intervals
of length $r$ containing one of these directions. Choose one
$p'$ for each such interval. Moving the directions to the grid
changes strip widths by at most $O(r)$ on the bounded range in
question. Integrate the number of centres in each strip against
$(\mathsf P_p)_\#(\Lambda_Q|_{\mathcal A_p})$ and sum over the directions. As the
common mass for each chosen pair is large, the sum is at least
$|\mathcal U_p|r^{-7D_0/8}R^{-o(1)}$.
For the upper bound each square centre $z$ contributes at most
$R^{o(1)}$ in all, by integrating $C/(r+|x-z|)$ using the ball
bound. Indeed, this kernel bounds the number of mesh directions
for which $z$ lies in the indicated strip through $x$.
Summing over the centres gives
\[
 |\mathcal U_p|r^{-7D_0/8}R^{-o(1)}
 \le r^{-1}R^{o(1)},\qquad
 |\mathcal U_p|\le r^{-1+D_0/2}
\]
for large $R$.

The image of $\Gamma'$ under
$p\mapsto(t,\alpha_j)$ gives every ball of radius $b'$ mass at
most $R^{o(1)} b'$ by the bound on the $t$-density.
Lemma~\ref{lem:pinned} with exponent $D_0/2$ now gives a strip
of width $\rho$ in the $(t,\alpha_j)$-plane containing a large
set of parameters. The proof of that lemma also allows auxiliary
variables. The estimates for balls are integrated against the
image measure, and the count for intervals of small mass is
made for each parameter before integration.
If $(d_1,d_2)$ is a unit vector along this strip, the range of
$t$ in the strip has length $O(|d_1|+\rho)$ on the bounded
support. Thus, $|d_1|\ge R^{-o(1)}$ by the density bound. Solving
the strip inequality for $\alpha_j$ gives \eqref{eq:slice-affine}.
The affine constraint depends only on the parameters,
so we can restore their entire preceding source sections. Each
has mass at least $b_{\tau_\perp}/2$, and undoing the normalization
costs at most a further factor $2/b_{\tau_\perp}$.
To select the functions measurably, fix $\kappa_0>0$ and maximize
the retained conditional incidence on a finite coefficient mesh
of step $\rho$ in $[-R^{\kappa_0},R^{\kappa_0}]^2$, with tolerance
$R^{\kappa_0}\rho$. The preceding argument gives a large maximum
along every sequence of the retained slices with large incidence,
since the rounding error is $O(\rho)$. Lemma~\ref{lem:conditional}
therefore gives a large integral of these maxima. Let $\kappa_0$
tend to zero sufficiently slowly to obtain \eqref{eq:slice-affine}.

\smallskip\noindent
\emph{Interpolation.}
Impose \eqref{eq:slice-affine} successively for all $j$ and the
directions $e_i$ and $(e_i+e_k)/\sqrt2$, $i<k$, of an
orthonormal frame. Call the resulting event $\mathcal A'$. For each $j$
define $f_j(\tau)$ by the affine formula from direction $e_1$.
For almost all $\tau$ where $\mathcal A'$ has positive conditional
probability, $f_j$ agrees with every other corresponding formula
to $R^{o(1)}\rho$. Remove the exceptional null sets.
Normalize the bounding box to unit volume, and let $f_*$ be the
Lebesgue density of the $\tau$-marginal of the measure of $\mathcal A'$.
By $0\le f_*\le R^{o(1)}$ and $\int f_*\ge R^{-o(1)}$ there is a
set $G$ of large volume where $f_*\ge R^{-o(1)}$ and the stated
agreements hold.

Choose three numbers $a_i,b_i,z_i$ independently and uniformly
in each coordinate interval of the box. The probability that
\[
             \prod_{i=1}^m\{a_i,b_i,z_i\}\subset G
\]
is at least $|G|^{3^m}$ by repeated Jensen's inequality, tripling
one coordinate at a time. We can require
$|a_i-b_i|\ge R^{-o(1)}$ and fix $a_i,b_i$ while retaining a
set $G'$ of such $z$ of large volume. Interpolate $f=(f_j)_j$
at the $2^m$ vertices in $\prod_i\{a_i,b_i\}$ by a
\emph{multi-affine polynomial} $P$, that is, a polynomial affine
in each variable separately. For each $i$, the two interpolation
weights are
\[
 \frac{b_i-z_i}{b_i-a_i},\qquad \frac{z_i-a_i}{b_i-a_i}.
\]
Both have size at most $R^{o(1)}$. Using \eqref{eq:slice-affine}
in each coordinate in turn gives $|P(z)-f(z)|\le R^{o(1)}\rho$
on $G'$. The coefficients of $P$ are also bounded by $R^{o(1)}$.

For each $i<k$, hold all other variables fixed and set
$z_i=\sigma+c/2$, $z_k=\sigma-c/2$ on the line $z_i-z_k=c$.
Since $P$ is multi-affine, the coefficient of $\sigma^2$ is
$\partial_i\partial_k P$. The diagonal affine formula remains
affine in $\sigma$ because its unit-speed coordinate is $\sqrt2\,\sigma$.
By Fubini there are diagonal sections of length $R^{-o(1)}$ in $G'$ above a
set of remaining $m-2$ variables of large volume. Interpolation
at three points separated by $R^{-o(1)}$ on each such section,
using the diagonal formulas, yields
$|\partial_i\partial_k P|\le R^{o(1)}\rho$ there.
Repeating the interpolation in the remaining $m-2$ variables
bounds every coefficient of this derivative by $R^{o(1)}\rho$.
Omitting all mixed monomials gives $a_0+B\tau$ with the claimed accuracy.
The lower bound on $f_*$ on $G'$ gives a large part of $\mathcal A'$
satisfying the first part of \eqref{eq:multi-affine}.

\smallskip\noindent
\emph{Source coordinates.}
At $s'=\rho$ split each $\lambda_I$ into $\lambda_{I,K}$ by
the $s'$-cubes $K$ of $w-a_0 u_0-Bv$. On the remaining event this
coordinate is $W_p-BV_p+O(R^{o(1)} s')$, so the total number
of triples $(I,J,K)$ per parameter is at most $R^{o(1)} (s')^{-n}$.
Let $\mathcal K$ be the pairs $(I,K)$ with
$\|\lambda_{I,K}\|\le R^{-c}$ for some fixed $c>0$.
By Cauchy--Schwarz over the occupied triples, followed by
\eqref{eq:multi-energy}, their contribution is at most
\begin{align*}
 &R^{o(1)} (s')^{1-n/2}
 \left(\sum_{(I,K)\in\mathcal K}\int\sum_J
 \lambda_{I,K}\{V_p\in J\}^2\,d\Gamma(p)\right)^{1/2}\\
 &\quad\le R^{o(1)} (s')^{1-n/2}
 \left((s')^m R^{-cD_0/(m+D_0)}
 \sum_{I,K}\|\lambda_{I,K}\|\right)^{1/2}
 = R^{-cD_0/(2(m+D_0))+o(1)},
\end{align*}
since the last sum is $(s')^{-1}$ and $m=n-1$. Letting $c$
tend to zero sufficiently slowly, we may discard these pairs.
Since $\|\lambda_I\|\le R^{o(1)}$, only $R^{o(1)}$ choices of
$K$ remain for each $I$. Choose the one of greatest incidence
mass and let $c_I$ be its centre. Both inequalities in
\eqref{eq:multi-affine} now hold on a large part of $\mathcal A$, as
required.
\end{proof}

\subsection{Comparison of affine approximations at different scales}
\label{subsec:coherence}

Let $g=g(\zeta)$ be a smooth rotation chart in $N=n(n-1)/2$
variables, with bounded first and second derivatives and uniformly
invertible differential in tangent coordinates. We work on a
compact subchart, where Haar and Lebesgue densities are comparable.
For subsets of the chart, $|\cdot|$ denotes Lebesgue measure
in these coordinates.
For each $g$ choose a unit vector $\xi(g)$ measurably and let
$\eta(g)=g^{-1}\xi(g)$. To apply Lemma~\ref{lem:multi-affine} we
first express changes in the points and the line directions in
the coordinates of that lemma. Fix $g_0=g(\zeta_0)$ and a unit vector
$\xi_0$. Suppose $|\zeta-\zeta_0|\lesssim T$ and $|\xi(g)-\xi_0|\lesssim T$.
Set $\Delta\zeta=\zeta-\zeta_0$ and
\begin{gather*}
 \Omega_0(\Delta\zeta)=Dg(\zeta_0)[\Delta\zeta]g_0^{-1},\qquad
 L_0\Delta\zeta=\Omega_0(\Delta\zeta)\xi_0,\\
 \tau=L_0\Delta\zeta/T,\qquad
 \alpha=P_{\xi_0^\perp}(\xi(g)-\xi_0)/T .
\end{gather*}
The map $L_0$ surjects onto $\xi_0^\perp$ and has a bounded right
inverse, since every $b\perp\xi_0$ is the image of $\xi_0$ under
$b\xi_0^{\mathsf T}-\xi_0 b^{\mathsf T}$. Thus, $\tau$ has
bounded density on a normalized chart cube of side $T$, up to
a factor $R^{o(1)}$ after restriction to a large set.

Suppose $x,y$ lie in a fixed ball, $T_{g_0}(x,y)$ is in
a $T$-ball about $z^0$ and $x_\perp$ is in a $T$-ball about
$b^0\in\xi_0^\perp$, where $\perp$ denotes projection off $\xi_0$.
Set
\[
 u_0=\xi_0\cdot x,\quad \ell=\xi_0\cdot(T_{g_0}(x,y)-z^0)/T,\quad
 v=(T_{g_0}(x,y)-z^0)_\perp/T,\quad w=(x_\perp-b^0)/T.
\]
The components of $T_g(x,y)/T$ along $\xi_0$ and in
$\xi_0^\perp$ are, up to translations depending on $g$ and
errors of order $T$, respectively $\ell$ and $v-\tau u_0$.
Indeed, since $\Omega_0(\Delta\zeta)$ is skew-symmetric,
\[
 T_g(x,y)=T_{g_0}(x,y)-\Omega_0(\Delta\zeta)(b^0-z^0)-u_0 L_0\Delta\zeta+O(T^2).
\]
Similarly, the line through $x$ in direction $\xi(g)$ meets
$\xi_0^\perp$ at
\[
 x_\perp-\frac{u_0\,\xi(g)_\perp}{\xi_0\cdot\xi(g)}
 = b^0+T(w-\alpha u_0)+O(T^2).
\]
Consequently, whenever the hypotheses of Lemma~\ref{lem:multi-affine}
hold, we obtain on the selected set
\begin{align}
 \xi(g)&=\xi_0+T a_0+B L_0\Delta\zeta+O(R^{o(1)}T\rho),\label{eq:coh-x}\\
 \eta(g)&=g_0^{-1}(\xi_0+T a_0)
             +g_0^{-1}(B-\operatorname{Id}) L_0\Delta\zeta
             +O(R^{o(1)}T\rho).\label{eq:coh-y}
\end{align}
Here $B$ acts on $\xi_0^\perp$. The second formula follows by
expanding $g^{-1}$ to first order at $g_0$. We require no
differentiability of $\xi$.

On a single cube the estimate for the proportion of rotations
for which the direction lies in a given slab depends on the side
length of the cube. We compare the affine approximations on
nested cubes to remove this dependence on a large set of rotations.

\Needspace{5\baselineskip}
\begin{lemma}\label{lem:coherence}
Consider an event of large measure in a product of the chart
and a probability space, with a fixed choice of $\xi(g)$.
Fix $0<a<1$ and $i_*>0$. Suppose there is a sequence
of finite chains of depths, indexed by $\iota\ge1$, satisfying
\[
 0<i_0^{(\iota)}<\cdots<i_{j_{\max}^{(\iota)}}^{(\iota)}=i_*,
 \qquad i_{j+1}^{(\iota)}\le(1+a/8)i_j^{(\iota)},\qquad
 i_0^{(\iota)}\longrightarrow0 .
\]
For each fixed chain and each of its depths $i$, set
$T=R^{-i}$ and $\rho=T^{a/4}$. Assume that along every
subsequence one can restrict any large subset further to a large set on which, for this choice of $\xi$,
\eqref{eq:coh-x}--\eqref{eq:coh-y} hold with one affine pair
per dyadic chart cube of side comparable to $T=R^{-i}$.
Coefficients of the two linear parts are bounded by $R^{o(1)}$.
Use $T_*=R^{-i_*}$, $\rho_*=T_*^{a/4}$. There is a large
restriction, with set of rotations $G$, on which the linear parts
$J_\xi(g),J_\eta(g)$ at depth $i_*$ satisfy for
$f=\xi,\eta$, $b\ne0$ and $\rho_*\le \sigma\le1$,
\begin{equation}\label{eq:coh-projection}
 \big|\{g\in G:\ |f(g)\cdot b-c|\le \sigma|b|,\
      |J_f(g)^{\mathsf T}b|\ge \epsilon |b|\}\big|
 \le R^{o(1)} \sigma
\end{equation}
uniformly in $c$ and $b$, for any $\epsilon=R^{-o(1)}$.
Moreover, let $C$ be a final chart cube and let
$G'\subset G\cap C$ have $|G'|\ge R^{-o(1)}|C|$.
If another affine map approximates $f$ on $G'$ with error at
most $R^{o(1)}T_*\rho_*$, its linear part differs from $J_f$
on $C$ by at most $R^{o(1)}\rho_*$.
\end{lemma}

\begin{proof}
Fix one chain and omit the index $\iota$ for the moment. Use nested
dyadic grids of side comparable to $T_j=R^{-i_j}$. Take the
restrictions in the hypothesis successively and let $p_*$ be the
remaining product mass. Starting at the finest level, delete
each cube in which the remaining mass is less than $\chi_2$
times the volume of the cube. The total loss is at most
$C(j_{\max}+1)\chi_2$. Taking $\chi_2=p_*/(2C(j_{\max}+1))$ leaves a large
event. The proportion of rotations occurring in each remaining
cube is at least $\chi_2$, since the grids are nested and the later deletions
are made at coarser levels.

Two affine maps differing by at most $b_1$ on a subset of
relative volume $p$ of a cube of side $b_2$ have linear parts
differing by $O_N(b_1/(b_2 p))$. This follows by the volume of a
slab, after taking a scalar component. This proves the last
assertion of the lemma. Comparing parent and child approximations
on each surviving child gives, writing $J_j$ for the linear part of either approximation at level $j$,
\[
 \|J_{j+1}-J_j\|\le R^{o(1)}T_j^{1+a/4}/T_{j+1}
                    \le R^{o(1)}T_j^{a/8}.
\]
For each fixed chain let $C_\iota(R)\ge1$ bound the reciprocal
of the retained mass, the factors multiplying $T_j^{1+a/4}$
in the affine errors and the factors multiplying $T_j^{a/8}$
in these comparisons. For fixed $\iota$ we have $C_\iota(R)=R^{o(1)}$.
Choose increasing thresholds $R_\iota\to\infty$ such that for
$R\ge R_\iota$ the chain is available, $C_\iota(R)\le R^{1/\iota}$ and
$j_{\max}^{(\iota)}\le(\log R)/\iota$. For $R_\iota\le R<R_{\iota+1}$ use chain $\iota$.
Thus, $C_*=C_\iota(R)=R^{o(1)}$, $j_{\max}=o(\log R)$ and $i_0=o(1)$.
Summing along each surviving branch gives
\[
 \|J_{j_{\max}}-J_j\|\le j_{\max} C_* T_j^{a/8}.
\]

Normalize $|b|=1$ and take $0<\epsilon\le1$, decreasing it to
one if necessary. Start counting at the first level $j_0$ with
$2(j_{\max}+1)C_* T_{j_0}^{a/8}\le\epsilon$. Since
$\log_R(2(j_{\max}+1)C_*/\epsilon)=o(1)$ and successive depth ratios
are bounded, $i_{j_0}=o(1)$ and $j_0<j_{\max}$ for large $R$.
On every cube meeting the set in \eqref{eq:coh-projection} at level $j\ge j_0$
we have $|J_j^{\mathsf T}b|\ge\epsilon/2$. At $j<j_{\max}$ the
affine error is at most
$C_* T_j^{1+a/4}\le C_* T_j^{a/8}T_{j+1}\le\epsilon T_{j+1}$.

While $\sigma\le\epsilon T_{j+1}$, these points in each parent
therefore lie in a slab of thickness $O(T_{j+1})$.
Enlarging the slab by a child diameter shows that children
meeting this set occupy a fraction at most $C_N T_{j+1}/T_j$
of the parent. At the first level $j$ with $\sigma>\epsilon T_{j+1}$,
the slab itself occupies at most $C_N\sigma/(\epsilon T_j)$ of
the parent. Such a level exists since $\sigma\ge\rho_*>T_*$.
Multiplying these fractions bounds the volume by
$C_N^{j_{\max}} \sigma/(\epsilon T_{j_0})$. This proves \eqref{eq:coh-projection}
since $C_N^{j_{\max}} T_{j_0}^{-1}\epsilon^{-1}=R^{o(1)}$.
\end{proof}

\subsection{Longitudinal projection on the selected sections}
\label{subsec:graph-projection}

We use Lemma~\ref{lem:coherence} to estimate the mass of the
possible second points when the first point and a longitudinal
interval are fixed. We first average over the rotations and then
pass to individual sections.

At the final depth write $T=T_*$ and $\rho=\rho_*$. Let $Q$ be a cube of side $T$ in the
second factor. Write $y=y_Q+TY$ with $y_Q$ its centre, and let
$\nu_Q$ be the conditional probability expressed in $Y$ coordinates. Suppose its ball masses are bounded by
$R^{o(1)}\sigma^{1+\epsilon_0}$ for $\rho\le \sigma\le1$ with $\epsilon_0>0$.
Then, for any fixed sufficiently small $c_0>0$ and any fixed $C>0$,
\begin{align}
 &\int_G\iint
 \mathbf 1_{\{|\eta(g)\cdot(Y-Y')|\le C\rho,\
  |J_\eta(g)^{\mathsf T}(Y-Y')|\ge c_0|Y-Y'|\}}
 \,d\nu_Q(Y)\,d\nu_Q(Y')\,dg
 \le R^{o(1)}\rho .\label{eq:graph-test}
\end{align}
Indeed, for $|Y-Y'|\sim \sigma\ge\rho$, \eqref{eq:coh-projection}
bounds the measure of the rotations in question by
$R^{o(1)}\rho/\sigma$. Including also $|Y-Y'|<\rho$, we obtain
\[
 R^{o(1)}\left(\rho^{1+\epsilon_0}
 +\rho\sum_{\rho\le \sigma\lesssim1}\sigma^{\epsilon_0}\right)
 \lesssim R^{o(1)}\rho
\]
uniformly in the cell.
Before conditioning on a rotation cube, output cube or source
cell pair, average with the original cell weights and use
Markov's inequality to impose the bound $R^{o(1)}\rho$ on
the inner integral at the actual $(g,Y)$. The same test applies
to the first input with $\xi,J_\xi$ when its ball exponent
exceeds one.

Now suppose we apply Lemma~\ref{lem:multi-affine} again in one
final rotation cube, on a subset of $G$ of relative measure
at least $R^{-o(1)}$ in the cube. The new coefficients satisfy
\eqref{eq:coh-x}--\eqref{eq:coh-y}. By the last assertion
of Lemma~\ref{lem:coherence} we have
\[
 J_\eta=g_0^{-1}(B-\operatorname{Id})L_0+O(R^{o(1)}\rho).
\]
For a cube $P$ of side $T$ in the first factor write
$x=x_P+TX$, with $x_P$ its centre.
After absorbing constant terms in $c_I$,
\eqref{eq:multi-affine} implies
\begin{equation}\label{eq:cell-graph}
 (\operatorname{Id}-B)X_\perp+B(g_0Y)_\perp
      =c_I+O(R^{o(1)}\rho),\qquad
 \xi_0\cdot(X-g_0Y)+c^0\in I,
\end{equation}
where $I$ is a $\rho$-interval and $c^0$ is fixed on the cell
pair. The term $a_0 u_0$ varies by at most $R^{o(1)}T$ there.

We claim that for fixed $g,X,I$ the set of $Y$ satisfying the
pointwise bound and \eqref{eq:cell-graph} has $\nu_Q$-measure
at most $R^{o(1)}\rho$. Indeed, take any two such points $Y,Y'$.
Write $b=Y-Y'$ and $b_0=(g_0 b)_\perp$. Subtraction gives
$|\xi_0\cdot g_0 b|\le\rho$ and $|B b_0|\le R^{o(1)}\rho$.
Unless $|b|\le R^{o(1)}\rho$, a range handled by the ball bound,
\[
 |\langle (B-\operatorname{Id})^{\mathsf T}b_0,b_0\rangle|
      \ge |b_0|^2/2,\qquad
 |J_\eta^{\mathsf T}b|\gtrsim |b|.
\]
Here we used the uniformly bounded right inverse of $L_0$.
Moreover, $|\eta(g)\cdot b|\le C\rho$ since
$\eta(g)=g_0^{-1}\xi_0+O(R^{o(1)}T)$. The pointwise version
of \eqref{eq:graph-test} proves the assertion. Interchanging the
roles, subtraction at fixed $Y,I$ gives
$|(\operatorname{Id}-B)(X-X')_\perp|\le R^{o(1)}\rho$.
Writing $b_0=(X-X')_\perp$, we have
$|\langle B^{\mathsf T} b_0,b_0\rangle|\ge |b_0|^2/2$
outside a ball of radius $R^{o(1)}\rho$. Thus, the same
argument applies with $J_\xi$ in place of $J_\eta$.

\subsection{Normal coordinates and the ranks of the two linear maps}
\label{subsec:scaled-graph}

We next carry out the comparison in the normal coordinates of
Section~\ref{sec:hd-analytic}. We must keep track of the dependence
on $q$ since the width of the sector may be much smaller than $T$.
Recall that $\dim V+\dim W=n+1$, that $L$ is a unit covector and
that $0<q\le1$. We have
\[
 C_g=(P_{V^\perp},P_{W^\perp} g^{-1},L),\qquad
 \beta(g)=\frac{(P_{V^\perp}\xi(g),P_{W^\perp}\eta(g))}{q L\xi(g)},\qquad
 \eta(g)=g^{-1}\xi(g).
\]
Let $\xi_0$ be a reference unit vector, $\eta_0=g_0^{-1}\xi_0$
and $\beta^0=(P_{V^\perp}\xi_0,P_{W^\perp}\eta_0)/(q L\xi_0)$.
Assume $\|C_{g_0}^{-1}\|,|L\xi_0|^{-1},|\beta^0|\le R^{o(1)}$,
$|\beta(g)-\beta^0|\lesssim T$ and
$|\xi(g)-\xi_0|\le R^{o(1)}T$ on the selected sections.
The last estimate follows by normalizing
$C_g^{-1}(q\beta(g),1)$ with a consistent sign. Define
\begin{equation}\label{eq:normal-transversality}
 \mathsf Q=\big[q^{-1}(P_{V^\perp},P_{W^\perp}g_0^{-1})-\beta^0 L\big]
       \big|_{\xi_0^\perp}:\xi_0^\perp\longrightarrow V^\perp\times W^\perp,
 \qquad \|\mathsf Q^{-1}\|\le R^{o(1)}q .
\end{equation}
The inverse is $a\mapsto P_{\xi_0^\perp}C_{g_0}^{-1}(q a,0)$,
since the bracket annihilates $\xi_0$.
The estimates remain valid if the bounds on the coordinates
and the mesh sizes are enlarged by factors $R^{o(1)}$. Indeed,
we may rescale them, and the number of additional cubes needed
in each covering is at most $R^{o(1)}$.

For any slope $\beta$ let
\[
 D_\beta(x,y)=A(x,y)-\beta Lx .
\]
We now use $D_{\beta(g)}$ as the intercept of the line.
Suppose that $T_{g_0}(x,y)=z^0+O(T)$ and $D_{\beta^0}(x,y)=b^1+O(T)$.
These conditions force $x_\perp=b^0+O(R^{o(1)}T)$ since
$\mathsf Q x_\perp=D_{\beta^0}(x,y)+(0,P_{W^\perp}g_0^{-1}T_{g_0}(x,y))/q$
and $\|\mathsf Q^{-1}\|\le R^{o(1)}q$.
Now set
\[
 w=(D_{\beta^0}(x,y)-b^1)/T,\qquad
 \alpha=(L\xi_0)(\beta(g)-\beta^0)/T .
\]
Since $Lx=(L\xi_0)u_0+Lb^0+O(R^{o(1)}T)$, we have
\[
 \frac{D_{\beta(g)}(x,y)-b^1+(\beta(g)-\beta^0)Lb^0}{T}
 =w-\alpha u_0+O(R^{o(1)}T).
\]
In particular, the error is independent of $q$. The other
coordinates $\ell,v-\tau u_0$ are unchanged.

Let $B:\xi_0^\perp\to V^\perp\times W^\perp$ be the matrix from Lemma~\ref{lem:multi-affine} and set
\begin{equation}\label{eq:two-matrices}
 M_x=\big[(P_{V^\perp}/q,0)-\beta^0 L\big]|_{\xi_0^\perp}-B,\qquad
 M_y=(0,P_{W^\perp}g_0^{-1}/q)|_{\xi_0^\perp}+B .
\end{equation}
Then $M_x+M_y=\mathsf Q$ and $\|M_x\|+\|M_y\|\le R^{o(1)}/q$.
In place of \eqref{eq:cell-graph} one has
\begin{equation}\label{eq:normal-graph}
 M_x X_\perp+M_y(g_0Y)_\perp
       =c_I+O(R^{o(1)}\rho),\qquad
 \xi_0\cdot(X-g_0Y)+c^0\in I .
\end{equation}
Indeed, the longitudinal terms left in $D_{\beta^0}(X,Y)$ are
$-(0,\beta_y^0)(L\xi_0)\xi_0\cdot(X-g_0Y)$, constant up to
$O(R^{o(1)}\rho)$ on each $I$. These terms are absorbed in
$c_I$. After the change of coordinates the linear parts of the
approximations to $\xi,\eta$ are
\begin{equation}\label{eq:physical-derivatives}
 J_\xi=\mathsf Q^{-1}M_yL_0,\qquad
 J_\eta=-g_0^{-1}\mathsf Q^{-1}M_x L_0 .
\end{equation}
To verify these formulas, set $b=P_{\xi_0^\perp}(\xi(g)-\xi_0)$.
The unit length of $\xi(g)$ and the expansion of $g^{-1}$ give
\[
 \xi(g)-\xi_0=b+O(R^{o(1)}T^2),\qquad
 \eta(g)-\eta_0=g_0^{-1}(b-L_0\Delta\zeta)+O(R^{o(1)}T^2).
\]
Subtract the two identities defining the slopes after multiplying
by $L\xi(g)$ and $L\xi_0$, respectively. Replacing $L\xi(g)$ by
$L\xi_0$ in the factor multiplying $\beta(g)-\beta^0$ costs
$O(R^{o(1)}T^2)$. Thus,
\begin{align*}
 \mathsf Q b
 &=T\alpha+(0,P_{W^\perp}g_0^{-1}L_0\Delta\zeta)/q
      +O(R^{o(1)}T^2/q)\\
 &=T a_0+M_yL_0\Delta\zeta+O\bigl(R^{o(1)}(T\rho+T^2/q)\bigr),
\end{align*}
where the second line uses \eqref{eq:multi-affine}.
By \eqref{eq:normal-transversality},
\begin{align*}
 b&=T \mathsf Q^{-1}a_0+\mathsf Q^{-1}M_yL_0\Delta\zeta
       +O\bigl(R^{o(1)}(q T\rho+T^2)\bigr)\\
  &=T \mathsf Q^{-1}a_0+\mathsf Q^{-1}M_yL_0\Delta\zeta+O(R^{o(1)}T\rho).
\end{align*}
Here $T\le\rho$ and $q\le1$, so the estimate also holds
when $q\ll T$. Subtracting $L_0\Delta\zeta$ and using $M_x+M_y=\mathsf Q$
gives the formula for $J_\eta$.

For the particular transverse coordinate $x_\perp$ of
Subsection~\ref{subsec:coherence}, the corresponding maps are
$\mathsf Q=\operatorname{Id}$, $M_x=\operatorname{Id}-B$ and $M_y=B$,
as in \eqref{eq:cell-graph}. For the general normal coordinates
we use \eqref{eq:normal-transversality} and \eqref{eq:two-matrices}
also at $q=1$.

The projection estimate following \eqref{eq:cell-graph} also holds
for \eqref{eq:normal-graph}. In fact, for fixed $X,I$ and two
admissible points $Y,Y'$ let $b=Y-Y'$ and $b_0=(g_0 b)_\perp$.
Then $|M_y b_0|\le R^{o(1)}\rho$, so that
\[
 \mathsf Q^{-1}M_x b_0=b_0+O(R^{o(1)}q\rho).
\]
The range of $J_\eta$ in \eqref{eq:physical-derivatives} lies in
$g_0^{-1}\xi_0^\perp$. Hence, only $b_0$ enters the scalar
product giving $J_\eta^{\mathsf T}b$. As before,
$|J_\eta^{\mathsf T} b|\gtrsim |b|$ outside a ball of radius
$R^{o(1)}\rho$. An error $O(R^{o(1)}\rho)$ in the linear part,
as allowed by Lemma~\ref{lem:coherence}, preserves this bound.
The argument for $J_\xi$ is the same.

We use these bounds to show that the two points are close to a
pair of affine planes. We shall determine their dimensions by
counting the possible values of each point when the other is
fixed.

\Needspace{5\baselineskip}
\begin{lemma}\label{lem:normal-planes}
Suppose that the probabilities $\mu_P,\nu_Q$ on the rescaled
cells have ball masses at radius $\rho$ bounded by
$R^{o(1)}\rho^{a_x}$ and $R^{o(1)}\rho^{a_y}$ respectively,
where $a_x+a_y\ge n+\gamma$ and $\gamma>0$. Assume
\eqref{eq:normal-graph} holds on a large part of their product
for one rotation. For each $j=x,y$ with $a_j\ge1+\gamma/2$,
assume the corresponding pointwise bound following
\eqref{eq:graph-test} on this event.
Fix $0<\theta_*<\min(1/4,\gamma/(8m))$. Then there are linear
spaces $V',W'$ of dimensions adding to $n+1$, containing
$\xi_0,\eta_0$ respectively, and translates whose
$R^{o(1)}q\rho^{\theta_*}$-neighbourhoods have large
$\mu_P,\nu_Q$-mass respectively. Both neighbourhoods can be
chosen to contain the corresponding inputs simultaneously on
a large part of the same event. On the selected sections
\[
 \operatorname{dist}(\xi(g),V')+
 \operatorname{dist}(\eta(g),W')
       \le R^{o(1)}q T .
\]
In the normal coordinates, if $q\le R^{-c}$ for fixed $c>0$, then
$V',W'$ have the same dimensions as $V,W$ and differ from them in projection
norm by at most $R^{o(1)}q$.
\end{lemma}

\begin{proof}
For $j=x,y$ let $\widetilde M_j$ retain the singular values of
$M_j$ at least $\rho^{\theta_*}$, and let $k_j$ be its rank.
Since $\mathsf Q$ has smallest singular value at least
$R^{-o(1)}/q$, the sum
$\widetilde M_x+\widetilde M_y$ is invertible with inverse
of norm at most $R^{o(1)}q$. In particular, $k_x+k_y\ge m$.

At fixed $Y,I$ the admissible $X$ occupy at most
$R^{o(1)}\rho^{-(m-k_x)-\theta_* k_x}$ balls of radius $\rho$.
Indeed, the longitudinal component has range $O(\rho)$ and the
$k_x$ large right singular directions have ranges at most
$R^{o(1)}\rho^{1-\theta_*}$. Summing over at most $C/\rho$
intervals and using the ball bound gives
\[
 a_x\le n-k_x+\theta_* k_x+o(1),\qquad
 a_y\le n-k_y+\theta_* k_y+o(1)
\]
by symmetry. Adding the bounds yields
\[
 (1-\theta_*)(k_x+k_y)\le n-\gamma+o(1).
\]
Since $n\theta_*<\gamma$, the integer $k_x+k_y$ must equal $m$.
Also, $a_y\ge k_x(1-\theta_*)+\gamma-o(1)\ge k_x+\gamma/2$,
and likewise $a_x\ge k_y+\gamma/2$.

The image spaces of $\widetilde M_x,\widetilde M_y$ are now
complementary. The projection $\mathsf P_x$ onto the former along
the latter has norm at most $R^{o(1)}$ because
\[
 \mathsf P_x=\widetilde M_x(\widetilde M_x+\widetilde M_y)^{-1}.
\]
Moreover, all positive singular values of $\widetilde M_x$
are at least $R^{-o(1)}/q$. Indeed, restricting
$(\widetilde M_x+\widetilde M_y)^{-1}$ to the first image
space gives a right inverse for $\widetilde M_x$ onto its
image. The same argument applies to $\widetilde M_y$.
Projecting \eqref{eq:normal-graph} by $\mathsf P_x$ yields
\[
 |\widetilde M_x X_\perp-\mathsf P_x c_I|
                   \le R^{o(1)}\rho^{\theta_*} .
\]
Thus, for each $I$ the possible $X$ lie near one translate of
$V'=\R\xi_0\oplus\ker\widetilde M_x$ within
$R^{o(1)}q\rho^{\theta_*}$. When $k_x>0$ we have
$a_y\ge1+\gamma/2$, so for fixed $X,I$ the section in $Y$
has probability at most $R^{o(1)}\rho$ by the projection
test. Denote the above neighbourhood by $U_I$. If $\mathcal B$
is the event in the hypothesis, then
\[
 R^{-o(1)}\le(\mu_P\otimes\nu_Q)(\mathcal B)
 \le R^{o(1)}\rho\sum_I\mu_P(U_I)
 \lesssim R^{o(1)}\max_I\mu_P(U_I).
\]
Thus, some translate has a neighbourhood of large mass. For $k_x=0$ we have $V'=\R^n$.
The same reasoning applies to
$W'=g_0^{-1}(\R\xi_0\oplus\ker\widetilde M_y)$.
These two spaces have dimension sum $2n-k_x-k_y=n+1$.
For the simultaneous assertion discard $I$ for which either
corresponding neighbourhood has mass below $R^{-c}$.
The same projection test bounds their total contribution by
$R^{-c+o(1)}$ for every fixed $c>0$. Among remaining
neighbourhoods of each parallel family take a maximal disjoint
subfamily. With $c$ tending to zero sufficiently slowly there
are only $R^{o(1)}$ members, and tripling the widths covers
every remaining neighbourhood. Thus, one pair of enlarged
neighbourhoods contains both points on a large part of the event.

Finally, $|M_x\xi(g)_\perp|\le R^{o(1)}T$ in the normal coordinates,
since
\[
 P_{V^\perp}\xi(g)_\perp/q
  =(L\xi(g))\beta_x(g)-(\xi_0\cdot\xi(g))(L\xi_0)\beta_x^0
  =O(R^{o(1)}T).
\]
Similarly, since
$g_0^{-1}(g_0\eta(g))_\perp=\eta(g)-(\eta_0\cdot\eta(g))\eta_0$,
the identity for $\beta_y(g)$ gives
$|M_y(g_0\eta(g))_\perp|\le R^{o(1)}T$.
These bounds in the coordinates of \eqref{eq:cell-graph} follow directly from
$\|B\|\le R^{o(1)}$. The lower singular value bounds give
the required distances. Formula \eqref{eq:two-matrices} and
$|P_{V^\perp}\xi_0|\le R^{o(1)}q$ give
$\|P_{V^\perp}|_{V'}\|\le R^{o(1)}q$, and similarly for
$W'$. For $q\le R^{-c}$ these bounds imply
$\dim V'\le\dim V$ and $\dim W'\le\dim W$. Since both sums are
$n+1$, the corresponding dimensions are equal. Hence,
$\|P_{V'}-P_V\|=\|P_{V^\perp}|_{V'}\|$, and the analogous
identity holds for $W',W$. This proves the lemma.
\end{proof}

\section{Affine planes associated with individual cubes}\label{sec:local-planes}

The lines in Section~\ref{sec:hd-analytic} depend on the rotation
and on the cube containing the projected point. We shall show that
many of these lines have directions close to planes that can be
chosen independently of the rotation. We associate one plane
with each cube of the first measure and one with each cube of the
second. Neither choice depends on the cube of the other measure.

\subsection{The line incidences and the choice of planes}\label{subsec:incidence}

In this section and the next let $\Pi=\mu\otimes\nu$, where
$\mu,\nu$ are probabilities in a fixed ball satisfying
\eqref{eq:mass-count}. We use the contacts and the integers $k,l$
of Subsection~\ref{subsec:contacts}. Take
$V,W,L,G$ as in Section~\ref{sec:hd-analytic}, with
$\dim V=k$, $\dim W=l$ and $\|C_g^{-1}\|\le R^{o(1)}$ for $g\in G$.
We assume that $q=1$ or $R^{-1/2}\le q\le R^{-c_0}$ for some fixed
$c_0>0$, and that
\[
 |P_{V^\perp}x|+|P_{W^\perp}y|\le qR^{o(1)}
 \quad\text{on the support of }\Pi .
\]
The restriction $qh\ge\sqrt{\delta}$ was needed for the Fourier
estimate. The present argument applies in the whole range above.

For $\beta\in V^\perp\oplus W^\perp$ recall the formula for $D_\beta$ and let $e_g(\beta)$ be the unit vector in the direction of $v_g(\beta)$,
\[
 D_\beta(x,y)=A(x,y)-\beta Lx,\qquad
 e_g(\beta)=\frac{v_g(\beta)}{|v_g(\beta)|}.
\]
Since $Lv_g(\beta)=1$ and $L$ has norm one,
$1\le |v_g(\beta)|\le R^{o(1)}$ for $|\beta|\le R^{o(1)}$.
The formula for $v_g$ gives
\[
 |Le_g(\beta)|^{-1}\le R^{o(1)},\qquad
 |e_g(\beta)-e_g(\beta')|
 \le 2q\|C_g^{-1}\|\,|\beta-\beta'|.
\]

We use the following \emph{incidence hypothesis}. For each $g\in G$
and each cube of side $h$ containing $T_g(x,y)$, we are given at most
$R^{o(1)}$ pairs $(\beta,b)$ with $|\beta|\le R^{o(1)}$. On a set of
$dg\,d\Pi$-measure at least $R^{-o(1)}$ a chosen pair satisfies
\begin{equation}\label{eq:inc0}
      |D_\beta(x,y)-b|\le hR^{o(1)} .
\end{equation}

We keep the chosen pair, including any further condition on it.
In particular, this preserves the restriction on the slopes in
Lemma~\ref{lem:hd-exclusion}. We may keep just one pair per cube
and rotation by choosing the one for which the corresponding part
of the event has largest measure. This costs a factor of at most
$R^{o(1)}$. Enlarging the cubes by a factor $R^{o(1)}$ also gives
a list of at most $R^{o(1)}$ pairs for each original cube.

\Needspace{5\baselineskip}
\begin{lemma}\label{lem:assign}
For every fixed $0<c<H/10$ there are a contact $p\in(0,c)$
satisfying \eqref{eq:growth} and a number $0<b_*<p$ with the
following property. Under the incidence hypothesis one can choose
an affine $k$-plane for each cube $P$ of side $R^{-p}$ in the
first factor and an affine $l$-plane for each such cube $Q$ in the
second factor. These choices are independent of $g$. Denote the
direction spaces by $V_P,W_Q$. On a large subset of the incidence
event the points $x\in P,y\in Q$ are within $qR^{-p-b_*}$ of
their respective planes and
\begin{equation}\label{eq:assigned}
 \operatorname{dist}(e_g(\beta),V_P)+
 \operatorname{dist}(g^{-1}e_g(\beta),W_Q)\le qR^{-b_*}.
\end{equation}
These directions are within $qR^{o(1)}$ of $V,W$ respectively
in projection norm. The contributing cubes are typical at $p$.
One can also require $p+j$ to be a contact for some fixed
$0<j<b_*/2$ with $j<b_0$ in \eqref{eq:growth}.
\end{lemma}

\subsection{Recovery of the line at coarser scales}\label{sec:recovery}

The factor $1/q$ in $A(x,y)$ allows this coordinate to vary by much
more than the side length of the cube containing $(x,y)$. We first
show that a short list of values suffices at each of finitely many
coarser scales.

Fix a finite set of contact depths $0<v<H/5$. On a common large
subset of the given event we have the following two properties at
each such depth, with $d=R^{-v}$.
\begin{enumerate}[label=(\roman*)]
\item The product cube containing $(x,y)$ at depth $v$ determines
a list of at most $R^{o(1)}$ cubes of side $d$ containing all
possible values of $A(x,y)$.
\item The rotation $g$ and the cube $[T_g(x,y)]_v$ determine at most
$R^{o(1)}$ possible values of $(\beta,b)$ to accuracy $d$.
\end{enumerate}
The chosen pair in \eqref{eq:inc0} retains all its additional
constraints.

To prove (i), let $\mathcal P$ be a typical product cube at depth
$v$. For fixed $g$ the cube of side $h$ containing $T_g(x,y)$
determines the chosen entry. Since $Lx$ varies by at most $Cd$
on $\mathcal P$, \eqref{eq:inc0} confines $A$ to a ball of radius
$dR^{o(1)}$. Use a product grid in $V^\perp\oplus W^\perp$.
For each grid cube $J$ of side $d$, the set
$\mathcal P\cap\{A\in J\}$ is a product. The estimate for product
labels in Subsection~\ref{subsec:label} at relative scale $h/d$
therefore allows us to retain only $J$ with
\[
 \Pi(\mathcal P\cap\{A\in J\})\ge R^{-o(1)}\Pi(\mathcal P).
\]
Here we sum the exceptional masses with weights $\Pi(\mathcal P)$.
Since the sets on the left are disjoint, this proves (i).

To prove (ii), impose \eqref{eq:fullcell} and \eqref{eq:restrictedcell}
at depth zero and resolution $d$. Also impose \eqref{eq:fullcell}
in each typical $\mathcal P$ at relative resolution $h/d$. Fix $g$
and a cube $B$ of side $d$ in the image. Round $(\beta,b)$ to
a mesh of step $d$. For each rounded pair consider the union of
the entire sets $\mathcal P\cap\{A\in J\}$ contributing to this
pair in $B$. We require positive measure of the contributing
section, which discards only a null set. Throughout the union the
image lies within $O(d)$ of $B$ and \eqref{eq:inc0} holds with
error $dR^{o(1)}$ for the rounded pair. 

For fixed $e>0$ the rounded pairs for which this union has mass below
$d^nR^{-e}$ contribute negligibly. To see this, fix a cube of
side $h$ in $B$. Its chosen pair is fixed, and by (i) the sum of
$\Pi(\mathcal P)$ over the contributing product cubes is at most
$d^nR^{-e+o(1)}$. The contribution from each $\mathcal P$ is at
most $\Pi(\mathcal P)(h/d)^nR^{o(1)}$ by the conditional estimate.
Summing over all the fine image cubes gives at most
\[
 O(h^{-n})(h/d)^n d^n R^{o(1)-e}=R^{-e+o(1)} .
\]
A translated grid changes this count by a bounded factor.
Letting $e$ decrease to zero sufficiently slowly, we can require
that each such union has mass at least $d^nR^{-o(1)}$.
Suppose two such unions meet. Subtracting the line equations gives
\[
 |(\beta-\beta')Lx+b-b'|\le dR^{o(1)} .
\]
If $|\beta-\beta'|\ge dR^e$, then $Lx$ varies by at most
$R^{-e+o(1)}$ in the intersection. The same holds for $A$ and,
by \eqref{eq:hd-source-inversion}, for $x$. Thus, for $0<e<v/2$,
\eqref{eq:restrictedcell} bounds the common mass by
$d^nR^{-d_0e+o(1)}$. For the centre of this estimate use a retained
point of one of the intersecting product sets. Its first coordinate
is within $O(d)$ of a point of the intersection. The same estimate
holds if the distance between the rounded pairs is at least
$dR^{2e}$, since $Lx$ is bounded.

We use the following consequence of the Cauchy--Schwarz inequality.
Let $\mathcal F$ be a finite family of sets in a probability
space. Suppose that each has measure at least $b_1>0$ and that
their pairwise intersections have measure at most $b_1^2/2$.
For the sum $f$ of their indicator functions we have
\[
 |\mathcal F|^2 b_1^2\le \left(\int f\right)^2\le \int f^2
 \le |\mathcal F|+|\mathcal F|^2 b_1^2/2 .
\]
Hence,
\begin{equation}\label{eq:family-count}
                       |\mathcal F|\le 2/b_1^2 .
\end{equation}
By \eqref{eq:fullcell} the total mass
available in the enlarged cube is at most $d^nR^{o(1)}$.
After normalization the bound just proved gives at most
$R^{o(1)}$ members in a maximal $dR^{2e}$-separated family.
At most $R^{O_n(e)}$ mesh points suffice near each member.
Since $e$ is arbitrary, (ii) follows. Repeating the argument for
the finitely many depths gives the two assertions simultaneously.

\subsection{Choice of planes independently of the rotation}\label{subsec:assignment-proof}

\begin{proof}[Proof of Lemma~\ref{lem:assign}]

We first use the lists obtained in Subsection~\ref{sec:recovery}
to verify the hypotheses of Lemma~\ref{lem:multi-affine} at
several scales. Lemmas~\ref{lem:coherence} and~\ref{lem:normal-planes}
then give a pair of affine planes which may depend on the rotation.
Finally, we show that a short list of planes suffices in each
cube. We can then choose one plane from each list independently
of the rotation.

Let $D_0=d_0/2$ with $d_0$ as in \eqref{eq:restrictedcell}.
Choose $0<a<1$ as in Lemma~\ref{lem:multi-affine}. For the
singular value cutoff in Lemma~\ref{lem:normal-planes} take
\[
 0<\theta_*<\min\{1/4,\gamma/(8(n-1)),\epsilon_0/(4(n-1))\}.
\]
We first find scales at which both the mass estimates and the
recovery argument apply.
Choose $\mathcal C\subset(0,c)$ as in \eqref{eq:growth} and a
contact $v_*>0$ with $|\mathcal C\cap(v_*,1)|>0$.
For each $0<i\le i_*$ with $i_*>0$ sufficiently small we can
choose $v_0>v_*$ with
\begin{equation}\label{eq:pattern}
 v_0,\quad v_0+i,\quad v_0+5i/4,\quad v_0+i+ai/4\quad\text{in }\mathcal C .
\end{equation}
In fact, by continuity of translations in measure,
\[
 \left|\bigcap_{u'\in\{0,i,5i/4,i+ai/4\}}
      ((\mathcal C\cap(v_*,1))-u')\right|
 \longrightarrow |\mathcal C\cap(v_*,1)|>0
 \quad\text{as }i\downarrow0 .
\]

Choose $i_*$ so small that $3i_*<\min(v_*,b_0)$ and the set
$\mathcal C_*$ of all $v_0>v_*$ satisfying \eqref{eq:pattern}
at $i=i_*$ has positive measure. Set $b_*=\theta_* a i_*/32$.
By continuity of translations in measure, we can fix
$0<j<\min\{b_*/2,b_0\}$ such that
\[
 |\mathcal C_*\cap(\mathcal C_*-j)|>0 .
\]
Choose $v_0$ in this intersection and set $p=v_0+i_*$. Then
$p,p+j\in\mathcal C$. These choices precede any restriction of
the event and are independent of the planes and of $R$.
Fix typical cells at $p$ once and for all by \eqref{eq:local},
with an omission parameter tending to zero sufficiently slowly to
retain at least half the given event. Write $\mathcal A_0$ for
this retained event. All subsequent arguments can be run on any
large subevent of $\mathcal A_0$. In particular, the full conditional
probabilities in the fixed $p$-cells remain the same throughout.

Use the chains of Lemma~\ref{lem:coherence}, for example
$i_j^{(\iota)}=i_*(1+a/8)^{j-\iota}$ for $0\le j\le\iota$ and
$\iota=1,2,\ldots$. Choose $v_0$ in \eqref{eq:pattern} once for
each distinct depth in these chains, keeping the same choice
at $i_*$ throughout. For any fixed
number of initial chains impose recovery and typicality at all
the corresponding depths and at $v_*$, with negligible relative
loss. This can be done with one common event for a number of
initial chains tending to infinity sufficiently slowly. Thus,
each fixed chain is available eventually, before selecting the
slope function or conditioning on a parent cell. At $v_*$, for
each fixed rotation the points in a
source cell pair $P_0$ project into boundedly many $R^{-v_*}$-cubes.
Thus, on a large event we may impose
\begin{equation}\label{eq:selector}
          \beta=\beta_*(g)+O(R^{-v_*+o(1)})
\end{equation}
with one measurable selector for each $P_0$, by maximizing the
corresponding mass in the recovered list for each $g,P_0$.
Work along any sequence of parents $P_0$ with large conditional
event mass. For each fixed chain the typicality bounds and
recovered lists used below are uniform on the retained cells
of that chain. The ambient source measure in $P_0$ is the
original normalized product there, independent of $g$.
We take a fixed smooth chart for the
rotation and use nested dyadic chart cubes. Finitely many compact
parts inside such charts cover the group. The ambient parameter
measure can be taken to be Lebesgue measure on a slightly larger
coordinate box, by comparability of densities.

For one depth $i$ take $v_0$ from \eqref{eq:pattern} and set
\[
         T=R^{-i},\qquad r=T^{1/4},\qquad \rho=r^a .
\]
Inside a typical $v_0$-cell pair use unit coordinates, still denoted
by $x,y$, with the same axes. By (i) we may keep just one
cube of side $R^{-v_0}$ for $A$ in each product cube, maximizing
over the list after integrating in $g$. This choice is independent
of $g$. Subtracting a constant makes the rescaled $A$ bounded
on this part of the source. At each of the relative resolutions
\begin{equation}\label{eq:three}
                 d=T,\quad Tr,\quad T\rho ,
\end{equation}
the image cube and $g$ determine $D_{\beta_*(g)}$ to accuracy
$dR^{o(1)}$ up to a list of length $R^{o(1)}$. In fact, writing the
original pair as $(x^0,y^0)+R^{-v_0}(x,y)$, we have
\[
 D_\beta((x^0,y^0)+R^{-v_0}(x,y))-b
 =R^{-v_0}\bigl(D_\beta(x,y)-R^{v_0}(b-D_\beta(x^0,y^0))\bigr).
\]
By (ii) we recover $\beta,b$ to accuracy $R^{-v_0}dR^{o(1)}$,
which suffices to compute the new offset since $Lx^0$ is bounded.
Only after subtracting this offset do we replace $\beta$ by
$\beta_*(g)$. In the unit cube the error is at most $R^{-v_*+o(1)}$,
which is $o(d)$ by $3i_*<v_*$. The fixed centring constant translates
the list, and a translated grid costs only a bounded factor.

We now compare nearby rotations on any large subset of the
event, keeping the same function $\beta_*$. At $g$ impose \eqref{eq:fullcell} at
\eqref{eq:three} in the $v_0$-cell probabilities. Choose $g_0$
independently and uniformly in the same chart cube of side $T$
as $g$, conditionally on that cube. At $g_0$ impose both
\eqref{eq:fullcell} and \eqref{eq:restrictedcell} at all three
resolutions. To justify these tests, start from the product of the
source measure in $P_0$ and normalized Lebesgue measure in the chart
box, using whole dyadic chart cubes. The box may be enlarged by a
fixed amount inside the chart to accommodate boundary cubes.
Replacing $g$ by a uniform point in its cube preserves this
parameter measure. Both rotation marginals therefore have bounded
density with respect to Haar measure and are independent of the
source before restriction. For each typical $v_0$-cell pair the
exceptional mass for either marginal is at most $R^{-c_2}$
for some $c_2>0$ depending on the fixed error exponent. Sum with the original cell weights in
$P_0$ and choose the exponent so that the loss is negligible
relative to the current large event. Only then condition on the
chart cube and the frozen rotation. Proximity to a surviving $g$
ensures the inverse bound at $g_0$.

Consider a chart cube, a $v_0$-cell pair and a frozen $g_0$ for which
the conditional event in $(g,x,y)$ is large. Such triples have
large measure. Source mass in the following argument refers to the
full conditional product in the $v_0$-cell pair. Retain rotations with
large source sections. For each such $g$, partition the source by
$T$-cubes of $T_{g_0}(x,y)$. In each such cube there are at most
$R^{o(1)}$ possible offsets for the slope $\beta_*(g)$, since
$|T_g(x,y)-T_{g_0}(x,y)|\lesssim T$ and \eqref{eq:three} holds. Thus, two
source sections whose slopes differ by at least $TR^e$, $0<e<i/4$,
overlap in mass at most $R^{-d_0e+o(1)}$. Subtraction confines
$Lx$, then $A$, and hence $x$ by inversion at $g_0$, to within
$R^{-e+o(1)}$ per pair of offsets in each frozen output cube.
By \eqref{eq:restrictedcell} at $g_0$ the sum of the common masses
over all image cubes is at most
\[
 O(T^{-n})R^{o(1)}T^n(R^{-e})^{d_0}=R^{-d_0e+o(1)}.
\]
By the Cauchy--Schwarz argument in Subsection~\ref{sec:recovery}
the slopes lie in at most $R^{o(1)}$ cubes of side $T$.
Keep one such cube with centre $\beta^0$ and large joint mass.
There are $O(T^{-n})$ image cubes for $T_{g_0}$. One of them,
with centre $z^0$, therefore contains joint mass at least
$T^nR^{-o(1)}$ after averaging over the rotations in the chart cube.

For each cube $J$ of side $T$ in the offset space, let $m_J$ be
the source mass in the chosen image cube with $D_{\beta^0}\in J$.
Here we impose only the earlier restriction on $A$ and the tests
at $g_0$. Thus, $m_J$ is independent of $g$, and
$\sum_J m_J\le T^nR^{o(1)}$ by \eqref{eq:fullcell} at $g_0$.

For each remaining $g$ let $\mathcal J_g$ consist of the cubes $J$
met by $D_{\beta^0}$ on the section of the event in this image cube.
Since $|T_g(x,y)-T_{g_0}(x,y)|\lesssim T$, the section meets
only boundedly many image cubes of side $T$ at $g$. Moreover,
\[
 |D_{\beta^0}(x,y)-D_{\beta_*(g)}(x,y)|
 =|\beta^0-\beta_*(g)|\,|Lx|\lesssim T .
\]
Hence, \eqref{eq:three} at $d=T$ gives $|\mathcal J_g|\le R^{o(1)}$.
For each fixed $e>0$ we obtain
\[
 \sum_{\substack{J\in\mathcal J_g\\m_J<T^nR^{-e}}}m_J
 \le |\mathcal J_g|\,T^nR^{-e}\le T^nR^{-e+o(1)}.
\]
This bound persists after averaging over $g$ with normalized
measure. On the other hand,
\[
 |\{J:m_J\ge T^nR^{-e}\}|
 \le T^{-n}R^e\sum_Jm_J\le R^{e+o(1)} .
\]
Let $e$ tend to zero so slowly that the discarded mass is
negligible compared with the joint mass in the image cube.
Of the remaining $R^{o(1)}$ cubes, one with centre $b^1$ then
accounts for joint mass at least $T^nR^{-o(1)}$.

Let $\Lambda$ be the normalized restriction of the source to
these two cubes, the earlier cube for $A$ and the conditions at
$g_0$. The mass before normalization lies between $T^nR^{-o(1)}$
and $T^nR^{o(1)}$. This restriction is independent of $g$.
Let $\Gamma$ be normalized Lebesgue measure on the remaining set
of rotations in chart coordinates. Its relative volume is at
least $R^{-o(1)}$. The event has large $\Gamma\otimes\Lambda$-mass.

We verify the hypotheses of Lemma~\ref{lem:multi-affine} for
these probabilities. Use the coordinates of
\eqref{eq:normal-transversality} with
$\xi_0=e_{g_0}(\beta^0)$, $\xi(g)=e_g(\beta_*(g))$,
$\eta(g)=g^{-1}\xi(g)$. The difference $|\xi(g)-\xi_0|$
is at most $TR^{o(1)}$ by the inverse formula, and the difference
in slopes is $O(T)$. Thus, the coordinates $\ell,u_0,v,w$ are
bounded up to the factors $R^{o(1)}$ allowed in
Subsection~\ref{subsec:scaled-graph}. The bounded right inverse of
$L_0$ gives density at most $R^{o(1)}$ for $\tau$.

For $s'=r,\rho$, specifying $\ell$ in an $s'$-interval and $(u_0,v)$
in a ball of radius $b'\ge s'$ confines the frozen output to a
box with one side $O(Ts')$ and the other $n-1$ sides $O(Tb')$.
It confines $x$ to an $O(b')$-ball since $x_\perp$ varies by
$TR^{o(1)}$. Cover the box with $O((b'/s')^{n-1})$ balls of
radius $O(Ts')$. By \eqref{eq:restrictedcell} at the frozen
rotation, after normalization the mass is at most
\[
 R^{o(1)}T^{-n}(b'/s')^{n-1}(Ts')^n (b')^{d_0}
       \le R^{o(1)}s'(b')^{n-1+D_0},\qquad b'\le1 .
\]

For the second hypothesis fix $g$ and let $p_g=(\tau(g),\alpha(g))$.
We keep $g$ as an auxiliary parameter, so the counts below apply
to its own section of the event. Let $s'=r$ or $\rho$. Specifying
$(\ell,V_{p_g})=(\ell,v-\tau u_0)$ to accuracy $s'$ confines
$T_g(x,y)$ to a ball of radius $Ts'R^{o(1)}$. This ball meets
at most $R^{o(1)}$ image cubes of side $Ts'$. By \eqref{eq:fullcell}
the normalized mass of the section in each $(\ell,V_{p_g})$-cell
is at most
\[
 R^{o(1)}T^{-n}(Ts')^n=R^{o(1)}(s')^n.
\]

To count the cells, observe that the $n$ coordinates of
$(\ell,V_{p_g})$ are bounded by $R^{o(1)}$. Thus, they meet at
most $R^{o(1)}(s')^{-n}$ cells of side $s'$. For each such cell,
apply \eqref{eq:three} at $d=Ts'$ in each of the image cubes
just counted. This gives at most $R^{o(1)}$ possible values of
$D_{\beta_*(g)}$ to accuracy $Ts'R^{o(1)}$. By
Subsection~\ref{subsec:scaled-graph},
\[
 W_{p_g}=w-\alpha u_0
 =\frac{D_{\beta_*(g)}(x,y)-b^1+(\beta_*(g)-\beta^0)Lb^0}{T}
   +O(TR^{o(1)}).
\]
Since $TR^{o(1)}=o(s')$, each value allows at most $R^{o(1)}$
cubes for $W_{p_g}$, including neighbouring cubes due to the errors.
Multiplying the two counts gives at most $R^{o(1)}(s')^{-n}$
cells for $(\ell,V_{p_g},W_{p_g})$. This verifies both hypotheses of
Lemma~\ref{lem:multi-affine}.

We obtain both relations in \eqref{eq:multi-affine} on a large
fraction of this normalized event. By \eqref{eq:physical-derivatives}
the first gives affine approximations to the two directions
$\xi,\eta$ with error $R^{o(1)}T\rho$ and linear parts of norm at most $R^{o(1)}$,
on a set of rotations of large relative volume in this chart cube.
In the notation of \eqref{eq:coh-x} and \eqref{eq:coh-y} the
coefficients are
\[
 a_{\rm phys}=\mathsf Q^{-1}a_0,\qquad
 B_{\rm phys}=\mathsf Q^{-1}M_y,\qquad
 B_{\rm phys}-\operatorname{Id}=-\mathsf Q^{-1}M_x .
\]
The second gives \eqref{eq:normal-graph} on the retained source
points in each contributing pair of $T$-cells.

For the affine estimates we can return to the whole section at
each rotation. This avoids a loss of $T^n$ in choosing the image
cube for $g_0$. In a chart cube $C$ let
$f_C(g)$ be the mass of the current section in $P_0$ at $g$, including
the tests above and averaging over the uniform choice of $g_0\in C$.
Set $F_R(C)=|C|^{-1}\int_C f_C(g(\zeta))\,d\zeta$,
where $|C|$ denotes Lebesgue measure in the chart.
The average of $F_R(C)$ weighted by cube volume is large.

Along any sequence with $F_R(C)\ge R^{-o(1)}$, first discard rotations
where $f_C(g)<F_R(C)/2$. This keeps at least half the mass.
Averaging gives a $v_0$-cell pair and $g_0$ for which the conditional
event is large. The preceding comparison supplies an affine pair
on a set of remaining rotations of relative volume at least $R^{-o(1)}$
in $C$. The estimates for $\xi,\eta$ depend only on $g$ and the
selector fixed in $P_0$. Hence, each of these rotations contributes its
entire mass $f_C(g)\ge F_R(C)/2$ to the affine constraints.

For fixed $\zeta>0$, take a finite net of affine pairs of the form
\eqref{eq:coh-x}--\eqref{eq:coh-y} with values at the cube centre
and linear parts bounded by $R^\zeta$. Use mesh $T\rho$ in the
values at the centre and $\rho$ in the linear parts, so that rounding
costs $O(T\rho)$ on $C$. Let $G_R(C)$ be the largest normalized
integral of $f_C$ over rotations satisfying one such pair to accuracy
$R^\zeta T\rho$. Then $G_R(C)\le F_R(C)$, and the comparison gives
a large $G_R(C)$ along every sequence above.
Lemma~\ref{lem:conditional} gives a large average of these maxima.
Let $\zeta$ decrease to zero sufficiently slowly. The chosen constraints
also retain large mass in the preceding event without the auxiliary
variable $g_0$, since averaging its tests can only decrease the
section masses. This works on every large subevent with the same
selector.

The hypotheses of Lemma~\ref{lem:coherence} now hold for the
countably many chains fixed above. In each sequence of parents
$P_0$ of large conditional mass the same selector works on every
large subset for every fixed chain. The diagonal choice in that
lemma leaves $i_*$ and the corresponding $v_0$ unchanged.
It gives a subset $G_*\subset G$ on which \eqref{eq:coh-projection}
holds, with $G_*$ in place of $G$.
At the final depth take $i=i_*$ and its prescribed $v_0$. Impose
the pointwise form of \eqref{eq:graph-test} in all typical
$p$-cells, before selecting any chart cube or frozen output.
This is done in $P_0$ by averaging over its descendant cells
with their original weights. We use it for the first input if
$k\ge2$ and the second if $l\ge2$. In these cases the respective
exponent in \eqref{eq:growth} exceeds one down to $\rho$.

So far we have used the affine approximations to control the
directions. We now repeat the comparison at $i_*$ to obtain the
affine relation between the source points on the same set on
which the projection estimates hold.
In each contributing final chart cube $C$, the new
comparison holds on a subset of $G_*\cap C$ of measure at least
$R^{-o(1)}|C|$, since we restricted the event inside $G_*$.
Both affine pairs approximate the same two selectors there.
The uniqueness assertion of Lemma~\ref{lem:coherence}
bounds the differences of the linear parts in \eqref{eq:physical-derivatives} by
$R^{o(1)}\rho$. The pointwise projection tests
therefore give the section bounds following \eqref{eq:physical-derivatives}.

The full weights of all $T$-cell pairs meeting the chosen frozen
output cube on the event sum to at most $T^n R^{o(1)}$ in the
$v_0$-cell pair. Their entire projections at $g_0$ are in a fixed
enlargement of that cube, meeting a surviving point. Use
\eqref{eq:fullcell} there. The retained event after the affine
relations has weight at least $T^n R^{-o(1)}$, averaging over
rotations within the chart cube. Thus, some rotation and some
$T$-cell pair have a large fraction of their full conditional
product satisfying \eqref{eq:normal-graph} and the projection tests.
At depth $p$ the resolution $\rho$ is $R^{-\alpha_*}$ with
$\alpha_*=ai_*/4$. Thus, \eqref{eq:local} gives the exponents
\[
 a_x=\frac{A_1(p+\alpha_*)-A_1(p)}{\alpha_*},\qquad
 a_y=\frac{A_2(p+\alpha_*)-A_2(p)}{\alpha_*}.
\]
The contact inequality and \eqref{eq:growth} imply
\[
 a_x+a_y\ge n+\gamma,\qquad a_x\ge k-1+\epsilon_0,\quad
 a_y\ge l-1+\epsilon_0.
\]
Before any projection test, the rank argument in the proof of
Lemma~\ref{lem:normal-planes} gives
\[
 k-1+\epsilon_0\le n-k_x+\theta_*k_x+o(1),\quad
 l-1+\epsilon_0\le n-k_y+\theta_*k_y+o(1).
\]
Since $(n-1)\theta_*<\epsilon_0$ and $k_x+k_y=n-1$, we have
$n-k_x=k$ and $n-k_y=l$. If $k=1$, then
$a_x\le1+(n-1)\theta_*+o(1)<1+\gamma/2$. The same argument
applies to $a_y$ if $l=1$. Hence, all required projection
tests are available. Lemma~\ref{lem:normal-planes} gives two
affine planes whose neighbourhoods of width $qR^{o(1)}\rho^{\theta_*}$
in the unit cubes have large conditional mass simultaneously.
The errors in the directions are at most $qR^{o(1)}T$.
Replacing $\beta_*(g)$ by the original slope changes the directions
by at most $qR^{-v_*+o(1)}$ by \eqref{eq:selector}.

It remains to make the choices independent of the rotation.
In each typical $p$-cell \emph{mark} those affine planes of the
required dimension whose neighbourhoods have conditional mass
at least $R^{-e}$ in thickness $qR^{-4b_*}$ in unit cell coordinates,
with direction distance at most $qR^e$ from the preceding space.
Use a mesh of step $qR^{-5b_*}$ for orientation and normal offset.
Consider the part of $\mathcal A_0$ which admits such a pair
of planes, with the two points in their neighbourhoods and the
directions within $qR^{-4b_*}$. If for fixed $e>0$ the complement
in $\mathcal A_0$ were large on a subsequence, perform the entire
comparison and coherence argument on that complement. The preceding
paragraph produces a point of the complement satisfying all these
requirements, even after mesh rounding, since
$\rho^{\theta_*}=R^{-8b_*}$. This is impossible. Thus, we may
take $e\downarrow0$ sufficiently slowly while keeping a large event.
The planes marked in a cell depend
only on its original individual conditional probability.

In each unit cell we show that $R^{o(1)}$ planes suffice to
approximate the marked planes to accuracy
$qR^{-2b_*}$ in direction and normal offset.
To see this, apply Lemma~\ref{lem:plane-overlap} with
$w=qR^{-4b_*}$ and $\Delta=qR^{-2b_*}$. On the first side,
if $k<n$, the common part of two separated neighbourhoods in
the cell lies within $O(R^{-2b_*})$ of a $(k-1)$-plane.
It can be covered by $O(R^{2b_*(k-1)})$ balls of radius
$O(R^{-2b_*})$. Since $2b_*<b_0$, \eqref{eq:growth}
and \eqref{eq:local} give total conditional mass at most
$R^{-2b_*\epsilon_0+o(1)}$. The argument for $l<n$ on the
second side is identical. In dimension $n$ the only affine
$n$-plane is the whole space. The Cauchy--Schwarz count bounds
a maximal separated list by $R^{o(1)}$ in each cell. Replace each
plane by its list representative and enlarge tolerances to
$qR^{-b_*}$. Finally, choose one representative uniformly from
each nonempty list, independently for the two inputs and all cells.
Each retained incidence has probability at least $R^{-o(1)}$ of
surviving, so a deterministic assignment retains large mass.
Rescaling to the original coordinates proves the lemma.
\end{proof}

\section{A single pair of affine planes}\label{sec:match}

The planes in Lemma~\ref{lem:assign} may differ from one cube
to another. We shall find a single pair of planes such that many
of the points lie close to them and the corresponding lines are
nearly parallel to them. We shall use both properties in
Section~\ref{sec:iteration}.

\Needspace{5\baselineskip}
\begin{proposition}\label{prop:rigidity}
Assume the incidence hypothesis of
Subsection~\ref{subsec:incidence}, including the chosen entry
$(\beta,b)$ in \eqref{eq:inc0}.
There exists a fixed $0<\sigma_0<H$ such that on a large subevent,
for two fixed affine planes $\mathcal V,\mathcal W$ of dimensions
$k,l$ with linear parts $V',W'$, respectively,
\begin{align}
 \operatorname{dist}(x,\mathcal V)+\operatorname{dist}(y,\mathcal W)
                &\le qR^{-\sigma_0},\notag\\
 \operatorname{dist}(e_g(\beta),V')+
 \operatorname{dist}(g^{-1}e_g(\beta),W')
                &\le qR^{-\sigma_0}.\label{eq:fixed-planes}
\end{align}
The exponent depends only on the functions $A_1,A_2$ and the choices
in Subsection~\ref{subsec:contacts}. In particular, it works for all large
product restrictions after normalization, and can be kept at every
iteration.
\end{proposition}

We apply Lemma~\ref{lem:assign} at two scales. The smaller cubes
give, by \eqref{eq:assigned}, a direction space $V_x$ for each $x$ and $W_y$ for each $y$.
The larger cubes give affine planes with good estimates for the
conditional measures near them. To relate these choices we compare
two pairs of points whose images under $T_g$ lie in the same cube.
We use the distance between planes defined in
Subsection~\ref{subsec:overlap}.

\subsection{Comparison of planes for pairs with nearby images}
\label{subsec:global-rigid}

The next lemma gives a large subset of the incidence set on
which each rotation and image cube determine only a bounded
number of pairs of planes after rounding.
We shall then use the label estimate of Subsection~\ref{subsec:label}
to select a single pair which accounts for a large part of the
incidence set.

\Needspace{5\baselineskip}
\begin{lemma}\label{lem:global-rigid}
Let $T=R^{-p}$ and $\rho=R^{-j}$, where $0<j<p$, and let
$0<q\le1$. Let $V,W$ be linear subspaces of dimensions $k,l\ge1$
with $k+l=n+1$. Use a unit covector $L$ and the maps $C_g,D_\beta$
of Subsection~\ref{subsec:incidence}. Assume that $\mu,\nu$ are
probability measures in a fixed ball and that
$|P_{V^\perp}x|+|P_{W^\perp}y|\le qR^{o(1)}$ on the support of
$\Pi=\mu\otimes\nu$. Let $\mathcal A$ be a large event for
$dg\,d\Pi$ with the following properties.
\begin{enumerate}[label=(\arabic*)]
\item For each rotation $g$ and cube of side $T\rho$ containing
$T_g(x,y)$, there is a list of at most $R^{o(1)}$ pairs $(\xi,b)$
with $|\xi|=1$. At each point of $\mathcal A$ one of these pairs
satisfies, with $\eta=g^{-1}\xi$,
\begin{gather}
 \|C_g^{-1}\|+|L\xi|^{-1}+|\beta|\le R^{o(1)},\qquad
 \beta=(P_{V^\perp}\xi,P_{W^\perp}\eta)/(qL\xi), \notag\\
|D_\beta(x,y)-b|\le R^{o(1)}T\rho .
 \label{eq:global-strip}
\end{gather}

\item Linear spaces $V_x,W_y$ of dimensions $k,l$ are assigned
to the individual inputs independently of the rotation, with
\[
 \operatorname{dist}(\xi,V_x)+\operatorname{dist}(\eta,W_y)
                  \le qT\rho R^{o(1)}.
\]
The $T$-cubes $P,Q$ of the respective inputs are
also assigned affine planes independently of $g$, with directions
$V_P,W_Q$ of dimensions $k,l$.
On the event, $x\in P,y\in Q$ lie within $qT\rho R^{o(1)}$
of their assigned affine planes and
\[
 \operatorname{dist}(\xi,V_P)+\operatorname{dist}(\eta,W_Q)
                 \le q\rho R^{o(1)} .
\]
We assume that
\[
 \|P_{V_x}-P_V\|+\|P_{V_P}-P_V\|
 +\|P_{W_y}-P_W\|+\|P_{W_Q}-P_W\|\le qR^{o(1)} .
\]
\item In the unit coordinates of each contributing cube the
full conditional measures satisfy, for some $\epsilon_0>0$,
\[
 M_{\mu_P}(r)\le R^{o(1)}r^{k-1+\epsilon_0},\qquad
 M_{\nu_Q}(r)\le R^{o(1)}r^{l-1+\epsilon_0}
 \quad(\rho\le r\le1).
\]
\item Let $|\mathcal A|$ be the $dg\,d\Pi$-measure of
$\mathcal A$.
There is a constant $c_1>0$ such that for every sufficiently large
fixed $C$ and every sufficiently small fixed $\alpha_1>0$ there is a
subevent $\mathcal A_*\subset\mathcal A$ of mass at least
$(1-o(1))|\mathcal A|$ on which both estimates
\[
 \Pi\{|T_g(x',y')-T_g(x,y)|\le CT\}\le R^{o(1)}T^n
\]
and
\begin{equation}\label{eq:global-spread}
 \Pi\{|T_g(x',y')-T_g(x,y)|\le C T\rho,\ |x'-x|\le R^{-\alpha_1}\}
       \le R^{-c_1\alpha_1+o(1)}(T\rho)^n
\end{equation}
hold uniformly on $\mathcal A_*$. Here $\Pi$ is the full measure
of the primed pair.
\end{enumerate}
Then on a large subset of $\mathcal A$, for each $g$ and each
image cube of side $T\rho$ there are at most $C_n$ values of
\[
    (P_{V_x},\,P_{V_x^\perp}x,\,P_{W_y},\,P_{W_y^\perp}y)
\]
rounded on a coordinate mesh of step $q\rho^{1/4}$.
The total number of rounded values is at most
$R^{o(1)}\rho^{-C_n}$.
\end{lemma}

\begin{proof}
Fix $C$ sufficiently large in terms of $n$ and the
support radius and choose $\alpha_1>0$ as in (4) with
\[
 \alpha_1<\min\{j,p-j\},\qquad (n-1)\alpha_1<j\epsilon_0/4 .
\]
First restrict to $\mathcal A_*$. For each $g$ and image cube,
retain the choice in \eqref{eq:global-strip} capturing the most
mass of this restricted event. If $L_R=R^{o(1)}$ bounds the list
lengths, the retained mass is at least
$(1-o(1))|\mathcal A|/L_R\ge R^{-o(1)}$. Both tests now hold
throughout all subsequent restrictions.

We first record two facts about the intersection of a fixed
$k$-plane $V_0$ with a rotated $l$-plane $gW_0$. For almost all
$g$ this intersection is a line. By left and right invariance of
Haar measure its direction is uniformly distributed in $V_0$, and
the direction of $g^{-1}V_0\cap W_0$ is uniform in $W_0$. Directions
are taken up to sign.

For a quantitative estimate let
\[
 \mathsf D_g=(P_{V_0^\perp},P_{W_0^\perp}g^{-1})
  \colon\R^n\longrightarrow V_0^\perp\oplus W_0^\perp.
\]
The target has dimension $n-1$. We claim that
\[
 m_O\{g:\min_{|u|=1}|\mathsf D_g^{\mathsf T}u|<r\}
   \lesssim r^{c_n}\qquad(0<r<1)
\]
for some $c_n>0$, uniformly in the two planes. By invariance we
may take $V_0,W_0$ to be coordinate spaces. Some $g$ maps $W_0$
onto a plane meeting $V_0$ in a line. Composing on the right with
a reflection preserving $W_0$ gives the same image on the other
component of $O(n)$. Thus, on each component some minor of order
$n-1$ is a real analytic function that does not vanish identically.
On finitely many coordinate neighbourhoods some fixed directional
derivative of finite order is bounded away from zero, allowing
order zero. The one-variable sublevel bound from divided
differences and Fubini's theorem give a power bound for the
measure of the set on which the minor is small. Since every
minor of order $n-1$ is bounded by
$\|\mathsf D_g\|^{n-2}\min_{|u|=1}|\mathsf D_g^{\mathsf T}u|$,
this proves the claim and also the almost sure assertion about
the dimension of the kernel.

Choose $r=R^{-o(1)}$ so that the exceptional measure is negligible
compared with the retained mass. Apply the estimate for fixed
$(x,y)$ to $(V_x,W_y)$ and $(V_P,W_Q)$ and integrate against $\Pi$.
Outside the exceptional sets,
\[
 \operatorname{dist}(\xi,\ker\mathsf D_g)
       \le r^{-1}|\mathsf D_g\xi| .
\]
By (2), the errors in approximating $\xi$ by the two intersection
directions are at most $qT\rho R^{o(1)}$ and $q\rho R^{o(1)}$,
respectively.

We can also impose
\begin{equation}\label{eq:global-match}
 \|P_{V_x}-P_{V_P}\|+\|P_{W_y}-P_{W_Q}\|
                        \le q\rho^{3/4}.
\end{equation}
Indeed, if the first distance exceeds $q\rho^{3/4}/2$, the
restriction of $P_{V_P^\perp}$ to $V_x$ has norm equal to
this distance, by the principal angles of equal-dimensional
spaces. A uniform unit vector in $V_x$ then lies within
$q\rho R^{o(1)}$ of $V_P$ with probability at most
$R^{o(1)}\rho^{1/4}$, by a spherical strip estimate.
For $k=1$ a violation of the first distance bound
is impossible for large $R$, since every unit vector of the line
$V_x$ has the same distance from $V_P$. Apply the same reasoning to the
second distance. Here we use Haar probability with
the inputs fixed, before imposing the event.

We next impose a projection test if $l\ge2$. In the unit
coordinates of $Q$ let $\widetilde\nu_Q$ be the unnormalized
restriction of $\nu_Q$ to the stated neighbourhood of its
affine plane. If $Y,Y'$ belong to this restriction and
$|Y-Y'|\gg R^{o(1)}\rho$, then
$|P_{W_Q}(Y-Y')|\gtrsim|Y-Y'|$. For a uniform unit vector
$f$ in $W_Q$ the probability of
$|f\cdot(Y-Y')|\le R^{o(1)}\rho$ is therefore at most
$R^{o(1)}\rho/|Y-Y'|$. Summing over dyadic annuli and using
(3) gives, with $df$ normalized surface measure,
\begin{align*}
 &\int\!\!\iint \mathbf 1_{\{|f\cdot(Y-Y')|\le R^{o(1)}\rho\}}
       \,d\widetilde\nu_Q(Y')\,d\widetilde\nu_Q(Y)\,df\\
 &\qquad\lesssim R^{o(1)}
 \left(\rho^{l-1+\epsilon_0}
   +\rho\sum_{\rho\le 2^{-i}\lesssim 1}2^{-i(l-2+\epsilon_0)}\right)
 \le R^{o(1)}\rho .
\end{align*}
We take $f$ in the direction of $g^{-1}V_P\cap W_Q$. This direction
is uniform and differs from $\eta$ by at most $q\rho R^{o(1)}$ up to
sign. Averaging with weights $\mu(P)\nu(Q)$ and applying Markov's
inequality, we may therefore require that at the point $Y$
\begin{equation}\label{eq:global-proj}
 \widetilde\nu_Q\{Y':|\eta\cdot(Y-Y')|\le
                          R^{o(1)}\rho\}\le R^{o(1)}\rho .
\end{equation}
The factor $R^{o(1)}$ on the left can be prescribed in advance.
For $k\ge2$ we obtain the corresponding estimate for $\mu_P$.

We call two retained pairs at the same $g$ a \emph{collision} if
their images under $T_g$ belong to the same cube of side $T\rho$.
Let $\Delta x=x'-x$, $\Delta y=y'-y$ and $\tau_1=L\Delta x/(L\xi)$.
Since the same choice in (1) applies to both pairs, we have
\begin{align}
 |\Delta x-\tau_1\xi|+|\Delta y-\tau_1\eta|&\le R^{o(1)}T\rho,\notag\\
 |P_{V^\perp}(\Delta x-\tau_1\xi)|+|P_{W^\perp}(\Delta y-\tau_1\eta)|
                         &\le qR^{o(1)}T\rho .
 \label{eq:global-differences}
\end{align}
The second inequality follows by subtraction in
\eqref{eq:global-strip}. Since $L(\Delta x-\tau_1\xi)=0$ and
$|\Delta x-g\Delta y|\lesssim T\rho$, it implies
$|C_g(\Delta x-\tau_1\xi)|\le R^{o(1)}T\rho$. Applying $C_g^{-1}$
and then $g^{-1}$ gives the first inequality. We also have
\begin{equation}\label{eq:global-flat}
  \operatorname{dist}(\Delta x,V_x)+
  \operatorname{dist}(\Delta y,W_y)\le qR^{o(1)}T\rho .
\end{equation}
In fact, $|\tau_1|\le R^{o(1)}$ and
\begin{align*}
 |P_{V_x^\perp}\Delta x|
 &\le |P_{V^\perp}(\Delta x-\tau_1\xi)|
    +\|P_V-P_{V_x}\|\,|\Delta x-\tau_1\xi|
    +|\tau_1|\operatorname{dist}(\xi,V_x)\\
 &\le qR^{o(1)}T\rho
\end{align*}
by (2) and \eqref{eq:global-differences}. The estimate for
$\Delta y$ follows in the same way.

We claim that the integrated $\Pi\otimes\Pi$-mass of such
collisions with
\begin{equation}\label{eq:global-bad}
             \|P_{V_x}-P_{V_{x'}}\|\ge q\rho^{1/2}
\end{equation}
is at most $R^{-c}(T\rho)^n$ for some fixed $c>0$. We need
the same estimate with $W_y,W_{y'}$ in place of $V_x,V_{x'}$.
By \eqref{eq:global-spread}
the collisions with $|\Delta x|\le R^{-\alpha_1}$ have integrated mass
at most $R^{-c_1\alpha_1+o(1)}(T\rho)^n$. For all remaining collisions,
$|\Delta x|,|\Delta y|\ge R^{-\alpha_1}/2$ since
$|\Delta x-g\Delta y|\lesssim T\rho$.

Partition $O(n)$ into Borel cells $I$ of operator
norm diameter at most $T$ and Haar mass $m_O(I)\sim T^N$.
For example, use Voronoi cells of a maximal $T/2$-separated net
with ties settled by a fixed ordering. Each cell contains an open
ball of radius $T/4$ and lies in a ball of radius $T/2$.

Fix $I,x,y$. Call a pair $P',Q'$ of input $T$-cubes \emph{compatible} if
some $(x',y')\in P'\times Q'$ gives a remaining collision satisfying
\eqref{eq:global-bad} at some $g\in I$, with both source pairs
retained. If there is any such collision, fix one $g_*\in I$
for which $(g_*,x,y)$ is retained. This $g_*$ suffices to
estimate the total measure of all compatible cube pairs. For each
such pair choose $g,x',y'$ as above. For all
$(\widetilde x,\widetilde y)\in P'\times Q'$,
\begin{align*}
 |(\widetilde x-x)-g_*(\widetilde y-y)|
 &\le |\Delta x-g\Delta y|+\|g-g_*\|\,|\Delta y|
       +|\widetilde x-x'|+|\widetilde y-y'|\\
 &\le CT .
\end{align*}
Here the second term is bounded by $T$ times the diameter of
the support of $\nu$. The products of the grid cubes are disjoint.
The first test in (4) at $(g_*,x,y)$ therefore gives
\[
 \sum_{P',Q'\ {\rm compatible}}\mu(P')\nu(Q')
 \le \Pi\bigl\{(x',y'):
 |T_{g_*}(x',y')-T_{g_*}(x,y)|\le CT\bigr\}
 \le R^{o(1)}T^n.
\]
If necessary one can count only cube pairs contributing positive
measure in $dg\,d\Pi(x',y')$ for fixed $I,x,y$, by Fubini.
No measurable choice of $g_*$ is needed for this bound.

For $k=n$ we have $V_x=V_{x'}=\R^n$, so \eqref{eq:global-bad} is impossible. In the
nontrivial case $k<n$ we have $l\ge2$. Fix a compatible pair
$P',Q'$.
By \eqref{eq:global-match} and \eqref{eq:global-bad},
\[
 \|P_{V_x}-P_{V_{P'}}\|\ge q\rho^{1/2}/2 .
\]
In the unit coordinates of $P'$ the possible $x'$ lie in
two affine plane neighbourhoods of width $qR^{o(1)}\rho$
with these respective directions, by \eqref{eq:global-flat}
and the cell hypothesis. The separation of the
affine data is at least $q\rho^{1/2}/2$, which exceeds four
times the width for large $R$. Lemma~\ref{lem:plane-overlap}
places all possible points within $R^{o(1)}\rho^{1/2}$ of an
affine $(k-1)$-plane. Cover this neighbourhood in the unit
cube by balls of radius $R^{o(1)}\rho^{1/2}$. By (3), the conditional
measure of the possible $x'$ is at most
\[
 R^{o(1)}\rho^{-(k-1)/2}\rho^{(k-1+\epsilon_0)/2}
   =R^{o(1)}\rho^{\epsilon_0/2}.
\]

For each fixed $x'$ the fraction of $y'$ is at most
$R^{o(1)}\rho$, even allowing $g$ to vary throughout
$I$. Indeed, all possible $y'$ satisfy
\[
          \big||y'-y|-|x'-x|\big|\lesssim T\rho .
\]
If there is such a $y'$, choose one, say $y'_1$, and a
corresponding $g_1$. Since $|y'-y'_1|\lesssim T$ and
$|y'_1-y|\ge R^{-\alpha_1}/2$, we have
\begin{align*}
 2|(y'_1-y)\cdot(y'-y'_1)|
 &\le \big||y'-y|^2-|y'_1-y|^2\big|+|y'-y'_1|^2\\
 &\lesssim |y'_1-y|T\rho+T^2 .
\end{align*}
By \eqref{eq:global-differences} the direction of $y'_1-y$
differs from $\eta(g_1)$ up to sign by at most $R^{\alpha_1+o(1)}T\rho$.
Hence, since $\alpha_1<p-j$,
\[
 |\eta(g_1)\cdot(y'-y'_1)|
       \le R^{o(1)}(T\rho+R^{\alpha_1}T^2)\le R^{o(1)}T\rho .
\]
In the unit coordinates of $Q'$ the estimate \eqref{eq:global-proj}
at $y'_1$ now gives the desired bound for all these $y'$, even
though the rotation and the image cube may vary.

Finally, with both pairs fixed, the fraction of
rotations in $I$ satisfying the collision is at most
$R^{(n-1)\alpha_1+o(1)}\rho^{n-1}$. Indeed, the map $g\mapsto g\Delta y/|\Delta y|$
is a submersion to the sphere with uniformly bounded right
inverse to its differential. In a rotation ball of radius $T$
a cap of radius $s\le T$ has relative preimage volume at most
$C(s/T)^{n-1}$ by local product coordinates, and here
$s\lesssim R^{\alpha_1}T\rho<T$ since $\alpha_1<j$.
The same bound holds for the relative measure in $I$, since
$I$ is contained in a $T$-ball of comparable Haar mass.
For each fixed $I,x,y$, integrate first in $g$ with $dg/m_O(I)$
on $I$, then in $y'$ and $x'$ with the full conditional measures
in $Q'$ and $P'$. The two bounds on the fractions of possible
partners hold for the union over all $g\in I$. Multiplying the
three bounds and summing the full weights of the compatible
cube pairs gives
\[
     R^{(n-1)\alpha_1+o(1)}T^n\rho^{\epsilon_0/2}\rho\,\rho^{n-1}
       \le R^{o(1)}(T\rho)^n\rho^{\epsilon_0/4}.
\]
Integrating in $(x,y)$ against $\Pi$ and summing
with weights $m_O(I)$ preserves this bound. For the second
orientation the case $l=n$ is immediate. Otherwise $k\ge2$,
and we obtain the same bound on the total weight of cube pairs
using $\|P_{W_y}-P_{W_{y'}}\|\ge q\rho^{1/2}$ in place
of \eqref{eq:global-bad}.
Both separations are at least $R^{-\alpha_1}/2$. Exchange
the roles of the inputs in the plane and projection estimates,
and use $g^{-1}$ for the cap estimate. Inversion preserves Haar
measure and the operator norm distance, so the same saving follows.

Let $\mathcal A'$ be the retained event. Call a collision
\emph{bad} if \eqref{eq:global-bad} or its analogue for $W_y$
holds. The integrated measure of bad collisions is
$o(|\mathcal A'|^2(T\rho)^n)$ since $|\mathcal A'|\ge R^{-o(1)}$.
For each $g$ discard image cubes of mass below
$c|\mathcal A'|(T\rho)^n$ for a small fixed $c>0$. Since there are
$O((T\rho)^{-n})$ cubes, this costs at most $|\mathcal A'|/4$.
Discard also the remaining cubes in which more than half the
collisions are bad. Their integrated mass is at most
\[
 \frac{o(|\mathcal A'|^2(T\rho)^n)}{c|\mathcal A'|(T\rho)^n/2}
   = o(|\mathcal A'|).
\]

For every remaining good collision, \eqref{eq:global-flat} gives
\[
 |P_{V_x^\perp}x-P_{V_{x'}^\perp}x'|
 \le |P_{V_x^\perp}\Delta x|+\|P_{V_x}-P_{V_{x'}}\|\,|x'|
 \le qR^{o(1)}\rho^{1/2},
\]
and similarly for the second pair of coordinates. This is smaller
than the mesh size $q\rho^{1/4}$. By averaging, one rounded value
and its neighbours account for at least half the mass of each
remaining cube. We may maximize this mass measurably over the
finite grid. By (2) and boundedness of the supports, the coordinates
lie within $qR^{o(1)}$ of $(P_V,0,P_W,0)$. Thus, at most
$R^{o(1)}\rho^{-C_n}$ rounded values occur, as asserted.
\end{proof}

\subsection{Selection of a common pair of planes}\label{subsec:common-proof}

\begin{proof}[Proof of Proposition~\ref{prop:rigidity}]

We first fix the scales for both applications of
Lemma~\ref{lem:assign}. Use the construction in its proof
with $c=H/20$ to choose $p_d,b_d$, and then with $c=b_d/8$
to choose $p,b_*$ and the additional contact $p+j$. Set
\[
                         \sigma_0=j/8 .
\]
These choices use only $A_1,A_2$ and the fixed choices in
Subsection~\ref{subsec:contacts}. In particular, they precede
the choice of the incidence event, the restrictions of the
measures and the choice of planes, which may vary with $R$.
When $q<1$, the bound $q\le R^{-c_0}$ ensures that
$qR^{o(1)}$ tends to zero for every fixed $c_0>0$.
The choice of $\sigma_0$ is independent of $c_0$.

Apply Lemma~\ref{lem:assign} at depth $p_d$ to the given event.
Let $V_x,W_y$ be the resulting directions of the individual
cells, using $V,W$ on cells not meeting the event. Apply the
lemma at depth $p$ to the retained event. In the notation of
Lemma~\ref{lem:global-rigid} we have
\[
  T=R^{-p},\qquad \rho=R^{-j},\qquad
  R^{-b_d}\ll T\rho,\qquad R^{-b_*}\ll\rho .
\]
The assignments are now fixed independently of the rotation.
Recovery at $p+j$ by Subsection~\ref{sec:recovery} gives at most
$R^{o(1)}$ slopes and offsets for each
$T\rho$-cube. Replacing the actual slope by its list value changes
the physical direction by at most $qT\rho R^{o(1)}$ by the
Lipschitz estimate. The scale $p$ gives the conditional growth
required in (3) by \eqref{eq:growth} and \eqref{eq:local}, since $j<b_0$.
At depth zero we apply
\eqref{eq:fullcell} with $d=T$ and \eqref{eq:restrictedcell}
with $d=T\rho$, $b'=R^{-\alpha_1}$. For sufficiently small fixed $\alpha_1$
we have $T\rho\le b'\le1$. These estimates give (4) of
Lemma~\ref{lem:global-rigid} with $c_1=d_0$.
The event after both assignments and recovery is still large, so
the losses can be taken negligible relative to its mass before
choosing a single entry from the recovered list.

Thus, for each $g$ and image cube only boundedly many rounded
values in Lemma~\ref{lem:global-rigid} are needed on a large event.
Each such value defines a product set. In fact,
$(P_{V_x},P_{V_x^\perp}x)$ depends on $x$ alone, and
$(P_{W_y},P_{W_y^\perp}y)$ depends on $y$ alone.
By Subsection~\ref{subsec:label} at depth zero and resolution
$T\rho$, we may restrict to values whose product sets have
$\Pi$-measure at least $R^{-o(1)}$. These sets are disjoint.
Hence, there are at most $R^{o(1)}$ of them and one retains a
large part of the incidence event. Choose any pair of planes
giving this rounded value. Boundedness of the supports implies
that the points are within $O(q\rho^{1/4})$ of the chosen planes.
By the first application of Lemma~\ref{lem:assign} the original
directions are within the same distance of the corresponding
linear spaces. 
Since $\rho^{1/4}=R^{-j/4}=R^{-2\sigma_0}$, the fixed
constants are absorbed for large $R$. This proves
\eqref{eq:fixed-planes} with the exponent chosen at the start
of the proof.
\end{proof}

\Needspace{8\baselineskip}
\section{Annular decay by iteration and cone decoupling}\label{sec:iteration}

We can now prove the annular estimate. We first show that the
mean norm remains large when we restrict the measures to thinner
neighbourhoods of planes and the frequencies to a smaller set of
directions. After finitely many such restrictions we can apply
cone decoupling to obtain a contradiction.

Suppose that Proposition~\ref{prop:shell} fails. We work with the
sequence in Lemma~\ref{lem:regularize}. The functions $A_1,A_2$
in \eqref{eq:mass-count}, the contact $H$ and the dimensions $k,l$
remain fixed throughout.

\Needspace{9\baselineskip}
\subsection{Reduction to a narrow sector}\label{subsec:narrow}

\Needspace{5\baselineskip}
\begin{lemma}\label{lem:narrow}
For the sequence in Lemma~\ref{lem:regularize} there are, after
passage to a subsequence, restrictions $\mu',\nu'$ of $\mu,\nu$
to sets of mass at least $R^{-o(1)}$, normalized to have mass one,
linear subspaces $V,W$ of dimensions $k,l$ independent of $g$, and
a width
\[
               R^{-1/2}\le q\le R^{-1/2+D_*/8}.
\]
There are measurable multipliers $P_g$ on $|\xi|\sim R$ with
kernel $L^1$ norms at most $R^{o(1)}$ and rapidly decreasing tails
outside a fixed ball. Their symbols are supported where
\begin{equation}\label{eq:sector}
 |P_{V^\perp}\xi|+|P_{W^\perp}g^{-1}\xi|\le qR^{o(1)}|\xi|,
\end{equation}
and
\begin{equation}\label{eq:narrow-lower}
 \int_{O(n)}\|P_g(T_g)_\#(\mu'\otimes\nu')\|_1\,dg\ge R^{-o(1)} .
\end{equation}
\end{lemma}

\begin{proof}

Fix $\sigma_0$ as in the proof of Proposition~\ref{prop:rigidity}
before the first restriction. By Lemma~\ref{lem:regularize},
normalizing a restriction of large mass preserves
\eqref{eq:mass-count} with the same $A_1,A_2$. Thus, we use
this $\sigma_0$ at every step. Translations preserve the ball bounds
and change the cube count by at most a factor of $2^n$ at each scale.
At each stage write $\mu,\nu$ for the current probabilities.
Assume that they are supported within $qR^{o(1)}$ of translates
of $V,W$, respectively, and that the multipliers have the stated
kernel bounds, satisfy \eqref{eq:sector} and give
\[
               \int_{O(n)}\|P_g\lambda_g\|_1\,dg\ge R^{-o(1)}.
\]
We extend the symbols by zero outside the chosen rotations.
At $q=1$ these conditions hold for arbitrary $V,W$ of dimensions
$k,l$ and $P_g=P_R$, by \eqref{eq:large-norm}. We shall show
that if $qh\ge R^{-1/2}$, we can replace the width by
\[
                          q'=qR^{-\sigma_0/16}.
\]
The subspaces may change at each step. Since $\sigma_0<H$,
we have $qh\le q'\le q$. After the first step the hypothesis
on $q$ in Subsection~\ref{subsec:incidence} holds with
$c_0=\sigma_0/16$.

Translate the measures so that their supports lie near $V,W$.
The translations are bounded and for each $g$ merely translate
the image measure. As in the proof of Lemma~\ref{lem:global-rigid},
we may assume that the map
$x\mapsto(P_{V^\perp}x,P_{W^\perp}g^{-1}x)$ has rank $n-1$
and smallest nonzero singular value at least $R^{-o(1)}$.
We choose the threshold so that the discarded Haar measure times
the kernel bound is negligible compared with the mean norm.

Let $e$ be a unit vector on the line $V\cap gW$. We can choose
a unit covector $L$ with $|Le|\gtrsim1$ and $|L\xi|\gtrsim|\xi|$.
By compactness of the set of pairs $(e,\xi/|\xi|)$, finitely
many such choices suffice. Partition the first sphere measurably
and use a smooth partition of unity on the second. The singular
value estimate and the bound on $|Le|$ give
$\|C_g^{-1}\|\le R^{o(1)}$. By \eqref{eq:sector} we have
$|\beta_g(\xi)|\le R^{o(1)}$. The smooth partition into unit
slope balls in Subsection~\ref{subsec:hd-exclusion} therefore has
at most $R^{o(1)}$ terms and preserves the kernel bounds.
By the triangle inequality we can retain one chart, a set $G$
of rotations and a slope ball $U$ with a large mean norm.

\subsubsection*{Restriction of the measures}
We need a pair of plane neighbourhoods on which the mean norm
remains large. A pair carrying large mass alone need not have
this property.

Let $w_0=qR^{-\sigma_0/2}$. Take a finite $w_0$-net in the
space of affine $k$-planes meeting the support ball, with the metric
of Subsection~\ref{subsec:overlap}. For each $x$ let
\[
 a_\mu(x)=\max\{\mu(\mathcal V(Cw_0)):
       \mathcal V\text{ belongs to the net},\
       x\in\mathcal V(Cw_0)\}.
\]
Choose $C$ so that, inside the support ball, each neighbourhood
of width $qR^{-\sigma_0}$ is contained in one of these enlarged
neighbourhoods. Define $a_\nu$ similarly using $l$-planes.
Partition the two supports into dyadic classes $X_i^\mu,X_j^\nu$ of these
values down to $R^{-10}$, including one remaining class on each
side. We have
\[
 \int_G\|P_g\lambda_g\|_1\,dg
 \le \sum_{i,j}\int_G
 \big\|P_g(T_g)_\#(\mu|_{X_i^\mu}\otimes\nu|_{X_j^\nu})\big\|_1\,dg .
\]
There are $O((\log R)^2)$ terms, each at most
$R^{o(1)}\mu(X_i^\mu)\nu(X_j^\nu)$. Thus, some pair retains a large norm
and both classes have large mass. Normalize the restrictions to
these classes.

By \eqref{eq:local} at $H$ and Lemma~\ref{lem:hd-copies} we
can apply Lemma~\ref{lem:hd-analytic}. It gives
$\mathcal J(2U)\ge R^{-o(1)}$, since a fixed power saving along
a subsequence would give the same for the norm. In each enlarged
cube choose a line attaining at least half the supremum in
\eqref{eq:hd-incidence}, allowing the finite approximation
described there. The overlap is at most $R^{o(1)}$. Thus, we have
a large event to which Proposition~\ref{prop:rigidity} applies.
It gives a pair of plane neighbourhoods of width $qR^{-\sigma_0}$
carrying large mass. Their enlargements in the nets have large
mass also before the restriction. As each chosen class is dyadic,
$a_\mu$ and $a_\nu$ are now bounded below on the respective classes
by a common number $a_*=R^{-o(1)}$.

On the first side take a maximal family of planes in the net with
neighbourhood mass at least $a_*$ and mutual separation at least
$qR^{-3\sigma_0/8}$. By Subsection~\ref{subsec:overlap} each
pairwise intersection of the $Cw_0$-neighbourhoods has mass
at most $R^{-c}$ before restriction, for some fixed $c>0$.
Since $R^{-c}<a_*^2/2$ for large $R$, \eqref{eq:family-count}
bounds the number of planes by $2a_*^{-2}=R^{o(1)}$.
By maximality the neighbourhoods of width
$qR^{-\sigma_0/4}$ of these planes cover the chosen class.
The same reasoning applies on the other side. Partition each
class among the resulting $R^{o(1)}$ neighbourhoods. The preceding
triangle inequality gives a pair of pieces of large mass retaining
a large norm. Normalize on these pieces and denote the new
direction spaces by $V',W'$.

\subsubsection*{Restriction of the frequencies}

The mean norm remains large after the restriction of the measures.
We now show that it remains large when we also restrict the
frequencies to the new sector. By Lemma~\ref{lem:hd-exclusion},
it suffices to estimate the incidences with lines whose directions
lie outside a slightly smaller sector.

Consider the complementary multiplier in
Subsection~\ref{subsec:hd-exclusion} for $V',W'$ at width $q'$.
We claim that $\mathcal J_{\rm far}(2U)\le R^{-c}$ for some

$c>0$. Suppose otherwise. There is then a subsequence along
which $\mathcal J_{\rm far}(2U)\ge R^{-o(1)}$.

Use the normalized product just obtained, keeping the chart
$(V,W,L,G)$, the width $q$ and the slope ball $U$ from the start
of this step. The retained norm is large. As above,
Lemma~\ref{lem:hd-analytic} gives $\mathcal J(2U)\ge R^{-o(1)}$
along the whole sequence. We choose one incidence event for
each $R$ as in Subsection~\ref{subsec:hd-exclusion}. On the
subsequence we use the supremum for $\mathcal J_{\rm far}(2U)$
relative to $V',W'$. At the other indices we use the supremum
for $\mathcal J(2U)$. The resulting events are large along the
whole sequence.

Apply Proposition~\ref{prop:rigidity} to these events with
the fixed exponent $\sigma_0$. Restrict its conclusion to the
subsequence. There we obtain another pair of affine planes
satisfying \eqref{eq:fixed-planes} on a large event on which
the chosen slopes still satisfy the distance condition.

By Subsection~\ref{subsec:overlap}, two planes on either side
separated by $qR^{-\sigma_0/8}$ have common mass at most a
negative power of $R$ in their $qR^{-\sigma_0/4}$-neighbourhoods.
Thus, the new planes are within $qR^{-\sigma_0/8}$ of the
chosen planes in the metric on affine planes. In particular,
the second estimate of \eqref{eq:fixed-planes} gives
\[
 d_g(v_g(\beta))\le qR^{-\sigma_0}+qR^{-\sigma_0/8}
\]

for the chosen slopes. Dividing by $q'=qR^{-\sigma_0/16}$ gives
\[
 \frac{d_g(v_g(\beta))}{q'}
 \le R^{-15\sigma_0/16}+R^{-\sigma_0/16}\longrightarrow0 .
\]
This contradicts $d_g(v_g(\beta))\ge q'/4$, even if the
lower bound is reduced to $q'/8$ when passing to a finite net.

It follows from Lemma~\ref{lem:hd-exclusion} that the contribution
of the complementary multiplier is bounded by a negative power
of $R$. The cutoff to $d_g\le 2q'$ preserves a large norm and has
the required kernel bounds. The supports of the measures are
within $qR^{-\sigma_0/4}\le q'$ of the two planes. This completes
one step.

Starting with $q=1$, stop at the first integer $J$ such that
$q_J=R^{-J\sigma_0/16}\le R^{-1/2+D_*/8}$. For $i<J$ we have
\[
 q_i h>R^{-1/2+D_*/8-H+o(1)}\ge R^{-1/2},\qquad
 q_J>R^{-1/2+D_*/8-\sigma_0/16}\ge R^{-1/2},
\]
since $\sigma_0<H<D_*/32$. The integer $J$ is independent of $R$.
The product of the retained mass fractions is therefore at least
$R^{-o(1)}$. By Lemma~\ref{lem:regularize} all restrictions keep
the same bounds \eqref{eq:mass-count}. Undoing the translations
now gives \eqref{eq:narrow-lower} at width $q_J$.
\end{proof}

\Needspace{9\baselineskip}
\subsection{The cone estimate}
\label{sec:hd-cone}

The two angular restrictions in \eqref{eq:sector} allow us
to apply cone decoupling in a subspace of the product space.
Let $S(V)$ be the unit sphere of $V$. Its dimension is
$d=k-1$ and the dimension of $S(W)$ is $m-d$, where $m=n-1$.
To bound the mean $L^1$ norm in Lemma~\ref{lem:narrow} by
duality, we shall estimate averages of a test function evaluated
at $x-gy$. We need a bound for the mass of balls only at the
smallest scale.

\Needspace{5\baselineskip}
\begin{lemma}\label{lem:hd-cone}
Let $R^{-1/2}\le w\le 1$. Suppose a finite measure $\omega$ on a
fixed bounded subset of $\R^{2n}$ satisfies
$\omega(B(p,R^{-1}))\le C_\omega R^{-S}$ for all $p$. Let
$\Theta\in L^2\cap L^\infty(dg\,dz)$ have, for almost all $g$, spatial
Fourier support in
\begin{equation}\label{eq:hd-cone-local}
 |\xi|\sim R,\qquad
 \operatorname{dist}(\xi/|\xi|,S(V))\le Cw,\qquad
 \operatorname{dist}(-g^{-1}\xi/|\xi|,S(W))\le Cw .
\end{equation}
Take the continuous band-limited representative in the spatial
variable for almost all $g$, and zero on an exceptional null set.
Then for every $\epsilon>0$,
\begin{equation}\label{eq:hd-cone}
 \int\left|\int \Theta(g,x-gy)\,dg\right|^6d\omega(x,y)
 \lesssim_\epsilon C_\omega R^{n+1-S+\epsilon}w^2
      \|\Theta\|_\infty^4\|\Theta\|_2^2 .
\end{equation}
\end{lemma}

\begin{proof}
Interchange the two factors, replacing $(g,z)$ by
$(g^{-1},-g^{-1}z)$, if necessary to ensure $d\ge1$. Take
$w$-separated nets $e_i$ in $S(V)$ and $f_j$ in $S(W)$.
Their sizes are $O(w^{-d})$ and $O(w^{-(m-d)})$. Choose
smooth angular partitions on the two indicated neighbourhoods
with supports in the corresponding $O(w)$ caps, and smooth
radial cutoffs on the fixed annulus. They have bounded overlap
and the individual multipliers have uniformly bounded kernel
$L^1$ norms by rescaling the radial and transverse directions
by $R$ and $Rw$. Write $\Theta_{ij}$ for the result of applying the
two cutoffs, in $\xi$ and $-g^{-1}\xi$ respectively. Then
\[
 \sum_{i,j}\Theta_{ij}=\Theta,\quad
 \|\Theta_{ij}\|_\infty\lesssim\|\Theta\|_\infty,\quad
 \sum_{i,j}\|\Theta_{ij}\|_2^2\lesssim\|\Theta\|_2^2.
\]
Take a Schwartz function $\phi$ with Fourier support in the unit
ball of $\R^{2n}$ and $|\phi|\ge 1$ on the support of
$\omega$. Set
\[
 \mathcal U_{ij}(x,y)=\phi(x,y)\int \Theta_{ij}(g,x-gy)\,dg,\qquad
 \mathcal U=\sum_{i,j}\mathcal U_{ij}.
\]
The two cap conditions imply $|g f_j+e_i|\lesssim w$ whenever
$\Theta_{ij}(g,\cdot)$ is nonzero. Since $gf_j$ is uniform on $S^{n-1}$,
the set of such $g$ has Haar measure $O(w^m)$. This gives the
first of the following two bounds.
\begin{equation}\label{eq:hd-sector-piece}
 \|\mathcal U_{ij}\|_\infty\lesssim w^m\|\Theta\|_\infty,\qquad
 \|\mathcal U_{ij}\|_2^2\lesssim R^{-m}\|\Theta_{ij}\|_2^2.
\end{equation}
For the second estimate, the Fourier transform at $(\xi,\eta)$ is
\[
 \int\!\!\int \widehat{\Theta}_{ij}(g,\zeta)
       \widehat\phi(\xi-\zeta,\eta+g^{-1}\zeta)\,d\zeta\,dg .
\]
For fixed $(\xi,\eta)$ the integrand vanishes outside a set
of $(g,\zeta)$ of measure $O(R^{-m})$. Indeed, $|\xi-\zeta|\le1$
and, for fixed $\zeta$ with $|\zeta|\sim R$, the point
$g^{-1}\zeta$ is uniform on a sphere of radius $|\zeta|$ and must
lie in $B(-\eta,1)$. By the Cauchy--Schwarz inequality,
\[
 |\widehat{\mathcal U}_{ij}(\xi,\eta)|^2\lesssim R^{-m}
 \int\!\!\int |\widehat{\Theta}_{ij}(g,\zeta)|^2
 |\widehat\phi(\xi-\zeta,\eta+g^{-1}\zeta)|^2\,d\zeta\,dg .
\]
Integration in $(\xi,\eta)$ and Plancherel's theorem give the
second estimate in \eqref{eq:hd-sector-piece}.

For fixed $j$, freeze $P_{V^\perp}x$ and $P_{f_j^\perp}y$.
In the remaining $d+2$ spatial variables the frequency
$(P_V\xi,\eta\cdot f_j)$ satisfies
\[
 |P_V\xi|\sim R,\qquad
 \big||P_V\xi|-\eta\cdot f_j\big|\lesssim Rw^2,\qquad
 \left|P_V\xi/|P_V\xi|-e_i\right|\lesssim w .
\]
Indeed, $|P_V\zeta|=|\zeta|+O(Rw^2)$ and
$-g^{-1}\zeta\cdot f_j=|\zeta|+O(Rw^2)$, and $Rw^2\ge1$
absorbs the support of $\widehat\phi$. Here we may suppose $w$
smaller than a fixed constant, as otherwise all sector counts
are bounded. The indicated partial Fourier support follows by
projection of the full Fourier support.

Use a fixed smooth partition of the range of $|P_V\xi|/R$
into finitely many pieces supported in intervals $(b,2b)$, $b\sim1$.
Each multiplier is bounded on $L^6$ uniformly in $R$ by dilation
of its integrable kernel in the $V$ variables. Divide all $d+2$
frequency coordinates by $bR$ on each piece. The resulting support
lies in the $\delta_c$-neighbourhood of the truncated cone
$\{(v,|v|):1\le |v|\le 2\}$, with $\delta_c=K w^2$ for a fixed
sufficiently large $K$.

Increase $K$ so that each projected angular support lies within
$\sqrt{\delta_c}/4$ of $e_i$. By packing, the $w$-separated centres
split into boundedly many classes with separation at least
$\sqrt{\delta_c}$ within each class. For each class extend its
centres to a maximal $\sqrt{\delta_c}$-separated set on $S(V)$.
Its Voronoi cells contain caps of radius $\sqrt{\delta_c}/3$
and lie in caps of radius $\sqrt{\delta_c}$. Thus, for the sum over
this class, restriction to each cone sector of this partition
returns exactly one radially localized summand or zero.

The cone decoupling theorem of Bourgain and Demeter
\cite[Theorem~1.2]{BD} in dimension $d+2$ gives the following
$\ell^2$ decoupling factor at $p=6\ge 2(d+2)/d$, for every
$\epsilon'>0$.
\[
 C_{\epsilon'}\delta_c^{-d/4+(d+2)/12-\epsilon'}
 \lesssim_{\epsilon'} w^{-(d-1)/3-2\epsilon'} .
\]
Here we used the estimate for $p$ at or above the critical
exponent. The power of $\delta_c$ also follows by interpolation
between $p_c=2(d+2)/d$ and the Cauchy--Schwarz bound
$O(\delta_c^{-d/4})$ at $p=\infty$, since
$-d(1-p_c/6)/4=-d/4+(d+2)/12$.
Undoing the dilation and summing over the finitely many classes
and radial pieces costs only a fixed factor. Since $w\ge R^{-1/2}$,
taking $\epsilon'=\epsilon/6$ gives $w^{-12\epsilon'}\le R^\epsilon$
after raising the estimate to the sixth power.
Taking $L^6$ over the frozen variables and
using the triangle inequality in $L^3$ for the sum of squares,
then H\"older over $i$, gives, on adjusting $\epsilon$,
\begin{equation}\label{eq:hd-cone-fixed}
 \left\|\sum_i \mathcal U_{ij}\right\|_6^6
 \lesssim_\epsilon
 R^\epsilon w^{-2(d-1)}
       \left(\sum_i\|\mathcal U_{ij}\|_6^2\right)^3
 \lesssim_\epsilon
 R^\epsilon w^{-4d+2}\sum_i\|\mathcal U_{ij}\|_6^6.
\end{equation}

For the other set of directions use the elementary estimate
\[
 \left\|\sum_j \mathcal U_j\right\|_6^6
 \lesssim w^{-4(m-d)}\sum_j\|\mathcal U_j\|_6^6,\qquad \mathcal U_j=\sum_i \mathcal U_{ij}.
\]
Indeed, let $Q_j$ be a smooth multiplier in the $y$ variable equal
to one on the $\eta$-support of $\mathcal U_j$ and supported on a slightly
enlarged annular cap. The operator $(\mathcal V_j)_j\mapsto\sum_j Q_j\mathcal V_j$
has norm $O(1)$ from $L^2(\ell^2)$ to $L^2$ by bounded overlap,
and norm $O(w^{-(m-d)})$ from $L^\infty(\ell^\infty)$ to $L^\infty$
by the kernel bounds. Interpolation at $1/6=(1-2/3)/2$ gives a norm
$O(w^{-2(m-d)/3})$ on $L^6(\ell^6)$, as required.
Combining with \eqref{eq:hd-cone-fixed} and
\eqref{eq:hd-sector-piece} yields
\[
 \|\mathcal U\|_6^6
 \lesssim_\epsilon R^\epsilon w^{-4m+2}
      \sum_{i,j}\|\mathcal U_{ij}\|_\infty^4\|\mathcal U_{ij}\|_2^2
 \lesssim_\epsilon R^{-m+\epsilon}w^2
      \|\Theta\|_\infty^4\|\Theta\|_2^2.
\]
Finally, $\widehat{\mathcal U}$ is supported in a ball of radius $O(R)$.
Choose a Schwartz function with Fourier transform equal to one
on this ball after division by $R$. Convolution with the
corresponding dilate reproduces $\mathcal U$. Thus, by H\"older's inequality,
$|\mathcal U|^6\lesssim |\mathcal U|^6*\Psi_R$, where
$\Psi_R(p)=R^{2n}\Psi(Rp)$ for a nonnegative even Schwartz
function $\Psi$. Covering the ball of radius $2^a/R$ by
$O(2^{2na})$ balls of radius $R^{-1}$ gives
\[
 \|\omega*\Psi_R\|_\infty\lesssim C_\omega R^{2n-S}
             \sum_{a\ge0}2^{2na}2^{-(2n+1)a}
 \lesssim C_\omega R^{2n-S}.
\]
Since $|\phi|\ge1$ on the support of $\omega$, we conclude that
\[
 \int\left|\int \Theta(g,x-gy)\,dg\right|^6d\omega(x,y)
 \le\int |\mathcal U|^6\,d\omega
 \lesssim C_\omega R^{2n-S}\|\mathcal U\|_6^6 .
\]
This proves \eqref{eq:hd-cone}, since $2n-m=n+1$.
\end{proof}

\subsection{Proof of the annular estimate}\label{subsec:annular-proof}

\begin{proof}[Proof of Proposition~\ref{prop:shell}]
Let $\omega=\mu'\otimes\nu'$ be the probability given by
Lemma~\ref{lem:narrow}. By the Frostman bounds before restriction,
\[
 \omega(B((x,y),R^{-1}))\le R^{-s-t+o(1)}.
\]
The distance of a unit vector to $S(V)$ is at most twice its
distance to $V$. Thus, \eqref{eq:sector} implies
\eqref{eq:hd-cone-local} with $R^{-1/2}\le w=qR^{o(1)}$.

To apply Lemma~\ref{lem:hd-cone}, test $P_g(T_g)_\#\omega$
against a measurable function $\psi(g,z)$ of modulus at most
one, supported in a sufficiently large fixed ball in $z$.
The kernel tails give an error $O(R^{-10})$ outside this ball.
We may choose the phase of $\psi$ to attain the $L^1$ norm
inside the ball. The function
$\Theta(g,\cdot)=P_g^*\psi(g,\cdot)$ has the required Fourier
support, and the kernel bounds give
$\|\Theta\|_\infty+\|\Theta\|_2\le R^{o(1)}$. By duality and
H\"older's inequality for the probability $\omega$,
\[
\begin{aligned}
 \int\|P_g(T_g)_\#\omega\|_1\,dg
 &\le \left(\int\left|\int\Theta(g,x-gy)\,dg\right|^6
             d\omega(x,y)\right)^{1/6}+O(R^{-10})\\
 &\lesssim_\epsilon
 (R^{1-D+\epsilon+o(1)}w^2)^{1/6}+O(R^{-10})\\
 &\lesssim_\epsilon R^{(-D+D_*/4+\epsilon)/6+o(1)}+O(R^{-10}).
\end{aligned}
\]
Here the last inequality uses $q\le R^{-1/2+D_*/8}$.
For $0<\epsilon<D_*/4$ this contradicts \eqref{eq:narrow-lower}
and proves Proposition~\ref{prop:shell}.
\end{proof}

\section{From annular decay to the intersection theorem}\label{sec:transfer}

We finish the proof by estimating the mass of small cubes on
the fibres of $T_g$. First we show that the projected measure has
an $L^p$ density for some $p>1$, even when we average over a
measure carried by a possible exceptional set of rotations.
To sum this estimate over the cubes we need a bound linear in
the product of the two masses. We use the method of
\cite[Theorem~3.1]{M24} and \cite[Proposition~8.2]{PST}.

\Needspace{9\baselineskip}
\subsection{Absolute continuity and the dimension of the conditional measures}
\label{subsec:transfer}

\Needspace{5\baselineskip}
\begin{proposition}\label{prop:transfer}
Assume Proposition~\ref{prop:shell} and fix $n<S\le 2n$.
There is a number $\lambda=\lambda(n,S)>0$ with the following
property. Let $\mu,\nu$ be Frostman probability measures of
exponents $s,t\in(0,n]$ with $s+t=S$, both supported in a bounded
set. Outside a Borel subset
of $O(n)$ of dimension at most $N-\lambda$, we have
$\lambda_g\ll\LL^n$. Moreover, if $\sigma_z$ denotes the conditional
probability of $\Pi$ on $T_g^{-1}(z)$, then for
$\lambda_g$ almost all $z$,
\[
     \Dim B\ge S-n\quad\text{for every Borel set }
     B\subset\R^{2n}\text{ with }\sigma_z(B)>0 .
\]
\end{proposition}

\begin{proof}
The exponent in Proposition~\ref{prop:shell} is independent of the Frostman
constants. We first choose a common exponent for all pairs
with sum $S$.

For each $(s,t)$ on the compact segment
$\{(u,v)\in[0,n]^2:u+v=S\}$ choose $0<a<s$ and $0<b<t$
with $a+b>n$. The corresponding open rectangles
$(a,\infty)\times(b,\infty)$ cover the segment. Retain a
finite subcover $\mathcal R$, indexed by pairs $(a,b)$, and set
\begin{equation}\label{eq:transfer-gap}
 \lambda=
 \min\bigl(\{1\}\cup\{\kappa(n,a,b):(a,b)\in\mathcal R\}\bigr)>0,
\end{equation}
where $\kappa(n,a,b)$ is any decay exponent furnished by the
proposition. Fix one retained pair with $a<s$ and $b<t$.
Both $a,b$ are strictly less than $n$, even at the endpoints
of the segment.

\subsubsection*{Averages over the orthogonal group}
Fix an integer $j\ge2$. Set
\[
 d_j=N-\lambda(1-1/j),\qquad
 \eta_j=\frac{\lambda}{2j},\qquad p=1+\frac{\eta_j}{2n}.
\]
Let $\vartheta$ be any $d_j$-Frostman probability on $O(n)$.
For $a$- and $b$-Frostman probabilities $\mu,\nu$ in a fixed ball,
we claim that $\lambda_g$ has a density $f_g$ for
$\vartheta$ almost all $g$, with
\begin{equation}\label{eq:transfer-probability}
 \int\|f_g\|_{L^p(\R^n)}^p\,d\vartheta(g)\le C .
\end{equation}
The constant may depend on $j$, the support radius and the
Frostman constants of the three measures.

For dyadic $R\ge2$ let $H_R(g)=\|P_R\lambda_g\|_1$.
The kernel $K_R(z)=R^nK(Rz)$ of $P_R$ satisfies
$\|\nabla K_R\|_1=R\|\nabla K\|_1$. Since $y$ is bounded,
\[
\begin{aligned}
 |H_R(g)-H_R(g')|
 &\le\iint\|K_R(\cdot-x+gy)-K_R(\cdot-x+g'y)\|_1
                    \,d\mu(x)\,d\nu(y)\\
 &\le \|\nabla K_R\|_1\int|(g-g')y|\,d\nu(y)
 \lesssim R\|g-g'\|.
\end{aligned}
\]
By compactness and smooth local coordinates,
$m_O(B(g,r))\sim r^N$ for $0<r\le1$. Average the last
inequality over $g'\in B(g,r)$ with $r=R^{-1-\eta_j}$ and
integrate in $g$ against $\vartheta$. Changing the order of
integration and applying Proposition~\ref{prop:shell}, we get
\[
\begin{aligned}
 \int H_R\,d\vartheta
 &\lesssim r^{-N}\int H_R(g')\vartheta(B(g',r))\,dg'+Rr\\
 &\lesssim R^{(1+\eta_j)(N-d_j)-\lambda}+R^{-\eta_j}
 \lesssim R^{-\eta_j}.
\end{aligned}
\]
Indeed, $N-d_j=\lambda-2\eta_j\le1$. Since
$\|P_R\lambda_g\|_\infty\lesssim R^n$, it follows that
\[
 \int\|P_R\lambda_g\|_p^p\,d\vartheta(g)
 \lesssim R^{n(p-1)}\int H_R\,d\vartheta
 \lesssim R^{-\eta_j/2}.
\]
The $L^p(d\vartheta\,dz)$ norms are therefore summable.
The low frequency term with symbol $\varphi_0$ has bounded
norm as well. For $\vartheta$ almost all $g$ the series converges
absolutely in $L^p(dz)$ by H\"older's inequality and Tonelli's
theorem. Since
\[
 \varphi_0(\xi)+\sum_{i=1}^{J_1}\varphi(2^{-i}\xi)
       =\varphi_0(2^{-J_1}\xi)\longrightarrow 1,
\]
the sum represents $\lambda_g$ in the sense of distributions.
Minkowski's inequality now gives \eqref{eq:transfer-probability}.

\subsubsection*{Dependence on the masses}
Let $\mu,\nu$ now be finite measures on $[0,1]^n$ with ball
bounds $C_0r^s,C_0r^t$ at all radii. We claim that
\begin{equation}\label{eq:transfer-mass}
 \int\|f_g\|_p^p\,d\vartheta(g)\le C\|\mu\|\,\|\nu\|,
\end{equation}
where the constant
is independent of these masses for fixed $C_0$. The assertion is immediate if either mass vanishes. As both are bounded in
terms of $C_0,n$, we can divide the measures by a fixed constant
and assume that both masses are at most one.

We use translates to obtain probabilities with uniform Frostman
bounds. Let $I=\lceil\|\mu\|^{-1}\rceil$ and $\tau_u(x)=x+u$.
We can choose $u_i\in[0,1]^n$ so that
\[
 \mu_*=\frac{1}{I\|\mu\|}\sum_{i=1}^I(\tau_{u_i})_\#\mu
\]
is an $a$-Frostman probability with a uniform constant. To see
this, take the vectors independent and uniform. For any dyadic
cube $Q$ of side $\rho\le1$ the variables $X_i=\mu(Q-u_i)$
satisfy $0\le X_i\le C_1\rho^s$ and
$\sum_i\mathbb E X_i\le I\|\mu\|\rho^n\le2\rho^n$, with $C_1\ge1$.
By convexity of the exponential on $[0,1]$ and independence,
\[
 \mathbb E\exp\left(\frac{\sum_i X_i}{C_1\rho^s}\right)
 \le\exp\left(\frac{2(e-1)}{C_1}\rho^{n-s}\right)\le e^{2(e-1)} .
\]
The probability of $\sum_i X_i>C_2\rho^a$ is at most
$e^{2(e-1)}\exp(-C_2\rho^{-(s-a)}/C_1)$. There are
$O(\rho^{-n})$ relevant cubes at that scale. Since $s-a>0$,
the sum over all cubes and all dyadic scales is less than one
for a sufficiently large fixed $C_2$. Fix translations outside this
exceptional event. Covering balls by cubes of comparable size
gives the required bound.
Normalization preserves it since $I\|\mu\|\ge1$.

Construct $\nu_*$ in the same way with
$J=\lceil\|\nu\|^{-1}\rceil$, translation vectors $v_i$ and
exponent $b$. Then
\[
 \lambda_{*,g}=(T_g)_\#(\mu_*\otimes\nu_*)
  =\frac{1}{IJ\|\mu\|\,\|\nu\|}
    \sum_{i=1}^I\sum_{i'=1}^J(\tau_{u_i-gv_{i'}})_\#\lambda_g .
\]
By \eqref{eq:transfer-probability} this measure has an $L^p$
density $f_{*,g}$ for $\vartheta$ almost all $g$. Positivity
gives absolute continuity of each summand. Since
$(\sum c_i)^p\ge\sum c_i^p$ for $c_i\ge0$ and translations
preserve the norm, we obtain
\[
 \int\|f_g\|_p^p\,d\vartheta(g)
 \le\frac{(IJ\|\mu\|\,\|\nu\|)^p}{IJ}
     \int\|f_{*,g}\|_p^p\,d\vartheta(g)
 \le C4^p\|\mu\|\,\|\nu\| .
\]
This proves \eqref{eq:transfer-mass}.

\subsubsection*{Estimates on dyadic cubes}
Return to the probabilities in the proposition. For a Borel set
$B\subset\R^{2n}$ write $\lambda_{g,B}=(T_g)_\#(\Pi|_B)$.
We shall define the exceptional set without choosing densities
depending on $g$. For a finite measure $\tau$ on $\R^n$ let
\[
 \mathcal N_p(\tau)=\sup_{i\ge0}2^{ni(p-1)}
        \sum_{Q\in\mathcal D_{2^{-i}}}\tau(Q)^p ,
\]
where $\mathcal D_r$ is the grid of half-open dyadic cubes of
side $r$. This equals the $p$th power of the $L^p$ norm of
the density of $\tau$, with value infinity if there is no
$L^p$ density. Indeed, the quantities inside the supremum are
the $p$th powers of the norms of
\[
              \sum_{Q\in\mathcal D_{2^{-i}}}2^{ni}\tau(Q)\mathbf 1_Q .
\]
These functions converge to $\tau$ against continuous compactly
supported test functions. A uniform bound therefore gives an
$L^p$ density by weak compactness. The reverse inequality follows
from Jensen's inequality on each cube. In particular,
$g\mapsto\mathcal N_p(\lambda_{g,B})$ is Borel, since
$\lambda_{g,B}(Q)=\int_B\mathbf 1_Q(x-gy)\,d\Pi(x,y)$ is Borel
for every $Q$.

Fix $r=2^{-i}$ and $B=Q\times Q'$ with $Q,Q'\in\mathcal D_r$.
Let $x_Q,y_{Q'}$ be the lower corners of the two cubes.
Map $x$ to $(x-x_Q)/r$ and $y$ to $(y-y_{Q'})/r$ and multiply
the restricted measures by $r^{-s}$ and $r^{-t}$, respectively.
The resulting measures on $[0,1]^n$ satisfy uniform ball bounds
with exponents $s,t$. If $\widetilde f_g$ is the density of the
image of their product under $T_g$, the density $f_{g,B}$ of
$\lambda_{g,B}$ satisfies
\[
 f_{g,B}(x_Q-gy_{Q'}+rz)=r^{S-n}\widetilde f_g(z),
 \qquad \|f_{g,B}\|_p^p=r^{(S-n)p+n}\|\widetilde f_g\|_p^p .
\]
Thus, by \eqref{eq:transfer-mass},
\begin{equation}\label{eq:transfer-cubes}
 \begin{aligned}
 \int\sum_{Q,Q'\in\mathcal D_r}
   \mathcal N_p(\lambda_{g,Q\times Q'})\,d\vartheta(g)
 &\le C r^{(S-n)p+n}
       \sum_{Q,Q'\in\mathcal D_r}r^{-S}\mu(Q)\nu(Q')\\
 &=C r^{(S-n)(p-1)} .
 \end{aligned}
\end{equation}

We now sum \eqref{eq:transfer-cubes} over the dyadic scales.
For each rational $0<u<S-n$ we choose the weights so that, on
almost every fibre, the total conditional mass of the cubes of
side $2^{-i}$ with mass greater than $2^{-iu}$ is summable in $i$.

Let $G_j$ consist of the rotations $g$ for which
$\mathcal N_p(\lambda_g)<\infty$ and, for each rational $0<u<S-n$,
\begin{equation}\label{eq:transfer-series}
 \sum_{i\ge1}2^{iu(p-1)}
   \sum_{Q,Q'\in\mathcal D_{2^{-i}}}
             \mathcal N_p(\lambda_{g,Q\times Q'})<\infty .
\end{equation}
The set $G_j$ is Borel and independent of $\vartheta$.
By \eqref{eq:transfer-cubes} the integral of the series is at most
\[
                 C\sum_{i\ge1}2^{-i(S-n-u)(p-1)}<\infty .
\]
Together with \eqref{eq:transfer-probability} this gives
$\vartheta(G_j)=1$ for every $d_j$-Frostman probability on $O(n)$.
If $\Dim(O(n)\setminus G_j)>d_j$, Frostman's lemma
\cite[Theorem~2.7]{Mattila} in the ambient matrix space would
give such a probability carried by the complement. Here the
Euclidean and operator norms are equivalent. Hence,
\[
 \Dim\left(O(n)\setminus\bigcup_{j\ge2}G_j\right)
       \le\inf_{j\ge2}d_j=N-\lambda .
\]

\Needspace{20\baselineskip}
\subsubsection*{Mass estimates on the fibres}
Fix $g\in G_j$ and disintegrate $\Pi$ along $T_g$ into conditional
probabilities $\sigma_z$. Choose nonnegative Borel densities
$f_g,f_{g,B}$ for $\lambda_g,\lambda_{g,B}$. For every Borel set
$A\subset\R^n$ and every dyadic product cube $B$ we have
\[
 \int_A\sigma_z(B)f_g(z)\,dz=\lambda_{g,B}(A)=\int_A f_{g,B}(z)\,dz .
\]
It follows that for $\lambda_g$ almost all $z$ we have
$0<f_g(z)<\infty$ and $\sigma_z(B)=f_{g,B}(z)/f_g(z)$
simultaneously for all these cubes. Since $f_g^p\,dz$ and
$f_g\,dz$ have the same null sets, \eqref{eq:transfer-series}
gives
\[
 \sum_{i\ge1}2^{iu(p-1)}
     \sum_{Q,Q'\in\mathcal D_{2^{-i}}}\sigma_z(Q\times Q')^p<\infty
\]
for $\lambda_g$ almost all $z$ and every rational $0<u<S-n$.
Indeed, integration of this series against $f_g^p\,dz$ gives
exactly the series in \eqref{eq:transfer-series}.

For such a $z$ let $\mathcal B_i$ consist of the product cubes
of side $2^{-i}$ with $\sigma_z(B)>2^{-iu}$. Then
\[
 \sum_{i\ge1}\sigma_z\left(\bigcup_{B\in\mathcal B_i}B\right)
 \le \sum_{i\ge1}2^{iu(p-1)}\sum_{B\in\mathcal B_i}\sigma_z(B)^p
 <\infty .
\]
By the Borel--Cantelli lemma, for $\sigma_z$ almost all points
the containing cubes have mass at most $2^{-iu}$ from some
level onwards. Inside any Borel set of positive $\sigma_z$-mass
we can choose a subset of positive mass on which the starting
level is uniform. The restriction to this subset is $u$-Frostman,
since a ball meets only boundedly many cubes of comparable size.
Thus, the original set has dimension at least $u$. Letting $u$
increase to $S-n$ proves the second assertion for every
$g\in\bigcup_{j\ge2}G_j$ and completes the proof.
\end{proof}

\Needspace{11\baselineskip}
\subsection{Proof of the intersection theorem}\label{subsec:intersection-proof}

\begin{proof}[Proof of Theorem~\ref{thm:main}]
First let $\mu,\nu$ be $s$- and $t$-Frostman probabilities
carried by bounded subsets of $E,F$, respectively. Fix $g$ outside
the exceptional set in Proposition~\ref{prop:transfer}.
For $\lambda_g$ almost all $z$ the fibre
$(E\times F)\cap T_g^{-1}(z)$ has full $\sigma_z$-mass. By the
similarity in Section~\ref{sec:intro} and the proposition,
\[
 \Dim(E\cap(gF+z))=\Dim((E\times F)\cap T_g^{-1}(z))\ge S-n .
\]
After removing a Borel null set containing the exceptional
translations, we obtain a Borel set of full $\lambda_g$-measure
on which this inequality holds everywhere. It has positive
Lebesgue measure since $\lambda_g\ll\LL^n$, and its preimage
under $T_g$ has full $\Pi$-measure.

To pass to the measures in the theorem let $\mu=\HH^s|_E$ and
$\nu=\HH^t|_F$. We show that, up to a null set, $E$ is an
increasing union of bounded Borel sets on which $\mu$ satisfies
an $s$-Frostman bound. For $A>0$ let
\[
 E(A)=\left\{x\in E:\limsup_{r\downarrow0}
                   \frac{\mu(B(x,r))}{r^s}>A\right\}.
\]
By the \emph{$5r$ covering lemma} we can cover $E(A)$ by the fivefold
enlargements of disjoint balls $B_i$ of arbitrarily small radii
$r_i$ with $\mu(B_i)>Ar_i^s$. Thus, for each $\rho>0$, choosing
$r_i<\rho/10$ gives
\[
 \HH^s_\rho(E(A))\lesssim_s\sum_i r_i^s
 \le A^{-1}\sum_i\mu(B_i)\le A^{-1}\mu(E).
\]
Here $\HH^s_\rho$ denotes the $s$-dimensional Hausdorff content with
covering diameters at most $\rho$.
Letting $\rho\downarrow0$ and then $A\to\infty$ shows that the
upper limit is finite at $\mu$ almost all $x$. Since $\mu$ is
finite, the sets
\[
 E_i=\{x\in E\cap B(0,i):
       \mu(B(x,r))\le i r^s\text{ for all positive rational }r\}
\]
exhaust $E$ up to a null set. Approximation from above gives the
bound at every radius. If $x\in B(y,r)\cap E_i$, then
\[
 \mu|_{E_i}(B(y,r))\le\mu(B(x,2r))\le 2^s i r^s .
\]
Construct $F_j$ in the same way for $\nu$.

Apply the probability case to the normalized restrictions to
each pair $E_i,F_j$ of positive measure. The union of the resulting
Borel exceptional sets has dimension at most $N-\lambda(n,S)$,
since \eqref{eq:transfer-gap} depends only on $n,S$. For every
rotation outside this union, any one pair gives \eqref{eq:main}.
The products $E_i\times F_j$ together have full $\Pi$-measure.
Hence, the dimension bound holds also at $z=x-gy$ for $\Pi$
almost all $(x,y)$. This proves Theorem~\ref{thm:main}.
\end{proof}

\pdfbookmark[1]{References}{bibliography}

\end{document}